%% file: CWENO_MP.tex
\documentclass[3p,times]{elsarticle}
\usepackage[utf8]{inputenc} %
\usepackage{array}
\usepackage{subcaption}
\usepackage{amsmath,amssymb,amsfonts,amsthm}
\usepackage{physics}
\usepackage{siunitx}
\usepackage[normalem]{ulem}
\usepackage[dvipsnames]{xcolor}
\usepackage{tabularx}
\usepackage{multirow}
\usepackage{booktabs}
\usepackage{graphicx}
\usepackage{bm}
\usepackage{url}
\usepackage{tikz}
\usetikzlibrary{arrows.meta, decorations.markings, quotes, angles, positioning, calc}
\usetikzlibrary{math}

\usepackage{pgfplots}
\usepackage{pgfplotstable}
\pgfplotsset{compat=1.18}
\usepackage{todonotes}

\newif\ifshownotes \shownotestrue

\newtheorem{remark}{Remark}

\newcommand{\Frac}{\displaystyle\frac}
\newcommand{\Int}{\displaystyle\int}
\newcommand{\Sum}{\displaystyle\sum}
\newcommand{\nn}{\nonumber}
\def\be{\begin{equation}}
\def\ee{\end{equation}}
\def\bea{\begin{eqnarray}}
\def\eea{\end{eqnarray}}
\newcommand{\CFL}{\text{CFL}}

\newcommand{\ie}{\textit{i.e.} }
\newcommand{\eg}{\textit{e.g.}\ }
\newcommand{\apriori}{\textit{a priori} }
\newcommand{\aposteriori}{\textit{a posteriori} }
\newcommand{\WENO}{\texttt{WENO}}

\newcommand{\CWENOZ}{\texttt{CWENOZ}}
\newcommand{\Ma}{\text{Ma}}

\newfont{\numerikEleven}{ecrm1000}
\newfont{\numerikTen}{cmss10}
\newfont{\numerikNine}{cmss9}
\newfont{\numerikEight}{cmss8}
\newfont{\numerikSeven}{cmss7}
\newfont{\numerikSix}{cmss6}

\newcommand{\tens}[1]{\mathbb{#1}}

\newcommand{\U}{\mathbf{U}}
\newcommand{\W}{\mathbf{W}}
\newcommand{\F}{\mathbf{F}}

\renewcommand{\v}{\mathbf{v}}
\newcommand{\n}{\mathbf{n}}
\newcommand{\x}{\mathbf{x}}

\pgfplotsset{
  ffs/.style={
    width=\linewidth-1.3cm, scale only axis,
    axis equal image,
    xmin=0, xmax=3, ymin=0, ymax=1,
    xtick={0,0.5,...,3}, ytick={0,0.5,1},
    tick label style={font=\footnotesize},
    tick align=outside, axis line style={thin},
    enlargelimits=false, clip=true,
  },
  zoom/.style={
    width=\linewidth-1.3cm, scale only axis,
    axis equal image,
    xmin=0.55, xmax=2.6, ymin=0.70, ymax=1,
    xtick={0.6,1,...,2.6}, ytick={0.7,0.8,0.9,1},
    tick label style={font=\footnotesize},
    tick align=outside, enlargelimits=false, clip=true,
  },
}
\newcommand{\paneltag}[1]{%
  \node[anchor=north west, fill=white, fill opacity=0.85, text opacity=1,
        inner sep=2pt, font=\footnotesize] at (rel axis cs:0.005,0.99) {#1};}
\newcommand{\colbar}[1][0.6\linewidth]{%
  \begin{tikzpicture}
  \begin{axis}[width=#1, height=0.35cm, scale only axis,
      xmin=0.026, xmax=7.1, ymin=0, ymax=1, ytick=\empty,
      xtick={1,2,...,7}, tick label style={font=\footnotesize},
      xlabel={Density $\rho$}, xlabel style={font=\footnotesize, yshift=4pt},
      enlargelimits=false, axis on top]
    \addplot graphics[xmin=0.026,xmax=7.1,ymin=0,ymax=1]{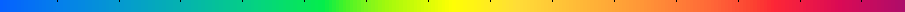};
  \end{axis}
  \end{tikzpicture}}

\journal{Journal of Computational Physics}

\begin{document}

\begin{frontmatter}
\title{High-order multi-point explicit CWENO finite volume Godunov-type scheme on unstructured meshes}
\author[imb]{Silvia Preda\corref{cor1}}
\ead{silvia.preda@math.u-bordeaux.fr}
\cortext[cor1]{Corresponding author}

\author[Trento]{Vincent Delmas}
\ead{vincent.delmas@unitn.it}

\author[imb]{Rapha{\"e}l Loub{\`e}re}
\ead{raphael.loubere@math.u-bordeaux.fr}

\author[CESTA]{Pierre-Henri Maire}
\ead{pierre-henri.maire@cea.fr}

\author[como]{Matteo Semplice}
\ead{matteo.semplice@uninsubria.it}
\address[imb]{Institut de Math\'{e}matiques de Bordeaux (IMB), UMR5251, Universit{\'e} de Bordeaux, France}
\address[CESTA]{CEA Cesta, 15 avenue des Sabli\`eres, Le Barp, France}
\address[Trento]{Department of Civil, Environmental and Mechanical Engineering, University of Trento, Trento, Italy}
\address[como]{Department of Science and High Technology, Division of Mathematics, University of Insubria, Como, Italy}
\begin{abstract}
Multi-point finite volume schemes, in which conservation is ensured around each mesh node by a nodal solver rather than across each face, have been shown to be much less prone to the carbuncle phenomenon and to odd-even decoupling than classical two-point schemes, but they were so far limited to second order of accuracy.
This paper presents a high-order extension of the subface-based multi-point finite volume scheme for the Euler equations on two-dimensional unstructured meshes. 
The key ingredient is a Gauss--Lobatto quadrature of the face fluxes: since its end-points coincide with the mesh vertices, the multi-point nodal solver provides the fluxes at the face end-points, while a two-point flux is used at the face midpoints, so that conservation holds both around the nodes and across the faces. 
Combined with a CWENOZ reconstruction, a physical admissibility check of the reconstructed values and a third-order SSPRK time integration, this yields a third-order scheme, together with a quasi-fourth-order variant in space.
The scheme is assessed on a test suite ranging from smooth flows to a Mach 20 flow past a cylinder, including a comparison with experimental visualizations of a shock wave diffracting around a sharp wedge. 
The expected third order is recovered on quadrangular and triangular meshes, at the price of a slightly larger numerical dissipation than the two-point scheme of the same order on smooth solutions. 
The robustness of the low-order multi-point schemes is preserved: no carbuncle or odd-even decoupling is observed, and the cylindrical symmetry of the Sedov blast wave is maintained. 
For a given computational cost, the third-order scheme resolves small-scale flow features markedly better than the second-order multi-point scheme.
\end{abstract}

\end{frontmatter}
\tableofcontents %
\section{Introduction} \label{sec:introduction}
The simulation of high-speed compressible flows, such as hypersonic re-entry flows, requires numerical methods that are at the same time accurate, in order to resolve small-scale structures with affordable meshes, and robust, in order to handle strong shocks, near-vacuum states and complex geometries discretized by unstructured meshes.
Cell-centered Finite Volume (FV) methods, which originate from the seminal work of Godunov \cite{Godunov1959} (see also the reminiscences published in \cite{Godunov2025}), are a natural framework for this purpose. In their classical form, the numerical flux across each face is computed by a one-dimensional (exact or approximate) Riemann solver in the direction normal to the face, using the states of the two cells sharing the face. This face-based, or two-point (2P), construction ensures local conservation and, with a suitable Riemann solver, the positivity of density and pressure \cite{toro-book,Raviart_book}.

However, two-point schemes based on low-dissipation Riemann solvers, such as HLLC or Roe, are known to develop numerical pathologies in multi-dimensional computations, among which the carbuncle phenomenon, odd-even decoupling and other shock instabilities \cite{Quirk,Pandolfi_2001,toro2002anomalies,Rodionov_2017}. Many cures have been proposed: hybrid or rotated Riemann solvers, which switch to a more dissipative solver in the direction normal to the shock \cite{Nishikawa2008}, the addition of artificial viscosity \cite{Rodionov_2017}, or low-dissipation corrections specifically designed for grid-aligned shocks \cite{FLEISCHMANN2020}. These remedies act on the one-dimensional face solver, but leave the two-point structure of the scheme unchanged: the evolution of a cell only depends on its face neighbors, so that a cell sharing only a vertex with the current one does not participate in the flux evaluation.
A different route consists in making the numerical flux genuinely multi-dimensional. Multidimensional Riemann solvers, which take into account the waves emanating from the mesh vertices, have been developed for instance in \cite{Balsara2010,Balsara_2015}. In the Lagrangian framework, cell-centered schemes based on nodal solvers, in which the velocity of each mesh node is computed so as to ensure conservation, have been proposed in \cite{Despres2005,Maire2007} and extended to high-order and positivity-preserving versions, see \emph{e.g.} \cite{Vilar2016_II}. Their Eulerian counterpart is the subface-based multi-point (MP) FV scheme of \cite{Gallice2022,Delmas2024,Delmas2026}: each face is split into two subfaces, the subface fluxes are discontinuous across the faces, and conservation is recovered around each node thanks to a nodal solver which couples the contact velocities of all the face Riemann problems sharing that node. The resulting scheme is positivity preserving and entropy stable at first order under an explicit CFL condition \cite{Gallice2022}, its stencil is the whole node-based neighborhood of the cell, and numerical evidence in 2D and 3D shows that it is much less prone to the carbuncle and odd-even decoupling pathologies than two-point schemes \cite{Gallice2022,Delmas2024}. However, existing MP schemes are restricted to first and second order of accuracy \cite{Gallice2022,Delmas2024}.

High-order FV methods on unstructured meshes are now well established. They rely on a non-oscillatory polynomial reconstruction, such as WENO reconstructions on triangular and general unstructured meshes \cite{HuShu1999,DumbserKaser2007,shu1} or Central WENO (CWENO) reconstructions \cite{CPSV:cweno,CWENO_SIAM17,CWENO_Dumbser_2021,CravSemplVisc19:cwenoz}, possibly supplemented by an \aposteriori limiting procedure such as MOOD \cite{CDL1,ADER_MOOD_14}, and by positivity-preserving limiters \cite{ZhangShu2010,PositivityWENO3}. In all these approaches, however, the face integrals are approximated with Gauss--Legendre quadrature points located in the interior of the faces, at which a two-point flux is evaluated. High-order schemes therefore inherit the weaknesses of the underlying two-point solver, and are even more exposed to them since they are, by design, weakly dissipative.

Extending the multi-point scheme to high-order is not straightforward: the nodal solver provides fluxes at the mesh vertices only, whereas the usual Gauss--Legendre quadrature points do not include the vertices. The key observation of this work is that a Gauss--Lobatto quadrature, whose end-points coincide with the vertices of the face, removes this obstacle: the multi-point fluxes are naturally used at the face end-points, while the interior quadrature points are treated with a two-point flux. Notice that the first-order MP scheme is already a particular instance of this construction, since splitting a face into two subfaces amounts to approximating the face integral with the trapezoidal rule.

The main contributions of this work are the following.
\begin{itemize}
    \item[(i)] We show that the use of a Gauss--Lobatto quadrature of the face fluxes allows the multi-point nodal solver to be embedded in a high-order finite volume scheme, the face midpoints being treated by a two-point flux. The resulting scheme is conservative: the vertex fluxes satisfy the node-based conservation, and the midpoint fluxes the classical face-based one.
    \item[(ii)] Combined with a CWENOZ reconstruction \cite{CravSemplVisc19:cwenoz}, a physical admissibility check of the reconstructed values and a third-order SSPRK time integration, this yields a third-order MP scheme on general unstructured meshes, together with a quasi-fourth-order variant in space.
    \item[(iii)] We assess, on a test suite ranging from smooth flows to Mach 20 flows, including a comparison with experimental data, the trade-off between the robustness inherited from the multi-point solver, the accuracy, and the computational cost.
\end{itemize}
Let us stress that positivity and entropy stability are proven for the first-order MP scheme only; for the high-order scheme, the admissibility check only guarantees that the Riemann solvers are fed with admissible states, and the robustness of the scheme is assessed numerically.
The rest of the paper is organized as follows. Section~\ref{sec:Euler} presents the system of gas dynamics. Section~\ref{sec:FV} recalls the Eulerian FV Godunov-type scheme on unstructured meshes, including the subface-based discretization and the nodal solver. Section~\ref{sec:hiorder} describes its high-order extension, \ie the quadrature rules, the CWENOZ reconstruction and the time integration. Section~\ref{sec:numerics} provides numerical results to validate the scheme. Finally, conclusions and perspectives are drawn in Section~\ref{sec:conclusions}.

\section{Hydrodynamics system of conservation laws}
\label{sec:Euler}

The model considered in this paper is the system of the equations of compressible gas dynamics in two space dimensions, namely the Euler equations.
This hyperbolic system of PDEs reads
\begin{equation} \label{eq:euler:2d}
 \frac{\partial}{\partial t} \left( \begin{array}{c} \rho \\ \rho \mathbf{v} \\ \rho E \end{array} \right) +
 \nabla \cdot \left(
 \begin{array}{c} \rho \mathbf{v} \\ \rho \mathbf{v}\otimes \mathbf{v} + p \mathbb{I} \\ \mathbf{v} (\rho E + p )
 \end{array}
 \right) =
 \left( \begin{array}{c} 0 \\ \mathbf{0} \\ 0 \end{array} \right),
\end{equation}
where $t$ denotes the time, $\rho$ the mass density, $\mathbf{v}=(u,v)^t$ the velocity vector, $p$ the pressure, $E$ the specific total energy, $\mathbb{I}$ the $2 \times 2$ identity matrix and $\otimes$ the dyadic product.
Moreover, we denote by $\varepsilon = E - \frac{1}{2}|\mathbf{v}|^2$ the specific internal energy and by $\tau=1/\rho$ the specific volume.
We call $\U=(\rho, \rho \mathbf{v},\rho E)^t$ the vector of conservative variables and $\W=(\rho, \mathbf{v},p)^t$ the vector of primitive ones. \\
To simplify the presentation we only consider in this work the perfect gas equation of state with a constant ratio of specific heats $1<\gamma\leq 3$:
\begin{equation} \label{eq:EOS}
 p = (\gamma-1)\rho \varepsilon =(\gamma-1)\left(\rho E - \frac{1}{2}\rho |\mathbf{v}|^2 \right).
\end{equation}
Physically admissible states are such that $\rho>0$ and $\varepsilon>0$; on the admissible set
\begin{equation} \label{eq:admissible}
    \mathcal{A} = \Big\{ \U \, \text{ s.t. } \, \rho>0, \; \varepsilon>0 \Big\}
\end{equation}
the system is hyperbolic.
For an admissible state $\U$ the sound speed is defined as
$a=\sqrt{\gamma p/\rho}= \sqrt{\gamma (\gamma-1) \varepsilon}$. \\

A general compact formulation of this non-linear system of hyperbolic conservation laws is
\begin{equation}
\label{eq:system}
  \frac{\partial \U}{\partial t} + \nabla \cdot \tens{F}(\U)  = \bm{0} , \qquad \x \in \Omega \subset \mathbb{R}^{\mathrm{dim}}, \; t \in \mathbb{R}_0^+.
\end{equation}
Here, $\mathbf{U}=\mathbf{U}(\mathbf{x},t)$, for $\mathbf{x} \in \mathbb{R}^{\mathrm{dim}}$ and $t \geq 0$, is the vector of conservative variables, which takes values in $\mathbb{R}^{\mathrm{q}}$, and $\mathbb{F}=\mathbb{F}(\mathbf{U})$ is the flux tensor in $\mathbb{R}^{\mathrm{q}}\times \mathbb{R}^{\mathrm{dim}}$; $\mathrm{dim}>0$ and $\mathrm{q}>0$ denote respectively the space dimension and the size of the system.
For the 2D Euler equations, $\mathrm{dim}=2$ and $\mathrm{q}=4$. Let $\mathbf{e}_j$, for $j=1,\ldots, \mathrm{dim}$, be the $j$-th vector of the Cartesian basis of $\mathbb{R}^{\mathrm{dim}}$; then $\mathbf{F}_j=\mathbb{F}\mathbf{e}_j \in \mathbb{R}^{\mathrm{q}}$ is the $j$-th component of the flux tensor and its divergence is written as
$$\nabla \cdot \mathbb{F} (\mathbf{U}) =\sum_{j=1}^{\mathrm{dim}} \frac{\partial \mathbf{F}_{j}}{\partial x_j}.$$
Moreover, system \eqref{eq:system} is equipped with an entropy-entropy flux pair $(\Sigma,\mathbf{Q})$: $\mathbf{U} \mapsto \Sigma(\mathbf{U})$ is convex and the following compatibility condition holds \cite{Raviart_book}
  $$\left (\frac{\partial \mathbf{F}_j}{\partial \mathbf{U}} \right)^{t} \frac{\partial \Sigma }{\partial \mathbf{U}}=\frac{\partial Q_j}{\partial \mathbf{U}},\;\text{for}\; j=1,\ldots, \mathrm{dim},$$
where $Q_j=\mathbf{Q}\cdot \mathbf{e}_j$. We look for entropy solutions of \eqref{eq:system}, \ie solutions satisfying the entropy inequality
\begin{equation}
\label{numeq:sys_gen_multid_entropie}
\frac{\partial \Sigma}{\partial t} + \nabla \cdot \mathbf{Q} (\mathbf{U}) \leq  0,
\end{equation}
which turns into an equality for smooth solutions. We work with the particular entropy-entropy flux pair $(\Sigma,\mathbf{Q}) = (-\rho\eta, -\rho\eta\mathbf{v})$, where $\eta$ denotes the specific physical entropy. The latter is assumed to be a strictly concave function of the specific volume $\tau$ and of the specific internal energy $\varepsilon$, namely $(\tau,\varepsilon)\mapsto\eta(\tau,\varepsilon)$ is strictly concave (see \cite{Raviart_book}). The gas dynamics system is therefore equipped with the entropy inequality
\begin{equation}\label{eq:entropy_inequality}
    \frac{\partial \rho\eta}{\partial t} + \nabla \cdot (\rho\eta\mathbf{v}) \geq  0.
\end{equation}

\section{Eulerian finite volume Godunov-type scheme on unstructured meshes} \label{sec:FV}

\subsection{Notation, mesh, discretization} \label{ssec:notation_mesh}

Let $\Omega \subset \mathbb{R}^2$ be the polygonal computational domain.
$\Omega$ is paved without gaps or overlaps by $N_c>0$ cells, which constitute the mesh.
The set of all cells is denoted by $\mathcal{C}$ and the set of all points (vertices) by $\mathcal{P}$.
A cell $\omega_c\in\mathcal{C}$ is identified by a unique index $1\leq c\leq N_c$ and is assumed to be a convex polygon of area $|\omega_c|$. A point $\x_p\in\mathcal{P}$ is identified by a unique index $1\leq p \leq N_p$, where $N_p$ is the total number of mesh points. $\mathcal{P}(c)$ denotes the set of points (vertices) of cell $c$, its cardinality $|\mathcal{P}(c)|$ being the number of vertices of the cell. Conversely, $\mathcal{C}(p)$ denotes the set of cells sharing the point $p$, its cardinality $|\mathcal{C}(p)|$ being the number of cells surrounding $p$. The cell center is the cell centroid $\x_c= \frac{1}{|\omega_c|}\int_{\omega_c} \x \,\mathrm{d}v$.
For each pair (point, cell), $(p,c)$, we define the subcell (or corner cell) $\omega_{pc}$ as the quadrangle whose vertices are $\x_p$, the midpoints of the two faces of $\omega_c$ impinging at $\x_p$, and the cell center $\x_c$, see figure~\ref{fig:2PMP}-left panel.
For the polynomial reconstruction we define the vertex stencil of a point $\x_p$ and the central stencil of a cell $\omega_c$ as
\begin{equation}\label{eq:neighborsStencil}
    \mathcal{N}(p) = \left\{ \, \omega_d \;\; \text{s.t.} \;\; \x_p \in \mathcal{P}(d)  \right\} = \mathcal{C}(p), \qquad
    \mathcal{N}(c) = \bigcup_{\x_p \in \,\mathcal{P}(c)} \mathcal{N}(p),
\end{equation}
see figure~\ref{fig:2PMP}-right panels for an illustration. Note that $\omega_c$ belongs to both $\mathcal{N}(c)$ and $\mathcal{N}(p)$ for $p\in\mathcal{P}(c)$.
We also introduce the set $\mathcal{F}(c)$ of the faces of cell $c$. Each face $f$ of cell $c$ is characterized by its length $l_f$, its center $\x_f$, its unit outward normal $\n_{cf}$ and its two end-points $p$ and $q$.
Moreover, we split each face into two subfaces (half-faces), each one identified by the three indices $p,c,f$.
$\mathcal{SF}(pc)$ is the set of the subfaces attached to the corner $pc$, \ie the two faces of the subcell $\omega_{pc}$ impinging at point $p$.
We denote by $l_{pcf}$ and $\n_{pcf}$ the length and the unit outward normal of the subface $pcf$; obviously $\n_{pcf}=\n_{cf}$.
The subfaces of $\mathcal{SF}(pc)$, $p \in \mathcal{P}(c)$, constitute a partition of the boundary of the cell:
$$\partial\omega_c=\bigcup_{\x_p \in\,\mathcal{P}(c)} \;\bigcup_{f\in\mathcal{SF}(pc)} f .$$
Finally, we denote by $\mathcal{SF}(p)$ the set of (geometric) subfaces impinging at a point $\x_p\in\mathcal{P}$, i.e.
\begin{equation}
    \mathcal{SF}(p)=\bigcup_{\omega_c\in\,\mathcal{C}(p)} \mathcal{SF}(pc),
\end{equation}
each interior subface of $\mathcal{SF}(p)$ being shared by two cells $c$ and $d$ of $\mathcal{C}(p)$.

Integrating the system of conservation laws \eqref{eq:system} over $\omega_c$ and applying the divergence theorem leads to
\begin{equation}
  \label{eq:sdfv}
  |\omega_c | \frac{\mathrm{d} \mathbf{U}_c}{\mathrm{d} t} +\int_{\partial \omega_c} \mathbb{F}(\mathbf{U})\n\,\mathrm{d}s=\mathbf{0},
\end{equation}
where $\mathbf{U}_c(t)=\Frac{1}{|\omega_c|} \Int_{\omega_c}\mathbf{U}(\mathbf{x},t)\,\mathrm{d}v$ is the cell average of $\mathbf{U}$ over $\omega_c$. A first-order explicit time integration turns \eqref{eq:sdfv} into
\begin{equation}
  \label{eq:dfv}
  \mathbf{U}_c^{n+1}-\mathbf{U}_c^{n}+\frac{\Delta t}{|\omega_c|} \int_{\partial \omega_c} \mathbb{F}(\mathbf{U}^{n})\n\,\mathrm{d}s=\mathbf{0}.
\end{equation}
Here, $\mathbf{U}_c^{n}$ denotes the approximation of $\mathbf{U}_c(t)$ at time $t^{n}$, and $t^{n+1}=t^{n}+\Delta t$, where $\Delta t>0$ is the time step to be defined later, see appendix.
\noindent
The design of the finite volume scheme~\eqref{eq:dfv} requires an approximation of the integral of the normal flux over the cell boundary.

\subsection{Classical face-based discretization}
Classically, the cell flux $\int_{\partial \omega_c} \mathbb{F}(\mathbf{U}^{n})\n\,\mathrm{d}s$ is split among the faces of cell $\omega_c$, and the flux through each face $f=\partial\omega_c\cap \partial\omega_d$ is approximated by a numerical flux common to the two neighbouring cells:
\begin{equation}
  \label{eq:fvflux}
  \int_{\partial \omega_c} \mathbb{F}(\mathbf{U}^{n})\n\,\mathrm{d}s
  =\sum_{f \in \mathcal{F}(c)} \left(\int_f \mathbb{F}(\mathbf{U}^{n})\n_{cf} \, \mathrm{d}s \right)
  \approx\sum_{f \in \mathcal{F}(c)} l_{f} \overline{\mathbf{F}}_{cf}.
\end{equation}
$\overline{\mathbf{F}}_{cf}$ is the numerical flux through the face $f =\partial \omega_{c} \cap \partial \omega_d$ in the normal direction $\n_{cf}$ pointing from cell $c$ to cell $d$, at time $t^n$, see~figure~\ref{fig:2PMP_bis}-(a).
Substituting \eqref{eq:fvflux} into \eqref{eq:dfv} yields the generic face-based finite volume scheme
\begin{equation}
  \label{eq:gfvs0}
  \mathbf{U}_c^{n+1}-\mathbf{U}_c^{n}+\frac{\Delta t}{|\omega_c|}
  \sum_{f \in \mathcal{F}(c)} l_{f} \overline{\mathbf{F}}_{cf}
  =\mathbf{0}.
\end{equation}
A finite volume scheme is then entirely determined by the definition of the numerical flux $\overline{\mathbf{F}}_{cf}$.

\subsection{Non-classical subface-based discretization}
\begin{figure}
	\begin{center}
    \begin{minipage}{0.49\textwidth}
		\includegraphics[width=0.99\textwidth]{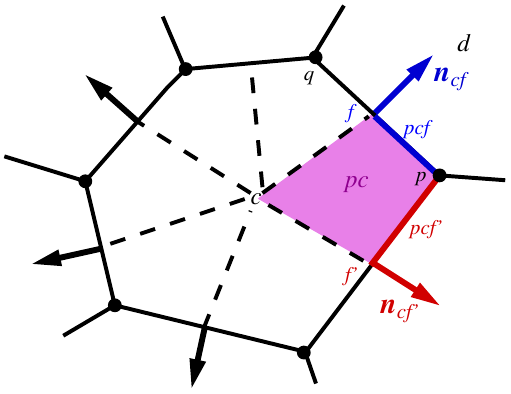}
    \end{minipage}
    \begin{minipage}{0.49\textwidth}
        \centering
		\includegraphics[width=0.4\textwidth]{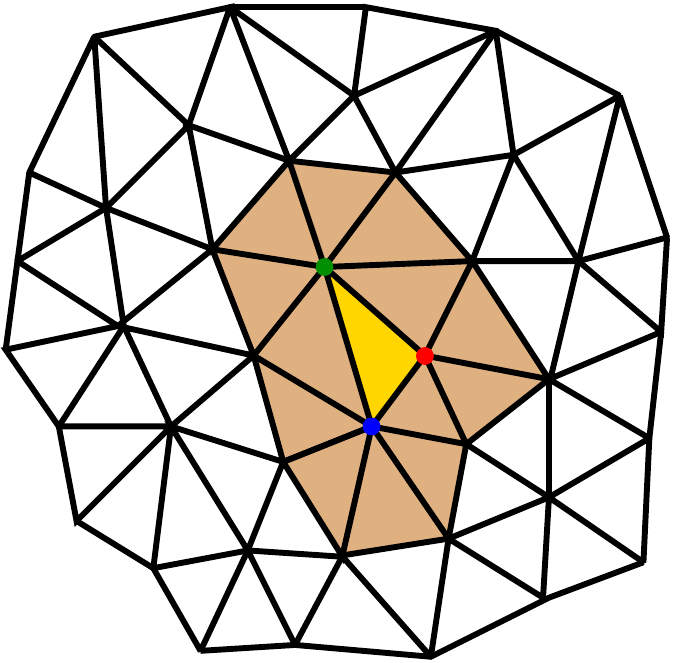} \\
		\includegraphics[width=0.325\textwidth]{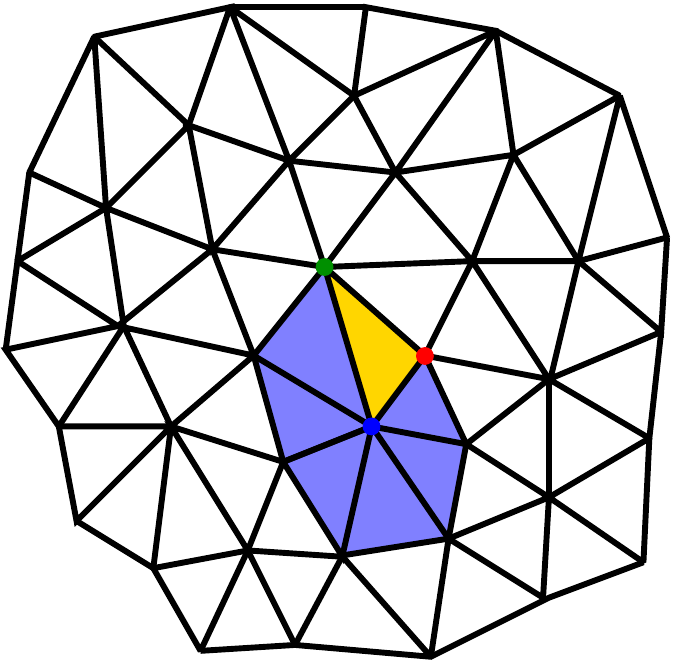}
		\includegraphics[width=0.325\textwidth]{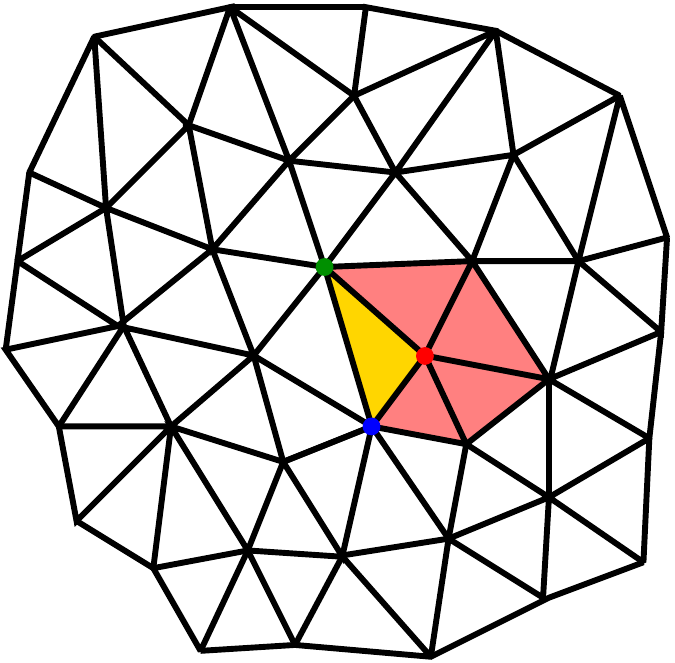}
		\includegraphics[width=0.325\textwidth]{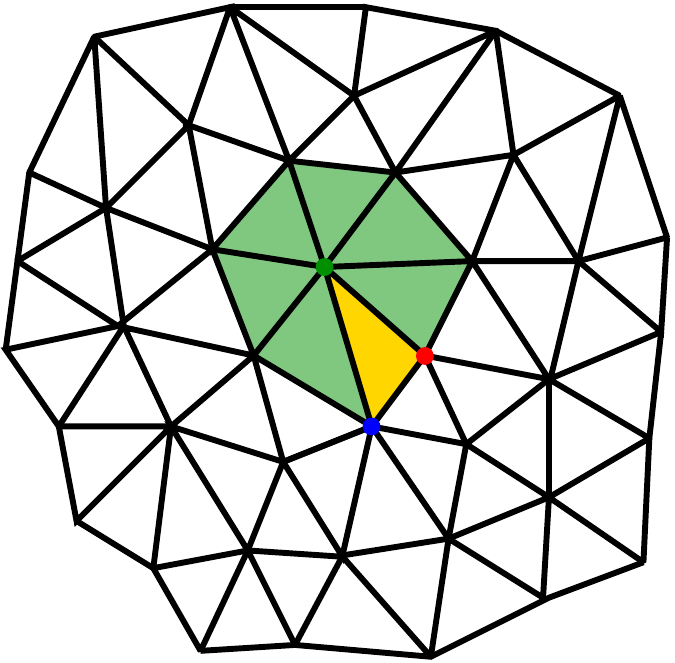}
    \end{minipage}
		\caption{
			Left: notation for a cell $\omega_c$, its subcell $\omega_{pc}$, the subfaces $pcf$ and $pcf'$ and the associated normals ---
            Right: stencils used by the reconstruction operator. Top panel: central stencil $\mathcal{N}(c)$ of the gold triangle $\omega_c$ (composed by the brown cells and the gold one itself). Bottom panels: the three vertex stencils $\mathcal{N}(p)$ associated with the three vertices $p\in\mathcal{P}(c)$ of the gold triangle (again included).
		}
		\label{fig:2PMP}
	\end{center}
\end{figure}

Following \cite{CGLM2021}, we design a node-based approximation of this integral term relying on the partition of $\omega_c$ into subcells, see~figure~\ref{fig:2PMP}-left panel.
The boundary integral is approximated on the subfaces as follows
\begin{equation}
  \label{eq:fvsub}
  \int_{\partial \omega_c} \mathbb{F}(\mathbf{U}^{n})\n\,\mathrm{d}s
  = \sum_{\x_p \in \mathcal{P}(c)} \int_{\partial \omega_{pc} \cap \partial \omega_c} \mathbb{F}(\mathbf{U}^{n})\n\,\mathrm{d}s
  = \sum_{\x_p \in \mathcal{P}(c)} \sum_{f \in \mathcal{SF}(pc)} \left( \int_{f} \mathbb{F}(\mathbf{U}^{n})\n_{pcf} \,\mathrm{d}s \right)
  \approx \sum_{\x_p \in \mathcal{P}(c)}  \sum_{f \in \mathcal{SF}(pc)} l_{pcf} \overline{\mathbf{F}}_{pcf},
\end{equation}
where $\overline{\mathbf{F}}_{pcf}$ is the numerical flux through the subface $f$ attached to the corner $pc$, seen from cell $c$,
and $l_{pcf}=l_f/2$ is the length of the subface.
Substituting \eqref{eq:fvsub} into \eqref{eq:dfv} yields the generic subface-based finite volume scheme
\begin{equation}
  \label{eq:gfvs}
  \mathbf{U}_c^{n+1}-\mathbf{U}_c^{n}+\frac{\Delta t}{|\omega_c|} \sum_{\x_p\in \mathcal{P}(c)} \sum_{f \in \mathcal{SF}(pc)} l_{pcf}\overline{\mathbf{F}}_{pcf}=\mathbf{0}.
\end{equation}
The only difference between \eqref{eq:gfvs} and \eqref{eq:gfvs0} is the splitting of each face into two subfaces, which allows the two half-face fluxes of a face to differ.

\subsection{Conservation} \label{ssec:conservation}
The previous discretizations are dedicated to hyperbolic systems of PDEs, for which exact conservation is of paramount importance.
Neglecting the effects of Boundary Conditions (BCs), or equivalently considering periodic ones, the conservation of the variables $\mathbf{U}$ writes
\bea \label{eq:conservation}
\Sum_{\omega_c\in\,\mathcal{C}} |\omega_c|\,( \mathbf{U}_c^{n+1}-\mathbf{U}_c^n )=\mathbf{0}.
\eea
\paragraph{Classical face-based discretization}
Substituting \eqref{eq:gfvs0} into \eqref{eq:conservation} yields
\bea \label{eq:conservation0}
\Sum_{\omega_c\in \mathcal{C}} \sum_{f \in \mathcal{F}(c)} l_{f} \overline{\mathbf{F}}_{cf} = \mathbf{0}
\; \Longleftrightarrow \;
\Sum_{f \in \mathcal{F}} l_{f} \left( \overline{\mathbf{F}}_{cf} + \overline{\mathbf{F}}_{df} \right)  = \mathbf{0},
\eea
where $\mathcal{F}$ is the set of all faces of the mesh. Indeed, any face $f$ is shared by exactly two cells $\omega_c$ and $\omega_d$;
$\overline{\mathbf{F}}_{cf}$ is the flux in direction $\n_{cf}$ while $\overline{\mathbf{F}}_{df}$ is the flux in direction $\n_{df}=-\n_{cf}$.
Conservation \eqref{eq:conservation0} is trivially fulfilled by choosing
$\overline{\mathbf{F}}_{cf} = -\overline{\mathbf{F}}_{df}$, so that the terms $l_{f} \overline{\mathbf{F}}_{cf}$ and $l_{f} \overline{\mathbf{F}}_{df}$ cancel out in \eqref{eq:conservation0}.
This is the classical `two-point' (2P) choice of the finite volume framework,
in which a unique flux across the face shared by two cells is computed using only the data of these two cells. In other words, the numerical flux
$\overline{\mathbf{F}}_{cf}$ is a function of $\U_c$, $\U_d$ and $\n_{cf}$ only, and $\overline{\mathbf{F}}_{cf}=-\overline{\mathbf{F}}_{df}$, so that conservation holds at the face level.
Notice that if discontinuous fluxes are built, \ie $\overline{\mathbf{F}}_{cf} \not= -\overline{\mathbf{F}}_{df}$, then their design must ensure that \eqref{eq:conservation0} is still fulfilled, which means that the scheme is conservative at a larger scale than the face.

\paragraph{Non-classical subface-based discretization}
Using \eqref{eq:gfvs} and swapping the sums over cells and points yields
\bea \label{eq:conservation1}
\Sum_{c} \Sum_{\x_p\in \mathcal{P}(c)} \Sum_{f\in \mathcal{SF}(pc)} l_{pcf}\overline{\F}_{pcf} = \mathbf{0}   \Longleftrightarrow
 \Sum_{p} \left( \Sum_{\omega_c\in \mathcal{C}(p)} \Sum_{f\in \mathcal{SF}(pc)} l_{pcf} \overline{\F}_{pcf} \right) = \mathbf{0} .
\eea
Following \cite{Gallice2022}, conservation is therefore guaranteed if the following \textit{node-based conservation condition} holds at any point $p$:
\bea \label{eq:conservation_node}
\forall\, \x_p\in \mathcal{P}, \qquad \Sum_{\omega_c\in \mathcal{C}(p)} \Sum_{f\in \mathcal{SF}(pc)} l_{pcf} \overline{\F}_{pcf} = \mathbf{0}
\; \Longleftrightarrow \;
\Sum_{f\in \mathcal{SF}(p)} l_{pcf} \left( \overline{\F}_{pcf} + \overline{\F}_{pdf} \right)
=\mathbf{0}.
\eea
Recall that $\overline{\F}_{pcf}$ represents the flux through the subface $f$ attached to point $p$ and cell $c$ in the direction of the outward normal $\n_{pcf}$, while $\overline{\F}_{pdf}$ is the flux through the same subface $f$ in the direction $\n_{pdf}=-\n_{pcf}$, $d$ being the cell on the other side of $f$; in the right-hand side of \eqref{eq:conservation_node} each subface is counted once.
From the node-based condition \eqref{eq:conservation_node} it is clear that conservation is trivially fulfilled if the two subface fluxes coincide, i.e. $\overline{\F}_{pcf} = -\overline{\F}_{pdf}$.
In this work, we do not assume \apriori that the two subface fluxes coincide.
Consequently, the construction of the numerical fluxes below must ensure that \eqref{eq:conservation_node} holds at any point $p$. \\

In the classical approach, the conservation of $\mathbf{U}$ is trivially ensured at any face, or at any integration point lying on the face, so that only data from cells $c$ and $d$ are involved in the flux evaluation.
Such a flux is referred to as a two-point (2P) flux.
In our approach, conservation is ensured by the node-based condition \eqref{eq:conservation_node}; the subface flux $\overline{\F}_{pcf}$ may be discontinuous across $f$ and therefore depends on the data of all the cells sharing point $p$, hence the name multi-point (MP) flux.

\subsection{Simple Riemann solvers} \label{ssec:RS}
Whatever the chosen discretization, \eqref{eq:gfvs0} or \eqref{eq:gfvs}, a numerical flux across a (sub)face, \ie in the (sub)face normal direction, must be computed.
We rely on simple 1D approximate Riemann solvers in this normal direction to compute the flux between two neighboring cells $\omega_c$ and $\omega_d$.
The solution of a simple approximate Riemann solver consists of constant states separated by a fixed number of waves moving at constant speeds.
Among the well-known simple Riemann solvers are the two-wave Rusanov and HLL solvers and the three-wave HLLC solver. Here, we rely on a three-wave solver, but with a non-classical jump relation across the central contact discontinuity. The resulting FV scheme is therefore not conservative in the classical sense \eqref{eq:conservation0} (with the face-wise condition $\overline{\mathbf{F}}_{cf}=-\overline{\mathbf{F}}_{df}$), but the node-based conservation \eqref{eq:conservation_node} is achieved by means of a nodal system that couples the normal velocities of the contact discontinuities of all the face-based Riemann problems around a node \cite{Gallice2022}.

\subsubsection{Riemann problem}
Let $\n$ be the unit normal to a generic face, and let $\mathbf{t}$ be such that $(\n, \mathbf{t} )$ is a direct orthonormal basis; the vectors $\mathbf{v}$ and $\mathbf{x}$ decompose as
$\mathbf{v}=v_{\n}\n + v_{\mathbf{t}} \mathbf{t}$ and
$\mathbf{x}=x_{\n}\n +x_{\mathbf{t}} \mathbf{t}$.
The vector of conservative variables and the flux are projected onto this basis to get
\begin{equation}
  \mathbf{U}=
  \begin{pmatrix}
    \rho  \\
    \rho v_\n\\
    \rho v_\mathbf{t}\\
    \rho E
  \end{pmatrix},\quad
  \mathbf{F}_{\n}(\mathbf{U})=\mathbb{F}(\mathbf{U})\n=
  \begin{pmatrix}
    \rho v_\n\\
    \rho v_\n^{2}+p\\
    \rho v_\n v_\mathbf{t}\\
    (\rho E+p)v_\n
  \end{pmatrix}.
  \label{eq:defflux}
\end{equation}
Notice that the flux may be written in the Zha--Bilgen form \cite{Zha1993} as
\begin{equation}
\mathbf{F}_{\n}(\mathbf{U}) =v_\n\mathbf{U} + p\mathbf{L}(\mathbf{U}),
\quad \text{with} \quad
\mathbf{L}(\mathbf{U}) \equiv
\begin{pmatrix}
	0  \\
	1 \\
	0 \\
	v_\n
\end{pmatrix}.
\label{eq:flux_u_plus_lag}
\end{equation}
We keep the notation $\mathbf{U}$ for the conservative variables projected onto the orthonormal basis $(\n, \mathbf{t} )$.
The Riemann problem in direction $\n$ between two constant states $\mathbf{U}_l$ and $\mathbf{U}_r$ then reads
\begin{equation}
	\label{eq:aRS}
	\left\{
  	\begin{array}{rl}
  	\dfrac{\partial \mathbf{U}}{\partial t}+\dfrac{\partial \mathbf{F}_{\n}(\mathbf{U})}{\partial x_{\n}}&=\mathbf{0},\\
    \mathbf{U}(x_\n, t=0) &=
  	\begin{cases}
   	 	\mathbf{U}_l, ~~\text{if}~~ x_\n \leq 0,\\
    	\mathbf{U}_r, ~~\text{if}~~ x_\n > 0,
  	\end{cases}
  \end{array}
  \right.
\end{equation}
and is supplemented with the entropy inequality
\begin{equation}
  \label{eq:entropie}
  \frac{\partial \rho \eta}{\partial t} +\frac{\partial }{\partial x_{\n}}(\rho \eta v_\n) \geq 0.
\end{equation}
\begin{figure}
  \begin{center}
    \includegraphics[width=0.45\textwidth]{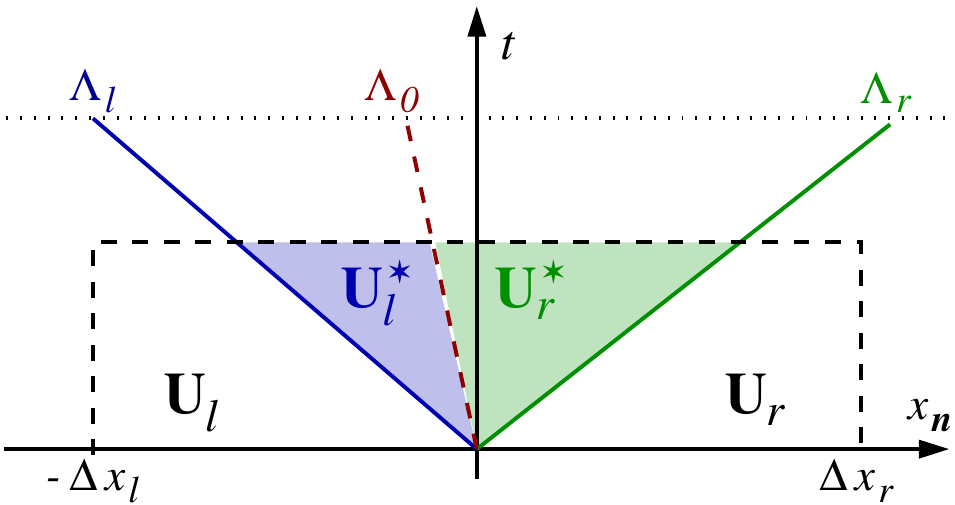}
    \hspace{0.5cm}
	\includegraphics[width=0.3\textwidth]{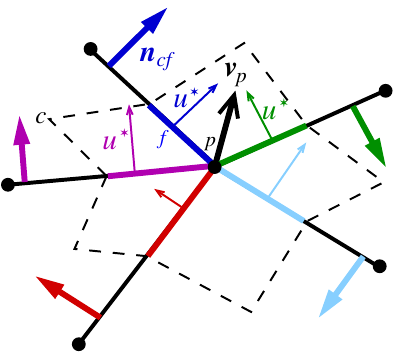}
  \caption{
  Left: simple three-wave approximate Riemann solver for \eqref{eq:aRS}, in Eulerian coordinates, in the normal direction $x_\n$, between two constant states $\mathbf{U}_l$ and $\mathbf{U}_r$. The approximate Riemann solution consists of three waves of speeds $\Lambda_l$, $\Lambda_0$, $\Lambda_r$ separating two constant intermediate states $\mathbf{U}_l^\star $ and $\mathbf{U}_r^\star $ ---
  Right: nodal solver around node $p$.
	The nodal velocity $\mathbf{v}_p$ is projected onto the normal $\n_{pf}$ of each subface $f$, so that the contact velocity of the corresponding Riemann problem is $v_{\n}^\star=\mathbf{v}_p\cdot\n_{pf}$. $\mathbf{v}_p$ is computed so as to ensure conservation around the node.
  }\label{fig:RP}
\end{center}
\end{figure}

\subsubsection{Simple Riemann solver, jump relations and nodal solver}
The approximate solution $\mathbf{U}_{\mathrm{RP}}$ of the Riemann problem \eqref{eq:aRS}, made of three ordered waves of speeds $\Lambda_l < \Lambda_0 < \Lambda_r$, is illustrated in figure~\ref{fig:RP}-left and reads
\begin{equation}
  \mathbf{U}_{\mathrm{RP}} \left (\mathbf{U}_l,\mathbf{U}_r,\frac{x_\n}{t} \right) =
  \begin{cases}
    \mathbf{U}_l \quad \text{if} \quad  \frac{x_\n}{t} \leq {\Lambda}_l,\\
    \mathbf{U}_l^\star  \quad \text{if} \quad  {\Lambda}_l < \frac{x_\n}{t} \leq \Lambda_0,\\
    \mathbf{U}_r^\star  \quad \text{if} \quad  \Lambda_0 < \frac{x_\n}{t} \leq {\Lambda}_r,\\
    \mathbf{U}_r \quad \text{if} \quad  {\Lambda}_r < \frac{x_\n}{t}.
  \end{cases}
\end{equation}
The solution consists of the two initial states $\mathbf{U}_l$ and $\mathbf{U}_r$, and of the two unknown intermediate states $\mathbf{U}_l^\star$ and $\mathbf{U}_r^\star$, written in the general form
\begin{equation}
  \mathbf{U}_l = \begin{pmatrix}
    \rho_l\\
    \rho_l v_{\n,l}\\
    \rho_l v_{\mathbf{t},l}\\
    \rho_l E_l\\
  \end{pmatrix},
  \quad
  \mathbf{U}_l^\star  = \begin{pmatrix}
    \rho_l^\star \\
    \rho_l^\star v_{\n,l}^\star \\
    \rho_l^\star v_{\mathbf{t},l}^\star \\
    \rho_l^\star E_l^\star \\
  \end{pmatrix},
  \quad
  \mathbf{U}_r^\star  = \begin{pmatrix}
    \rho_r^\star \\
    \rho_r^\star v_{\n,r}^\star\\
    \rho_r^\star v_{\mathbf{t},r}^\star \\
    \rho_r^\star E_r^\star \\
  \end{pmatrix},
  \quad
  \mathbf{U}_r = \begin{pmatrix}
    \rho_r\\
    \rho_r v_{\n,r}\\
    \rho_r v_{\mathbf{t},l}\\
    \rho_r E_r\\
  \end{pmatrix}.
\end{equation}
The fluxes $\mathbf{F}^-_{lr}$ and $\mathbf{F}^+_{lr}$, located respectively on the left and on the right of the interface ($x_\n = 0^{-}$ and $x_\n = 0^{+}$), are obtained by integrating the conservation laws over $(-\infty, 0^-]\times[0,t]$ and $[0^+, +\infty)\times[0,t]$ respectively.
Their expressions are
\begin{eqnarray}
  \mathbf{F}^-_{lr} &=& \mathbf{F}_l - \Lambda_l^{(-)}(\mathbf{U}_l^\star  - \mathbf{U}_l) - \Lambda_0^{(-)}(\mathbf{U}_r^\star  - \mathbf{U}_l^\star ) - \Lambda_r^{(-)}(\mathbf{U}_r - \mathbf{U}_r^\star ),
  \label{eq:lflux} \\
  \mathbf{F}^+_{lr} &=& \mathbf{F}_r - \Lambda_l^{(+)}(\mathbf{U}_l^\star  - \mathbf{U}_l) - \Lambda_0^{(+)}(\mathbf{U}_r^\star  - \mathbf{U}_l^\star ) - \Lambda_r^{(+)}(\mathbf{U}_r - \mathbf{U}_r^\star ),
  \label{eq:rflux}
\end{eqnarray}
where, for any real number $x$, $x^{(-)} = (|x|-x)/2$ and $x^{(+)} = (|x|+x)/2$, so that $x^{(+)}+x^{(-)}=|x|$ and  $x^{(+)}-x^{(-)}=x$.
Let us impose the conservation (Rankine--Hugoniot) jump relations across the left and right waves
\begin{eqnarray}
\label{eq:leftRH}
  -\Lambda_l(\mathbf{U}_l^\star  - \mathbf{U}_l) + \mathbf{F}_l^\star  - \mathbf{F}_l &=& \mathbf{0}, \\
\label{eq:rightRH}
  -\Lambda_r(\mathbf{U}_r - \mathbf{U}_r^\star ) + \mathbf{F}_r - \mathbf{F}_r^\star &=& \mathbf{0}.
\end{eqnarray}
Using \eqref{eq:lflux}--\eqref{eq:rightRH}, the difference between the fluxes $\mathbf{F}^+_{lr}$ and $\mathbf{F}^-_{lr}$ writes
\begin{equation}
\begin{array}{rllll}
  \mathbf{F}^+_{lr} - \mathbf{F}^-_{lr}
  	&= \mathbf{F}_r - \mathbf{F}_l
  	&- \Lambda_l(\mathbf{U}_l^\star  - \mathbf{U}_l)
  	&- \Lambda_0(\mathbf{U}_r^\star  - \mathbf{U}_l^\star )
  	&- \Lambda_r(\mathbf{U}_r - \mathbf{U}_r^\star ) \\
  	&= \mathbf{F}_r - \mathbf{F}_l
  	&-( \mathbf{F}_l^\star  - \mathbf{F}_l )
  	&-\Lambda_0(\mathbf{U}_r^\star  - \mathbf{U}_l^\star )
  	&-( \mathbf{F}_r - \mathbf{F}_r^\star )
  	\\
  	&= \mathbf{F}_r^\star -\mathbf{F}_l^\star
  	&&- \Lambda_0 (\mathbf{U}_r^\star  - \mathbf{U}_l^\star ).
\end{array}
\label{eq:diffflux}
\end{equation}
\begin{remark}
Imposing the jump relation across the central wave as well,
\begin{equation}
  -\Lambda_0(\mathbf{U}_r^\star  - \mathbf{U}_l^\star ) + \mathbf{F}_r^\star  - \mathbf{F}_l^\star = \mathbf{0},
  \label{eq:centraljr}
\end{equation}
yields a classical conservative FV scheme, since substituting \eqref{eq:centraljr} into \eqref{eq:diffflux} gives $\mathbf{F}^+_{lr}-\mathbf{F}^-_{lr} = \mathbf{0}$.
\end{remark}
Using \eqref{eq:flux_u_plus_lag}, we write
\begin{equation}
	\mathbf{F}_l = \mathbf{F}_\n(\mathbf{U}_l) = v_{\n,l}\mathbf{U}_l + p_l\mathbf{L}(\mathbf{U}_l)
	\quad \text{and} \quad
	\mathbf{F}_r = \mathbf{F}_\n(\mathbf{U}_r) = v_{\n,r}\mathbf{U}_r +  p_r\mathbf{L}(\mathbf{U}_r),
	\label{eq:dcp1}
\end{equation}
where we recall that $\mathbf{L}(\mathbf{U}_l)=(0,1,0,v_{\n,l})^t$
and $\mathbf{L}(\mathbf{U}_r)=(0,1,0,v_{\n,r})^t$.
Accordingly, we assume that the intermediate fluxes have the same structure
\begin{equation}
	\mathbf{F}_l^\star  = v_{\n,l}^\star  \mathbf{U}_l^\star  + p_l^\star\mathbf{L}(\mathbf{U}_l^\star)
	\quad \text{and} \quad
	\mathbf{F}_r^\star  = v_{\n,r}^\star  \mathbf{U}_r^\star +  p_r^\star\mathbf{L}(\mathbf{U}_r^\star),
	\label{eq:dcp2}
\end{equation}
with $\mathbf{L}(\mathbf{U}_l^\star)=(0,1 ,0, v_{\n,l}^\star )^t$ and
$\mathbf{L}(\mathbf{U}_r^\star)=(0,1,0, v_{\n,r}^\star)^t$.
Substituting \eqref{eq:dcp2} into \eqref{eq:diffflux} we get
\begin{equation}
  \mathbf{F}^+_{lr} - \mathbf{F}^-_{lr} =
   (v_{\n,r}^\star  - \Lambda_0)\mathbf{U}_r^\star -(v_{\n,l}^\star -\Lambda_0)\mathbf{U}_l^\star
  + p_r^\star\mathbf{L}(\mathbf{U}_r^\star)-p_l^\star\mathbf{L}(\mathbf{U}_l^\star).
  \label{eq:diffflux2}
\end{equation}
To simplify \eqref{eq:diffflux2}, we make the \underline{hypothesis} that there exists a unique normal velocity $v_{\n,lr}^\star$ in the star regions, which is moreover equal to the speed of the contact discontinuity:
  \begin{equation}
  	\label{eq:single_vel}
    v_{\n,lr}^\star := v_{\n,l}^\star  = v_{\n,r}^\star  = \Lambda_0.
  \end{equation}
Under this hypothesis, $\mathbf{L}(\mathbf{U}_l^\star)=\mathbf{L}(\mathbf{U}_r^\star)=(0,1,0, v_{\n,lr}^\star)^t\equiv \mathbf{L}^\star_{lr}$ and \eqref{eq:diffflux2} becomes
\begin{equation}
  \mathbf{F}^+_{lr} - \mathbf{F}^-_{lr} = (p_r^\star -p_l^\star ) \mathbf{L}^\star_{lr}.
  \label{eq:diffflux3}
\end{equation}
The resulting FV scheme is still not conservative in the classical sense,
because in general $p_r^\star \neq p_l^\star$.
It remains to determine the left and right star pressures. \\

\subsubsection{Intermediate pressures}
First of all, let us introduce the Lagrangian wave speeds, obtained from the first (mass) components of the jump relations \eqref{eq:leftRH}--\eqref{eq:rightRH} together with \eqref{eq:dcp1}--\eqref{eq:dcp2}:
\begin{equation}
	\lambda_l := \rho_l^\star (v_{\n,lr}^\star - \Lambda_l) = \rho_l(v_{\n,l} - \Lambda_l)
	~~~~\text{and}~~~~
	\lambda_r := \rho_r^\star (\Lambda_r - v_{\n,lr}^\star) = \rho_r(\Lambda_r - v_{\n,r}).
	\label{eq:lagws}
\end{equation}
Notice that $\lambda_l$ and $\lambda_r$ are still unknown at this stage, since $\Lambda_l$ and $\Lambda_r$ are. Moreover, owing to \eqref{eq:single_vel}, the Lagrangian speed of the central wave consistently vanishes: $\lambda_0=\rho_l^\star (v_{\n,lr}^\star - \Lambda_0)=\rho_r^\star (\Lambda_0 - v_{\n,lr}^\star)=0$.\\
The left and right jump relations \eqref{eq:leftRH}--\eqref{eq:rightRH} recast into
\begin{equation}
  (\Lambda_l-v_{\n,lr}^\star)\mathbf{U}_l^\star  - (\Lambda_l-v_{\n,l})\mathbf{U}_l =
  \begin{pmatrix}
    0\\
    p_l^\star  - p_l\\
    0\\
    p_l^\star v_{\n,lr}^\star - p_l v_{\n,l}
  \end{pmatrix}
  ~~~~\text{and}~~~~
  (\Lambda_r-v_{\n,lr}^\star)\mathbf{U}_r^\star  - (\Lambda_r-v_{\n,r})\mathbf{U}_r =
  \begin{pmatrix}
    0\\
    p_r^\star  - p_r\\
    0\\
    p_r^\star v_{\n,lr}^\star - p_r v_{\n,r}
  \end{pmatrix}.
  \label{eq:secondjr}
\end{equation}
From the second components of \eqref{eq:secondjr} and using \eqref{eq:lagws}, we obtain the left and right intermediate pressures
\begin{equation}\label{eq:pstarL_pstarR}
  p_l^\star  = p_l - \lambda_l (v_{\n,lr}^\star - v_{\n,l})
  ~~~~\text{and}~~~~
  p_r^\star  = p_r + \lambda_r (v_{\n,lr}^\star - v_{\n,r}).
\end{equation}
Hence, once $\lambda_l$, $\lambda_r$ and $v_{\n,lr}^\star$ are determined, so are the intermediate pressures.

\subsubsection{Intermediate velocity}
Let us now determine the intermediate velocity $v_{\n,lr}^\star$.
Thanks to \eqref{eq:pstarL_pstarR}, the pressure jump appearing in \eqref{eq:diffflux3} can be written as
\begin{eqnarray}
	\nn
	p_r^\star -p_l^\star = p_r-p_l + \lambda_r (v_{\n,lr}^\star - v_{\n,r})+\lambda_l (v_{\n,lr}^\star - v_{\n,l})
	&=& \left(\lambda_r + \lambda_l\right)
	\left(  \Frac{p_r-p_l}{\lambda_l + \lambda_r}
	+\Frac{\lambda_r}{\lambda_l + \lambda_r}(v_{\n,lr}^\star - v_{\n,r})
	+\Frac{\lambda_l}{\lambda_l + \lambda_r}(v_{\n,lr}^\star - v_{\n,l})
	\right) \\
	\nn
	&=& \left(\lambda_r + \lambda_l\right)
	\left( v_{\n,lr}^\star- \left[  -\Frac{p_r-p_l}{\lambda_l + \lambda_r}
	+\Frac{\lambda_r v_{\n,r}+\lambda_l v_{\n,l}}{\lambda_l + \lambda_r}\right]
	\right),
\end{eqnarray}
so that
\begin{equation} \label{eq:pstar_pstar}
  p_r^\star -p_l^\star  = \left(\lambda_l + \lambda_r\right) \left(v_{\n,lr}^\star - \overline{v_{\n,lr}^\star}\right),
\end{equation}
where $\overline{v_{\n,lr}^\star}$ is the contact velocity of the classical two-point (acoustic) solver, defined as
\begin{equation} \label{eq:ubar_God}
  \overline{v_{\n,lr}^\star} := \frac{\lambda_r v_{\n,r} + \lambda_l v_{\n,l}}{\lambda_r + \lambda_l}
  - \frac{p_r - p_l}{\lambda_r + \lambda_l}.
\end{equation}
Substituting \eqref{eq:pstar_pstar} into \eqref{eq:diffflux3} yields the flux difference
\begin{equation}
  \mathbf{F}^+_{lr} - \mathbf{F}^-_{lr} = \left(\lambda_r + \lambda_l\right) \left(v_{\n,lr}^\star - \overline{v_{\n,lr}^\star}\right) \mathbf{L}^\star_{lr},
  \label{eq:diffflux4}
\end{equation}
where we recall that $\mathbf{L}^\star_{lr}=\left(	0,	1,	0,	v_{\n,lr}^\star \right)^t.$
\begin{remark}
The obvious choice $v_{\n,lr}^\star = \overline{v_{\n,lr}^\star}$ gives $\mathbf{F}^+_{lr} - \mathbf{F}^-_{lr}=\mathbf{0}$. It yields a classical conservative two-point solver, since the intermediate states only depend on the left and right states. This classical choice is the one adopted in most cell-centered FV schemes, in which a face-based flux only depends on the states of the two cells sharing the face.
\end{remark}
Any other choice of $v_{\n,lr}^\star$ leads to $\mathbf{F}^+_{lr} - \mathbf{F}^-_{lr} \not= \mathbf{0}$, \ie to an FV scheme which is \apriori not conservative in the classical sense.
However, adapting \eqref{eq:conservation_node} to the local notation, the node-based conservation is retrieved if
\begin{equation}
  \forall p \in \mathcal{P}, \quad \sum_{f \in \mathcal{SF}(p)} l_{pf}(\mathbf{F}_{pf}^+ - \mathbf{F}_{pf}^-) = \mathbf{0}.
  \label{eq:nbcc0}
\end{equation}
Contrarily to the beginning of the section, where the interface was referred to by the left and right indices, we now identify the interface by the indices $pf$ of the subface $f \in \mathcal{SF}(p)$ of point $p$;
the subface $f\in \mathcal{SF}(p)$ defines the left ($l$) and right ($r$) states/cells on each side of $f$.
With the notation of Section~\ref{ssec:conservation}, $l_{pf}=l_{pcf}$, $\mathbf{F}^-_{pf}=\overline{\F}_{pcf}$ and $\mathbf{F}^+_{pf}=-\overline{\F}_{pdf}$, $c$ and $d$ being the left and right cells of $f$, so that \eqref{eq:nbcc0} is exactly \eqref{eq:conservation_node}.
Substituting \eqref{eq:diffflux4} into \eqref{eq:nbcc0}, the node-based conservation condition becomes
\begin{equation}
  \forall p \in \mathcal{P}, \qquad  \sum_{f \in \mathcal{SF}(p)} l_{pf}
    \left(\lambda_r + \lambda_l\right) \left(v_{\n,lr}^\star - \overline{v_{\n,lr}^\star}\right)\mathbf{L}^\star_{lr}
    \equiv
    \sum_{f \in \mathcal{SF}(p)} l_{pf}
    \left(\lambda_{pf,r} + \lambda_{pf,l} \right) \left(v_{\n,pf}^\star - \overline{v_{\n,pf}^\star}\right)\mathbf{L}^\star_{pf}
    = \mathbf{0}.
\label{eq:nbc1}
\end{equation}
The second central \underline{hypothesis} \cite{Gallice2022} states that the contact velocities of all the Riemann problems of the subfaces around a point are the projections of a single velocity vector $\mathbf{v}_p$ onto the normals of these subfaces, see figure~\ref{fig:RP}-right. Hence these contact velocities are not independent but satisfy
\begin{equation}
    \forall p \in \mathcal{P}, \qquad \forall f \in \mathcal{SF}(p), \qquad v_{\n,pf}^\star  = \mathbf{v}_p \cdot \n_{pf}.
    \label{eq:velproj}
\end{equation}
Notice that the velocity vector $\mathbf{v}_p$ remains to be determined.
Under this hypothesis, the node-based conservation condition \eqref{eq:nbc1} reduces to
\begin{equation}
	\forall p \in \mathcal{P}, \qquad
	\sum_{f \in \mathcal{SF}(p)} l_{pf}
	\left(\lambda_{pf,r} + \lambda_{pf,l} \right)  \left( \mathbf{v}_p \cdot \n_{pf}  - \overline{v_{\n,pf}^\star}\right)\mathbf{L}^\star_{pf}  = \mathbf{0},
    \label{eq:fullnbc}
\end{equation}
with $\mathbf{L}^\star_{pf}=(	0,	1,	0,	\mathbf{v}_p \cdot \n_{pf} )^t$.
Since the vectors $\mathbf{L}^\star_{pf}$ are expressed in the local bases $(\n_{pf},\mathbf{t}_{pf})$, the momentum component of \eqref{eq:fullnbc} must be written in the global frame, where the second component of $\mathbf{L}^\star_{pf}$ corresponds to the vector $\n_{pf}$. We thus recast it
into a $\mathrm{d}\times \mathrm{d}$ local linear system at node $p$
\begin{equation}
	\forall p \in \mathcal{P}, \qquad  	  \mathbb{M}_p \mathbf{v}_p = \mathbf{R}_p,
  \label{eq:linsys}
\end{equation}
with
\begin{equation}
  \mathbb{M}_p = \sum_{f \in \mathcal{SF}(p)} l_{pf} \, \left(\lambda_{pf,r} + \lambda_{pf,l} \right) (\n_{pf} \otimes \n_{pf}),
  \qquad \text{and} \qquad
  \mathbf{R}_p = \sum_{f \in \mathcal{SF}(p)} l_{pf} \, \left(\lambda_{pf,r} + \lambda_{pf,l} \right)  \overline{v_{\n,pf}^\star}\,\n_{pf}.
\end{equation}
The mass and tangential momentum components of \eqref{eq:fullnbc} vanish identically, and its energy component is nothing but $\mathbf{v}_p\cdot(\mathbb{M}_p \mathbf{v}_p - \mathbf{R}_p)$; hence \eqref{eq:linsys} implies that all the components of \eqref{eq:fullnbc} are satisfied.
The matrix $\mathbb{M}_p$ is symmetric positive semi-definite; it is definite, hence invertible, as soon as $\lambda_{pf,l}+\lambda_{pf,r}>0$ and the normals $\n_{pf}$, $f\in\mathcal{SF}(p)$, span $\mathbb{R}^2$, which is always the case at an interior node of a non-degenerate mesh. Solving this local system at each point thus provides a unique velocity vector $\mathbf{v}_p$. Projecting $\mathbf{v}_p$ onto the subface normals with \eqref{eq:velproj} gives the contact velocities $v_{\n,pf}^\star$ of all the Riemann problems around node $p$.
Once all the $v_{\n,pf}^\star$ are known, all the unknowns of the Riemann problems around the node can be determined.
\begin{remark}
Rewriting the left and right jump relations \eqref{eq:secondjr} as functions of the star velocity $v_{\n,lr}^\star$
given by the nodal solver, the remaining unknowns are determined provided that the wave speeds $\Lambda_{l}$ and $\Lambda_{r}$ are given:
\begin{equation}
  \begin{cases}
    \rho_l^\star  = \rho_l \Frac{\Lambda_l - v_{\n,l}}{\Lambda_l - v_{\n,lr}^\star},\\
    p_l^\star  = p_l - \rho_l(v_{\n,l} - \Lambda_l)(v_{\n,lr}^\star - v_{\n,l}),\\
    (v_\mathbf{t})_l^\star  = (v_\mathbf{t})_l,\\
    E_l^\star  = E_l + (v_{\n,lr}^\star - v_{\n,l})\left(v_{\n,lr}^\star - \Frac{p_l}{\rho_l(v_{\n,l}-\Lambda_l)} \right),
  \end{cases}
  \qquad \text{and} \qquad
  \begin{cases}
    \rho_r^\star  = \rho_r \Frac{\Lambda_r - v_{\n,r}}{\Lambda_r - v_{\n,lr}^\star},\\
    p_r^\star  = p_r - \rho_r(v_{\n,r} - \Lambda_r)(v_{\n,lr}^\star - v_{\n,r}),\\
    (v_\mathbf{t})_r^\star  = (v_\mathbf{t})_r,\\
    E_r^\star  = E_r + (v_{\n,lr}^\star - v_{\n,r})\left(v_{\n,lr}^\star + \Frac{p_r}{\rho_r(\Lambda_r-v_{\n,r})} \right).
  \end{cases}
  \label{eq:finaljr}
\end{equation}
\end{remark}
As such, the Riemann solver is not conservative in the classical sense across a face, but it is locally conservative around every node in the sense of \eqref{eq:nbc1}. This Riemann solver is referred to as \underline{multi-point} because of the coupling around the node.
The last remaining unknowns are the wave speeds $\Lambda_l=\Lambda_{pf,l}$ and $\Lambda_r=\Lambda_{pf,r}$, which must be determined so that the resulting FV scheme preserves the positivity of the specific volume and of the specific internal energy, and satisfies an entropy inequality.

\subsection{Positivity conditions} \label{ssec:positivity}
The wave speeds $\Lambda$ are determined via the Lagrangian wave speeds $\lambda$ using \eqref{eq:lagws}.
This derivation can be found in \cite{Gallice2022, CGLM2021}; we briefly recall it here.
We constrain the Lagrangian wave speeds $\lambda_l$ and $\lambda_r$, from which the Eulerian wave speeds $\Lambda_l$ and $\Lambda_r$ are deduced using \eqref{eq:lagws}:
\begin{equation}
	\Lambda_l = v_{\n,lr}^\star - \Frac{\lambda_l}{\rho_l^\star} = v_{\n,l} - \Frac{\lambda_l}{\rho_l}
	~~~~\text{and}~~~~
	\Lambda_r = v_{\n,lr}^\star + \Frac{\lambda_r}{\rho_r^\star} = v_{\n,r} + \Frac{\lambda_r}{\rho_r}.
	\label{eq:Lambdas}
\end{equation}
From the first equations of \eqref{eq:finaljr}, the intermediate densities can be written as functions of the Lagrangian wave speeds $\lambda$ and of the projected nodal velocity $v_{\n,lr}^\star$:
\begin{equation}
	\rho_l^\star = \rho_l \Frac{\Lambda_l - v_{\n,l}}{\Lambda_l - v_{\n,lr}^\star}
	=  \rho_l \Frac{-\Frac{\lambda_l}{\rho_l} }{v_{\n,l} - v_{\n,lr}^\star-\Frac{\lambda_l}{\rho_l} }
	= \Frac{\lambda_l}{ v_{\n,lr}^\star-v_{\n,l} + \Frac{\lambda_l}{\rho_l} },
	\quad \text{and} \quad
	\rho_r^\star = \Frac{\lambda_r}{ v_{\n,r}- v_{\n,lr}^\star + \Frac{\lambda_r}{\rho_r} }.
\end{equation}
The strict positivity of $\rho^\star$ requires
\begin{equation}
	\lambda_l > \max\left(0,~\rho_l \left(v_{\n,l}- v_{\n,lr}^\star \right) \right)
	\qquad \text{and} \qquad
	\lambda_r > \max\left(0,~\rho_r \left(v_{\n,lr}^\star  - v_{\n,r} \right) \right).
	\label{eq:posvol}
\end{equation}
The specific internal energy is obtained by subtracting the kinetic energy from the specific total energy given in \eqref{eq:finaljr}. Since the tangential velocity is continuous across the left and right waves, the tangential part of the kinetic energy cancels out and we only write the normal part:
\begin{equation}
	\begin{array}{lccll}
\varepsilon_l^\star
= E_l^\star - \Frac12 (v_{\n,lr}^\star)^2 - \Frac12 (v_\mathbf{t})_l^2
 &=& E_l- \Frac12 (v_\mathbf{t})_l^2 &+ \, (v_{\n,lr}^\star - v_{\n,l})\left(v_{\n,lr}^\star - \Frac{p_l}{\rho_l(v_{\n,l}-\Lambda_l)} \right)  &-\, \Frac12 (v_{\n,lr}^\star)^2 \\
 &=& \left( \varepsilon_l + \Frac12 (v_{\n,l})^2 \right) &+ \, (v_{\n,lr}^\star - v_{\n,l})\left(v_{\n,lr}^\star - \Frac{p_l}{\lambda_l} \right) &-\, \Frac12 (v_{\n,lr}^\star)^2 \\
 &=& \varepsilon_l -  \Frac12 ( (v_{\n,lr}^\star)^2 - (v_{\n,l})^2)
 &+ \, (v_{\n,lr}^\star - v_{\n,l})\left(v_{\n,lr}^\star - \Frac{p_l}{\lambda_l} \right) \\
 &=& \varepsilon_l -  ( v_{\n,lr}^\star - v_{\n,l}) \left( \Frac{v_{\n,lr}^\star + v_{\n,l}}{2} \right)
 &+ \, (v_{\n,lr}^\star - v_{\n,l})\left(v_{\n,lr}^\star - \Frac{p_l}{\lambda_l} \right)
	\end{array}
\end{equation}
and finally
\begin{equation}
	\varepsilon_l^\star
	=  \varepsilon_l - \Frac{p_l}{\lambda_l}( v_{\n,lr}^\star - v_{\n,l})
	+ \Frac12 (v_{\n,lr}^\star - v_{\n,l})^2
	\qquad \text{and} \qquad
	\varepsilon_r^\star
	=  \varepsilon_r + \Frac{p_r}{\lambda_r}( v_{\n,lr}^\star - v_{\n,r})
	+ \Frac12 (v_{\n,lr}^\star - v_{\n,r})^2.
\end{equation}
Next, expressing the internal energy as a function of the densities, we obtain
\begin{equation}
	\varepsilon_l^\star = \varepsilon_l - p_l\left[\frac{1}{\rho_l^\star} - \frac{1}{\rho_l}\right] + \frac{\lambda_l^2}{2}\left[\frac{1}{\rho_l^\star} - \frac{1}{\rho_l}\right]^2
	\qquad \text{and} \qquad
	\varepsilon_r^\star = \varepsilon_r - p_r\left[\frac{1}{\rho_r^\star} - \frac{1}{\rho_r}\right] + \frac{\lambda_r^2}{2}\left[\frac{1}{\rho_r^\star} - \frac{1}{\rho_r}\right]^2,
\end{equation}
which are two quadratic functions of the specific volume jump, bounded from below by their minimum value:
\begin{equation}
	\varepsilon_l^\star \geq \varepsilon_l - \frac{1}{2}\left(\frac{p_l}{\lambda_l}\right)^2
	~~~~\text{and}~~~~
	\varepsilon_r^\star \geq \varepsilon_r - \frac{1}{2}\left(\frac{p_r}{\lambda_r}\right)^2.
\end{equation}
To ensure the positivity of the specific internal energies, $\varepsilon_l^\star>0$ and $\varepsilon_r^\star>0$, it is therefore sufficient to enforce
\begin{equation} \label{eq:lambda_constrain}
	\lambda_l > \frac{p_l}{\sqrt{2\varepsilon_l}}
	~~~~\text{and}~~~~
	\lambda_r > \frac{p_r}{\sqrt{2\varepsilon_r}}.
\end{equation}
\begin{remark}
	For a perfect gas, $(\rho a)^2 = \gamma\rho p > \frac{\gamma-1}{2}\rho p = \frac{p^2}{2\varepsilon}$; therefore condition \eqref{eq:lambda_constrain} turns into 
	$\lambda_l \geq \rho_l a_l $ and $\lambda_r \geq \rho_r a_r $ which are sufficient conditions.
\end{remark}
Gathering conditions \eqref{eq:posvol} and \eqref{eq:lambda_constrain} we get
\begin{equation}
	\lambda_l > \max\left(\frac{p_l}{\sqrt{2\varepsilon_l}} ,~\rho_l \left(v_{\n,l}- v_{\n,lr}^\star \right) \right)
	~~~~\text{and}~~~~
	\lambda_r > \max\left(\frac{p_r}{\sqrt{2\varepsilon_r}} ,~\rho_r \left(v_{\n,lr}^\star  - v_{\n,r} \right) \right),
	\label{eq:posall}
\end{equation}
(the lower bound $0$ of \eqref{eq:posvol} being implied by the first argument of the $\max$).
These lower bounds on the Lagrangian wave speeds ensure the positivity of the specific volumes and internal energies of the intermediate states.
However, they depend explicitly and non-linearly on the nodal velocity $\mathbf{v}_p$, since $v_{\n,lr}^\star=\mathbf{v}_p\cdot\n_{lr}$.
Hence the following iterative procedure, which in practice requires only a few iterations, is used:
\begin{enumerate}
\item[0.] Compute $\overline{v_{\n,lr}^\star}$ with \eqref{eq:ubar_God} using $\lambda_l = \rho_l a_l$ and $\lambda_r = \rho_r a_r$.
\item[1.] Compute  $\lambda_l = \max \left(\rho_l a_l,~~ \rho_l \left( v_{\n,l}- \overline{v_{\n,lr}^\star}\right) \right)$ and $\lambda_r = \max \left( \rho_r a_r,~~ \rho_r \left(  \overline{v_{\n,lr}^\star}-v_{\n,r} \right) \right)$.
\item[2.] Solve the nodal linear system \eqref{eq:linsys} to obtain the nodal velocity $\mathbf{v}_p$ (and $v_{\n,lr}^\star=\mathbf{v}_p\cdot \n_{lr}$).
\item[3.] If conditions \eqref{eq:posall} are fulfilled, then \underline{exit}.
\item[4.] Otherwise, reset $\lambda_l = \max\left(\rho_l a_l, \, \frac{p_l}{\sqrt{2\varepsilon_l}} ,~\rho_l \left(v_{\n,l}- v_{\n,lr}^\star \right) \right)$ and $\lambda_r = \max\left(\rho_r a_r, \, \frac{p_r}{\sqrt{2\varepsilon_r}} ,~\rho_r \left(v_{\n,lr}^\star  - v_{\n,r} \right) \right)$.
\item[5.] Go back to step 2.
\end{enumerate}
Usually, two iterations of a fixed-point algorithm are sufficient.
A condition ensuring an entropy inequality for the intermediate states can also be derived.
As for the positivity constraints above, the entropy inequality adds another constraint on the Lagrangian and Eulerian wave speeds, see \cite{Gallice2022, CGLM2021} for the derivation and further details.
\subsection{Final form of the numerical fluxes} \label{ssec:finalMPflux}
The MP flux has already been given in \eqref{eq:lflux} with the local notation $\mathbf{F}^-_{lr}$. Using $\mathbf{F}^-_{lr}=\frac12(\mathbf{F}^-_{lr}+\mathbf{F}^+_{lr})-\frac12(\mathbf{F}^+_{lr}-\mathbf{F}^-_{lr})$, together with \eqref{eq:lflux}--\eqref{eq:rflux} and \eqref{eq:diffflux4}, it reads 
\begin{eqnarray}
    \nonumber
	\overline{\mathbf{F}}_{pcf}^{MP}
	= \Frac{1}{2} \left[ \mathbb{F}(\U_c) + \mathbb{F}(\U_d) \right]\n_{pcf}
	&-& \Frac{1}{2} \left[ |\Lambda_c|(\mathbf{U}_c^\star  - \mathbf{U}_c) + |\Lambda_0| (\mathbf{U}_d^\star  - \mathbf{U}_c^\star ) + |\Lambda_d|(\mathbf{U}_d - \mathbf{U}_d^\star ) \right]  \\
	&-& \Frac{\lambda_{pcf} + \lambda_{pdf}}{2} \left[ \v_p \cdot \n_{pcf} - \overline{v_{\n,cd}^\star} \right] \mathbf{L}_{pcf},
	\label{eq:fluxMP}
\end{eqnarray}
where $\overline{v_{\n,cd}^\star}$ is defined by \eqref{eq:ubar_God} with $(l,r)=(c,d)$, $\Lambda_0=\v_p \cdot \n_{pcf}$, and $\mathbf{L}_{pcf}=(0,1,0,\v_p \cdot \n_{pcf}  )^t$.
While the first term of the right-hand side is local to the face, the second and third ones are multi-dimensional because $\v_p$ is involved in the computation of $\Lambda$ and of the intermediate states $\U^\star$.
Indeed, recall that in our approach the Eulerian wave speeds $\Lambda$ in \eqref{eq:Lambdas} are functions of the Lagrangian ones, $\lambda$, which depend on $\v_p$ through \eqref{eq:posall}. \\
From \eqref{eq:lflux}, a 2P flux is easily retrieved by enforcing $p^\star_c=p^\star_d$, \ie $v^\star_{\n,cd}=\overline{v_{\n,cd}^\star}$, which yields
\begin{eqnarray}
	\overline{\mathbf{F}}_{pcf}^{2P} \equiv \overline{\mathbf{F}}_{cf}
	= \Frac{1}{2} \left[ \mathbb{F}(\U_c) + \mathbb{F}(\U_d) \right]\n_{cf}
	- \Frac{1}{2} \left[ |\Lambda_c|(\mathbf{U}_c^\star  - \mathbf{U}_c) + |\Lambda_0 |(\mathbf{U}_d^\star  - \mathbf{U}_c^\star ) + |\Lambda_d|(\mathbf{U}_d - \mathbf{U}_d^\star ) \right],
	\label{eq:flux2P}
\end{eqnarray}
where the Eulerian wave speeds $\Lambda$ and the intermediate states $\mathbf{U}^\star$ now only involve the data of the two cells $c$ and $d$.
Notice that we then have $\overline{\mathbf{F}}_{pcf} \equiv \overline{\mathbf{F}}_{qcf}$, where $q$ is the other end-point of face $f$.

\subsection{Time-step control} \label{ssec:dt}
The time step $\Delta t$ is controlled via a so-called CFL condition ensuring that 
$\U_c^{n+1}$ is a convex combination of $\U_c^n$ and intermediate states $\U^\star_k$ produced by the Riemann solvers, see appendix and \cite{Delmas2026}. One obtains the following sufficient condition
\bea \label{eq:dt}
    \Delta t \leq \CFL \min_c \left( \Frac{|\omega_c|}{\Sum_{\x_p\in\mathcal{P}(c)}\Sum_{f\in\mathcal{SF}(pc)} l_{pcf}\,\Lambda_{pcf,l}^{(-)}} \right) ,
\eea
where the $\CFL$ number is a positive safety factor strictly less than one.

\subsection{Discussion} \label{ssec:discussion}
Let us gather in this section several remarks and comments to prepare the 3rd-order extension of the scheme. \\

\textbf{Degeneracy MP$\rightarrow$2P.}
    \eqref{eq:fluxMP} degenerates to \eqref{eq:flux2P} if only the data of the two cells sharing a face are considered in the nodal solver.
    Indeed, in this case the nodal system reduces to its projection onto $\n_{pcf}$, whose solution satisfies $\v_p \cdot \n_{pcf} = \overline{v_{\n,cd}^\star}$ (the tangential component of $\v_p$ being irrelevant then).

\textbf{Quadrature rule $\Longleftrightarrow$ face splitting.}
	The flux integral along a face $[a,b]$ in \eqref{eq:fvsub} is in fact approximated by a simple two-point quadrature rule. Indeed the two end-points of the face are considered as quadrature points, and this quadrature (trapezoidal) rule is second-order accurate as:
	\begin{equation}
		\Int_{[a,b]} h(s)\, \mathrm{d}s \simeq \Frac{l_{ab}}{2} h(a) + \Frac{l_{ab}}{2} h(b), \qquad l_{ab} = \| b-a \|.
	\end{equation}
	For the face $f\in \mathcal{F}(c)$ between cells $c$ and $d$, with end-points $\x_p, \x_q\in \mathcal{P}(c)\cap\mathcal{P}(d)$,
	this quadrature rule can be reinterpreted as the splitting of $f$ into two subfaces
	of length $l_f/2$, which is exactly the length of the two subfaces, $l_{pcf}$ and $l_{qcf}$.
	Hence \eqref{eq:fvsub} can be rewritten as
	\begin{eqnarray}
		\label{eq:fvsub2}
		\int_{\partial \omega_c} \mathbb{F}(\mathbf{U}^{n})\n\,\mathrm{d}s
		&=&  \sum_{f \in \mathcal{F}(c)} \int_{f=[\x_p, \x_q]} \mathbb{F}(\mathbf{U}^{n})\n\,\mathrm{d}s
		\simeq \sum_{f \in \mathcal{F}(c)} \left( \Frac{l_{f}}{2} \overline{\mathbf{F}}_{pcf} + \Frac{l_{f}}{2} \overline{\mathbf{F}}_{qcf} \right)
		\equiv \sum_{\x_p\in\mathcal{P}(c)}\sum_{f \in \mathcal{SF}(pc)} l_{pcf} \overline{\mathbf{F}}_{pcf}.
	\end{eqnarray}
\begin{figure}
  \begin{center}
    \includegraphics[width=0.325\textwidth]{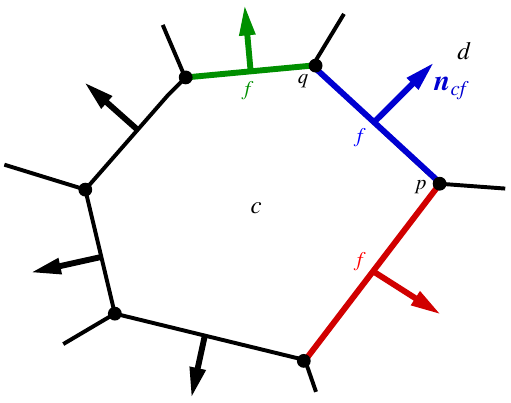}
    \includegraphics[width=0.325\textwidth]{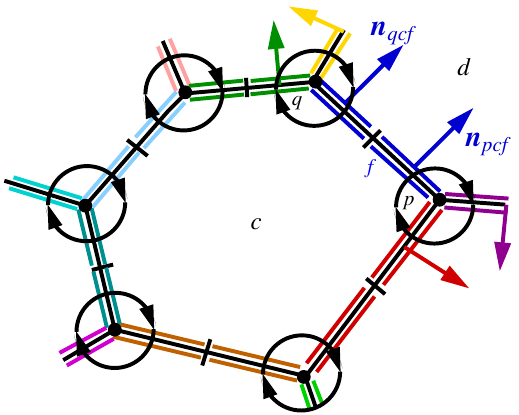}
    \includegraphics[width=0.325\textwidth]{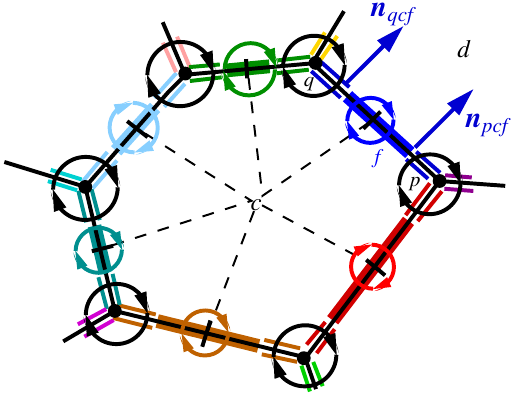} \\
    \textbf{(a)} \hspace{5cm} \textbf{(b)} \hspace{5cm} \textbf{(c)}
  \caption{
\textbf{(a)} Sketch of the classical FV scheme, with a unique flux across each face (color) ---
\textbf{(b)} Sketch of the MP FV scheme, with discontinuous half-face fluxes and nodal solvers (circular arrows) ---
\textbf{(c)} Sketch of the third-order MP FV scheme. The colored circular arrows represent the degenerate nodal solvers, which produce a continuous flux at the face centers (thick colored lines), while the multi-point nodal solvers (black circular arrows) produce discontinuous fluxes at the two end-points of each face (discontinuous colored lines across the faces).
  }
\label{fig:2PMP_bis}
\end{center}
\end{figure}

\begin{figure}
	\begin{center}
		\includegraphics[width=0.4\textwidth]{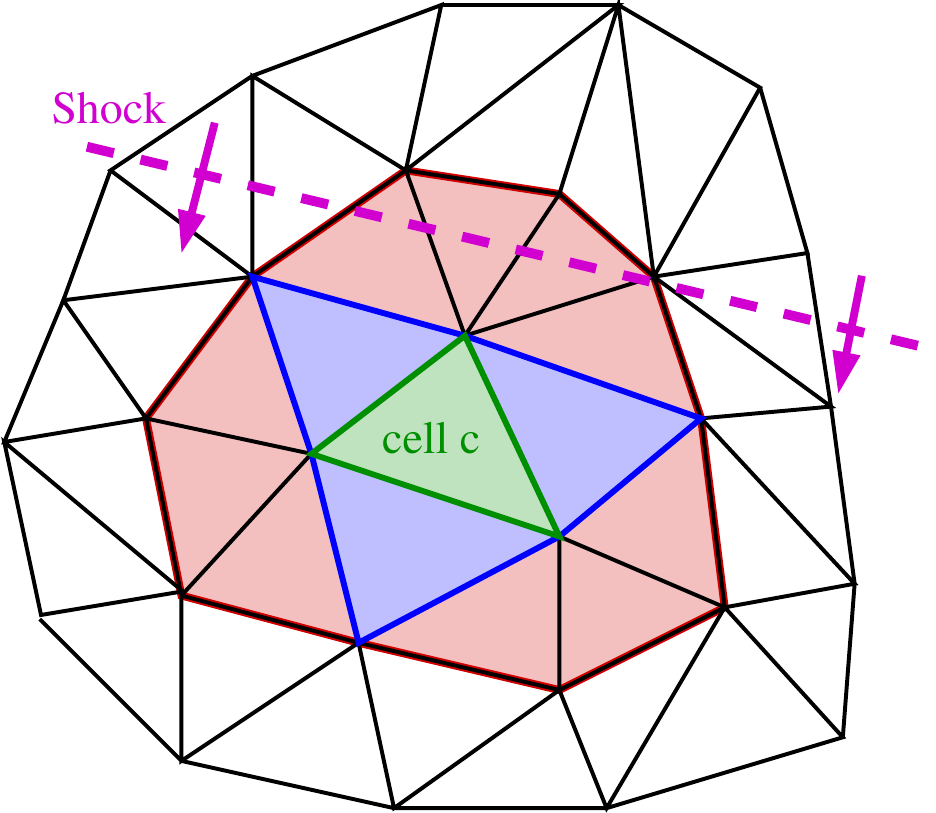}
		\caption{
		Neighbors participating in the explicit first-order FV evolution of the current cell (green) over one time step,
		for a triangular mesh ---
		two-point face-based (blue) and multi-point node-based (red) neighbourhoods.
		If a shock wave comes from above, depending on the mesh topology, the two-point scheme
		acting on the current cell may not ``see'' the shock,
		whereas the multi-point scheme, thanks to its node-based neighborhood, does.
		}
		\label{fig:neighborhood}
	\end{center}
\end{figure}

\textbf{Choice of Riemann solver.}
Many FV schemes based on a 2P flux are available; they mainly differ by the choice of the Riemann solver (exact, approximate, simple\ldots) and of the wave speed estimates. Among them, let us cite the Rusanov flux, which is robust but rather dissipative \cite{Rusanov}, the HLLC flux, which is less dissipative but prone to the carbuncle instability \cite{Toro_1994,toro-book}, the Roe flux, which is not a simple Riemann solver and requires some \textit{ad hoc} fixes \cite{Roe_1981}, and many others, see \cite{toro-book, liska2003comparison} for further examples and comparisons. 
Whatever their internal structure and wave speed definition, all these Riemann solvers, including the ``Degenerate MP'' version \eqref{eq:flux2P} of the solver described in this section, compute the numerical flux across a face using only the data of the two cells sharing the face, see figure~\ref{fig:neighborhood};
hence the name `two-point flux' (2P).

\textbf{Node- and face-based neighbourhood.}
	With such 2P schemes, in 2D and 3D, a cell which does not share a face with the current one does not participate in the flux evaluation at first order. We conjecture that this may be a source of instability or inaccuracy, especially when discontinuous solutions have to be captured. Notice that there exist meshes for which the face-based and node-based neighbourhoods coincide, such as Voronoi polygonal meshes (in which, generically, exactly three cells meet at each vertex in 2D). However, for most meshes this is not the case, see for instance the triangular mesh in figure~\ref{fig:neighborhood} where 
    the face-based neighbourhood consists of the blue cells, while 
    the node-based neighbourhood comprises the red and blue cells, or any quadrangular mesh where the face-based neighbourhood does not include the corner neighbours.
\textbf{Summary.}
The MP scheme described above is illustrated in figure~\ref{fig:2PMP_bis}-\textbf{(b)}.
Let us recall that the MP FV scheme is conservative in a non-classical way: conservation holds locally around each node.
As a consequence, the neighbourhood participating in the evolution of the current cell consists of all the cells sharing at least one vertex with it, \ie the node-based neighbourhood $\mathcal{N}(c)$, see figure~\ref{fig:neighborhood}.
Whatever the cell type (triangles, polygons, \ldots), the mesh quality (anisotropic, stretched cells, \ldots) or the dimension (2D or 3D),
the same node-based neighbourhood is employed by the MP FV scheme.
The MP FV scheme is observed to be slightly more dissipative than the 2P FV scheme.
However, as observed in \cite{Gallice2022, Delmas2024} for instance, the MP FV scheme is much less sensitive to the development of pathological instabilities (\eg carbuncle) and to mesh imprinting (\eg odd-even decoupling). \\
Another non-classical feature of this MP FV scheme is that the half-face numerical flux is discontinuous across the face, from one cell to its neighbour; it corresponds to $\mathbf{F}^-_{lr}$ in \eqref{eq:lflux}. This is illustrated in figure~\ref{fig:2PMP_bis}-\textbf{(b)} by a doubled coloured line along each half-face.
Finally, the extension of this scheme to 3D and to second order of accuracy has been investigated in \cite{Delmas2024}.

\begin{remark}
    The approach displayed in figure~\ref{fig:2PMP_bis}-\textbf{(c)}, where node-based solvers are used around the nodes and face-based solvers around the faces, is similar to the composite finite volume methods \cite{boujoudar_cemracs_2024}. This approach is in fact required to deal with high-order elements where additional degrees of freedom are introduced at the edges in 2D, and at the edges and faces in 3D. The extension to these types of elements should be straightforward and is left for future work.
\end{remark}

\section{High-order extension of the Eulerian finite volume Godunov-type scheme on unstructured meshes} \label{sec:hiorder}

The FV Eulerian schemes described above are first-order accurate in space and time.
Their formal extension to higher orders of accuracy can be performed in a rather classical way, following a semi-discrete approach. First, the conservation law is averaged on each cell to get
\begin{equation*}
  \forall \omega_c\in\mathcal{C}: \quad
  |\omega_c| \Frac{\mathrm{d}}{\mathrm{d}t} \mathbf{U}_c +
  \int_{\partial \omega_c} \mathbb{F}(\mathbf{U})\mathbf{n}\,\mathrm{d}s
  =	|\omega_c| \Frac{\mathrm{d}}{\mathrm{d}t} \mathbf{U}_c +
  \sum_{f\in\mathcal{F}(c)} \int_{f} \mathbb{F}(\mathbf{U})\mathbf{n}_{cf}\,\mathrm{d}s = \mathbf{0},
\end{equation*}
where $\mathbf{n}$ is the unit outward normal to the cell boundary; in the last expression the integral has been split over the faces of the cell.
In order to get a fully discrete high-order accurate scheme, one has to introduce quadrature rules for the face integrals, to employ a suitably accurate and non-oscillatory reconstruction of the point values of the state variables, and finally to integrate the resulting system of ordinary differential equations in time with high-order scheme, for instance a Strong Stability Preserving Runge--Kutta (SSPRK) scheme.

\paragraph{Quadrature rule}
Unlike the usual choice (Gauss--Legendre points), we employ a Gauss--Lobatto quadrature rule for the face integrals. Since the end-points of the face are quadrature points, the multi-point numerical flux \eqref{eq:fluxMP} can be employed at each vertex of the mesh, while a classical two-point numerical flux is employed at the interior quadrature points of the faces.
In our high-order extensions, we use the trapezoidal rule for second order and the Simpson rule for schemes of order three and four.
The two-point flux at the face midpoints can be any 2P flux: the Rusanov, HLL or HLLC fluxes, or the two-point degeneracy \eqref{eq:flux2P} of the multi-point solver; the latter is denoted by `Degenerate MP' in the tables below and is the default choice unless otherwise stated, see figure~\ref{fig:2PMP_bis}-(c).

\paragraph{Limited reconstruction}
In order to achieve a formal high-order of accuracy, the numerical fluxes must not be evaluated on the cell averages, but on suitably accurate reconstructed point values. Let us denote by $\mathcal{R}_c(\mathbf{x})$ a polynomial defined on the cell $\omega_c$, computed from the cell averages in a suitable neighborhood of $\omega_c$, such that
\begin{itemize}
  \item[(i)] $\Frac{1}{|\omega_c|}\int_{\omega_c} \mathcal{R}_c(\mathbf{x}) \,\mathrm{d}v = \mathbf{U}_c$;
  \item[(ii)] it is ``accurate of order $r$'' in the sense that $\| \mathcal{R}_c(\mathbf{x}) - \mathbf{U}(\mathbf{x})\|_{L^\infty(\omega_c)}
  =\mathcal{O}(h^{r})$ whenever $\mathcal{R}_c$ is computed from cell averages, in the neighborhood of $\omega_c$, of a smooth function $\mathbf{U}(\mathbf{x})$;
  \item[(iii)] it is ``essentially non-oscillatory'' in the sense that it employs a space-limiting strategy to control the onset of spurious oscillations near non-smooth features of the flow;
  \item[(iv)] $\mathcal{R}_c(\mathbf{x}) \in \mathcal{A}$, \ie $\mathcal{R}_c(\mathbf{x})$ is an admissible state, at least at all the quadrature points $\x$ of $\partial\omega_c$.
  \end{itemize}
Typically, a reconstruction of order $r$ is obtained by choosing $\mathcal{R}_c\in\mathbb{P}_{r-1}$, the set of polynomials of degree at most $r-1$, but care must be taken to satisfy requirements (iii) and (iv).

\paragraph{Discrete scheme}
The semi-discrete FV formulation
can be recast into the global system
\begin{equation}\label{eq:FV_global}
  \mathbb{M}  \Frac{\mathrm{d}}{\mathrm{d}t} \mathbf{U} + \mathbf{R}(\mathbf{U}) = \mathbf{0},
\end{equation}
where
$\mathbf{U}=\left(\mathbf{U}_1, \cdots, \mathbf{U}_c, \cdots, \mathbf{U}_{N_c} \right)^t$ is the global vector of cell averages,
$\mathbb{M}$ is the constant diagonal $qN_c\times qN_c$ mass matrix whose entries are the cell areas $|\omega_c|$,
and $\mathbf{R}(\mathbf{U})=\left( \mathbf{R}_1, \cdots, \mathbf{R}_c, \cdots, \mathbf{R}_{N_c} \right)^t$ is the `residual' vector, defined by
\begin{equation}\label{eq:residual}
\mathbf{R}_c=
\Sum_{\x_p\in \mathcal{P}(c)} \Sum_{f \in \mathcal{SF}(pc)} l_{f} w_{p} \overline{\mathbf{F}}_{pcf}(\mathbf{U})
+
\Sum_{f \in \mathcal{F}(c)} \Sum_{\x_q\in \mathcal{Q}(f)}  l_{f} w_{q} \overline{\mathbf{F}}_{qf}(\mathbf{U}).
\end{equation}
In this expression, $w_p$ is the weight of the end-points in the Gauss--Lobatto quadrature,
while $\x_q$ are the interior quadrature points of face $f$, gathered in the set $\mathcal{Q}(f)$, with weights $w_q$.
For the third- and fourth-order schemes (Simpson rule), there is only one such point, the face center $\x_q=\x_f$.
$\overline{\mathbf{F}}_{pcf}(\mathbf{U})$ denotes the multi-point flux \eqref{eq:fluxMP} evaluated with the values reconstructed at the vertex $\x_p$ in each cell of $\mathcal{C}(p)$, while
$\overline{\mathbf{F}}_{qf}(\mathbf{U})$ denotes a two-point flux evaluated with the values reconstructed at the quadrature point $\x_q$ on both sides of the face. \\
The fully discrete scheme is then obtained by applying a Runge--Kutta scheme (the explicit midpoint method or the third-order SSPRK method) to \eqref{eq:FV_global} \cite{GOTTLIEB2016549}, see sections~\ref{ssec:2nd}--\ref{ssec:3rd}.

Due to the splitting in \eqref{eq:residual}, the sufficient condition on the time step \eqref{eq:dt} is modified as
\bea \label{eq:dt}
    \Delta t \leq \CFL \min_c \left( \Frac{|\omega_c|}{\Sum_{\x_p\in\mathcal{P}(c)}\Sum_{f\in\mathcal{SF}(pc)} l_{f} w_p \,\Lambda_{pcf,l}^{(-)} + 
    \Sum_{f \in \mathcal{F}(c)} \Sum_{\x_q\in \mathcal{Q}(f)}  l_{f} w_{q} \Lambda_{f,l}^{(-)}} \right) ,
\eea
where the $\CFL$ number is a positive safety factor strictly less than one.

In the following, we describe in detail the high-order reconstruction procedure, assuming that $z$ is the scalar variable to be reconstructed. For the Euler equations, the procedure is applied component-wise to the conservative variables.

\subsection{Unlimited reconstruction polynomials}
All our limited reconstructions are based on combinations of unlimited polynomials associated with their own stencils. These polynomials are computed by a least-squares procedure, which we now detail.
Let $\mathcal{S}(c)$ be a set of cells making up a stencil around the cell $\omega_c$ (with $\omega_c\in\mathcal{S}(c)$). We look for a polynomial $P(\x)\in\mathbb{P}_g$ such that
\begin{subequations}\label{eq:lsq}
\begin{align}
    \frac{1}{|\omega_c|}\int_{\omega_c} P(\x)\, \mathrm{d}v &=  z_c, \label{eq:lsq:c}
     \\
    \frac{1}{|\omega_d|}\int_{\omega_d} P(\x)\, \mathrm{d}v &=  z_d, \qquad \forall \omega_d\in\mathcal{S}(c)\setminus\{\omega_c\}, \label{eq:lsq:d}
\end{align}
\end{subequations}
where $z_c$ and $z_d$ are the cell averages, in cells $\omega_c$ and $\omega_d$, of the scalar quantity to be reconstructed.
System \eqref{eq:lsq} is uniquely solvable if the stencil $\mathcal{S}(c)$ is unisolvent for the considered polynomial space. Such a stencil is difficult to build on an unstructured grid; we therefore impose \eqref{eq:lsq:c} exactly and \eqref{eq:lsq:d} in the least-squares sense, on a stencil containing more cells than the dimension of $\mathbb{P}_g$.

Let us consider a basis $\{\psi_0=1,\psi_1,\ldots,\psi_{n_g}\}$ of the space $\mathbb{P}_g$ of polynomials of degree at most $g$ in two space variables, with $n_g=\dim\mathbb{P}_g-1=(g+1)(g+2)/2-1$, and assume that, for all $k>0$, $\psi_k$ is orthogonal to $\psi_0$, \ie has zero average on $\omega_c$. Then the polynomial
\[
P(\x) = z_c + \sum_{k=1}^{n_g} a_k \psi_k(\x),
\]
trivially satisfies the constraint \eqref{eq:lsq:c}.
The other coefficients are determined by assembling the generalized Vandermonde matrix $\mathbb{V}$ of size $|\mathcal{S}(c)\setminus\{\omega_c\}| \times n_g$, with entries
\[
\mathbb{V}_{d,k} = \frac{1}{|\omega_d|} \int_{\omega_d}\psi_k(\x)\,\mathrm{d}v.
\]
In this expression, with a slight abuse of notation, the rows are indexed by the cell index in the mesh ($d$) instead of the cell index in the stencil. The least-squares solution of \eqref{eq:lsq:d} is then
\begin{equation}
    \left[
    \begin{matrix}
    a_1\\ \vdots \\ a_{n_g}
    \end{matrix}
    \right]
    =
    (\mathbb{V}^T\mathbb{V})^{-1} \mathbb{V}^T
    \left[
    \begin{matrix}
    \vdots \\ z_d - z_c \\ \vdots
    \end{matrix}
    \right].
\end{equation}
We point out that the generalized Vandermonde matrix $\mathbb{V}$ and its pseudo-inverse $(\mathbb{V}^T\mathbb{V})^{-1} \mathbb{V}^T$ depend only on the mesh geometry and not on the data to be reconstructed; they can thus be pre-computed and stored at the beginning of the simulation. \\
The above procedure requires $\mathbb{V}$ to have rank $n_g$; this must be ensured by a careful selection of the stencil $\mathcal{S}(c)$, which is detailed below, case by case.

\subsection{Second-order scheme} \label{ssec:2nd}
Our second-order extension of the multi-point scheme follows the same general strategy as \cite{Delmas2024}, but differs in the design of the reconstruction operator, to which we bring some modifications. It is briefly described below and illustrated in figure~\ref{fig:2PMP_bis}-\textbf{(b)}.

\subsubsection{Second-order time discretization}
First, we employ the explicit midpoint method, a two-stage second-order method \cite{GOTTLIEB2016549}, which consists in computing
\begin{eqnarray}
  \nn
  \mathbf{U}^{n+1/2} &=&  \mathbf{U}^{n} - \Frac{\Delta t}{2} \; \mathbb{M}^{-1} \mathbf{R}(\mathbf{U}^n), \\
  \mathbf{U}^{n+1}    &=&  \mathbf{U}^{n} - \Delta t \; \mathbb{M}^{-1} \mathbf{R} \left(\mathbf{U}^{n+1/2} \right)
  =  \mathbf{U}^{n} - \Delta t \; \mathbb{M}^{-1} \mathbf{R}\left( \mathbf{U}^{n} - \Frac{\Delta t}{2} \; \mathbb{M}^{-1} \mathbf{R}(\mathbf{U}^n) \right).
  \label{eq:2ndorder_time}
\end{eqnarray}
One time step of this algorithm requires two evaluations of the fluxes and the storage of $\mathbf{U}^{n+1/2}$; its cost is therefore about twice the cost of one time step of the explicit first-order scheme \eqref{eq:dfv}.
\begin{remark}
  The so-called `predictor-corrector' scheme is equivalent to the above two-stage scheme since
  \begin{eqnarray}
    \nn
    \widetilde{\mathbf{U}}^{n+1} &=&  \mathbf{U}^{n} - \Delta t \; \mathbb{M}^{-1} \mathbf{R}(\mathbf{U}^n)
    \qquad \Longrightarrow \qquad
    \mathbf{U}^{n+1/2} = \Frac12 \left( \widetilde{\mathbf{U}}^{n+1}+\mathbf{U}^{n} \right), \\
    \nn
    \mathbf{U}^{n+1}    &=&  \mathbf{U}^{n} - \Delta t \; \mathbb{M}^{-1} \mathbf{R} \left(\mathbf{U}^{n+1/2}\right) =
    \mathbf{U}^{n} - \Delta t \; \mathbb{M}^{-1} \mathbf{R} \left( \mathbf{U}^{n}- \Frac{\Delta t}{2} \; \mathbb{M}^{-1} \mathbf{R}(\mathbf{U}^n)  \right).
  \end{eqnarray}
\end{remark}

Next, we choose the trapezoidal rule as face quadrature rule, so that only multi-point fluxes at the cell vertices appear in \eqref{eq:residual} (with weight $w_p=1/2$). It only remains to describe the second-order accurate non-oscillatory reconstruction procedure.

\subsubsection{Second-order space discretization} 
\label{ssec:2ndorder_space}
Second-order accuracy in space is achieved in a classical way, by a WENO-type piecewise linear reconstruction of the conservative variables $\U_c$, computed with the least-squares approach above. The reconstruction is supplemented by an \aposteriori limiting procedure which guarantees the admissibility of the reconstructed states.
In the following, we omit the time dependency: all variables are given at the discrete time $t^n$.

\paragraph{Second-order WENO reconstruction}
In every cell $c$, we compute $\Xi=|\mathcal{P}(c)|>1$ linear reconstruction polynomials $P_\xi$.
Each of $P_\xi$ has its own stencil identified to $\mathcal{N}(p)$, $p\in\mathcal{P}(c)$, defined by \eqref{eq:neighborsStencil}. In this case the index $\xi$ runs over the vertices of $\omega_c$.
Let us consider the convex combination of polynomials $P_\xi(\x)$ for $1\leq \xi \leq \Xi$ with linear weights $d_\xi=1/\Xi$.
Following a typical WENO procedure, we introduce some non-linearity in the above combination by weighting the polynomials $P_\xi$ according to their oscillatory behaviour, \ie according to their gradients. The reconstruction operator in cell $c$ is then
\begin{equation}\label{eq:WENOrec}
  \mathcal{R}^{\WENO}(\x) = \Sum_{\xi=1}^{\Xi} \sigma_\xi P_\xi(\x),
\end{equation}
where the weights are computed as
\begin{equation}\label{eq:WENOomega}
  \alpha_\xi = \frac{d_\xi}{\left(h^2 \norm{\nabla P_\xi}_2^2 + \epsilon\right)^s}, \quad \sigma_\xi = \frac{\alpha_\xi}{\Sum_{i=1}^\Xi \alpha_i}, \quad \forall \, 1\leq\xi\leq \Xi.
\end{equation}
In \eqref{eq:WENOomega} we set the characteristic local length $h=\sqrt{|\omega_c|}$,
the small number $\epsilon = h^2$ and the exponent $s=2$.
This procedure favours non-oscillatory polynomials over those whose stencils contain a discontinuity. Note that the resulting reconstruction $\mathcal{R}^{\WENO}$ does not guarantee that the reconstructed solution is physically admissible, hence the physical admissibility limiting procedure described hereafter.

\paragraph{Physical admissibility limiting}\label{sssec:physAdmissLimit}
Once the reconstruction has been computed, we need to ensure that it is physically admissible, namely that the reconstructed values remain in the set $\mathcal{A}$ defined by \eqref{eq:admissible}. In practice, since the reconstruction is evaluated at the cell vertices and at the face quadrature points, we check that the reconstructed density and pressure are positive at these points.
Note that this condition only aims at feeding the Riemann solvers with physically admissible states. When the positivity requirement fails, the polynomial reconstruction is replaced by the constant one, given by the cell average $\mathbf{U}_c$.
This fallback procedure is rarely triggered and only a few cells, if any, for specific test cases, like Sedov test case in section~\ref{ssec:sedov} for which the very small ambient specific internal energy is initialised to $0<\varepsilon\simeq 10^{-6}$, may require such a correction. \\
Let us notice that the fallback procedure only affects the reconstruction part of the MP high-order scheme by feeding the nodal and facial Riemann solvers with piecewise constant data.

\subsection{Third-order scheme} \label{ssec:3rd}

\subsubsection{Third-order time discretization}
For our third-order scheme we choose
the classical third-order Strong Stability Preserving Runge--Kutta method \cite{GOTTLIEB2016549}, which consists of the following steps:
\begin{eqnarray}
  \nn
  \mathbf{U}^{(1)} &=&  \mathbf{U}^{n} - \Delta t \; \mathbb{M}^{-1} \mathbf{R}(\mathbf{U}^n), \\
  \nn
  \mathbf{U}^{(2)} &=&  \Frac34 \mathbf{U}^{n}+\Frac14\mathbf{U}^{(1)} - \Frac{\Delta t}{4} \; \mathbb{M}^{-1} \mathbf{R} \left(\mathbf{U}^{(1)} \right), \\
  \mathbf{U}^{n+1} &=&  \Frac13 \mathbf{U}^{n}+\Frac23\mathbf{U}^{(2)} - \Frac{2\Delta t}{3} \; \mathbb{M}^{-1} \mathbf{R}\left( \mathbf{U}^{(2)}  \right).
  \label{eq:3rdorder_time}
\end{eqnarray}
Notice that the $\CFL$ number should also be reduced by a safety factor of $1/2$.
An \aposteriori check on $\U_c^{n+1}$ could be employed to drop the accuracy to 1st order if positivity issue were encountered in a MOOD-like approach \cite{CDL2}. Nevertheless, such a correction is not needed for any of the test cases considered with the MP scheme, further demonstrating the robustness of the proposed method.
The face quadrature rule is the Simpson rule, so that the summation in \eqref{eq:residual} consists of the multi-point fluxes at the vertices (with weight $w_p=1/6$) and of the two-point fluxes at the face midpoints (with weight $w_q=2/3$).
 
\subsubsection{Third-order CWENOZ3 space discretization}
\label{ssec:CWENOZ}
It remains to describe the third-order accurate non-oscillatory reconstruction procedure.
The CWENO reconstruction is an evolution of the classical WENO reconstruction, described for instance in \cite{CWENO_ESAIM1999,CWENO_ANM2000,CWENO_SIAM17,CPSV:cweno,CWENO_CaF2018}.
Here we employ a CWENOZ reconstruction, which is studied in a general setting in \cite{CravSemplVisc19:cwenoz}; its implementation on unstructured grids follows that of the CWENO procedure in \cite{CWENO_Dumbser_2021}.

CWENO(Z) combines non-linearly a so-called `optimal' high-order polynomial with lower-order ones.
The optimal polynomial is computed on a central, possibly large, stencil, while the lower-order polynomials are computed on compact directional stencils which, for simplicity of implementation, are chosen as subsets of the central stencil.
The non-linear weights are such that the reconstruction $\mathcal{R}$ essentially recovers the optimal polynomial, together with its optimal order of accuracy, when the data in the central stencil are smooth.
Otherwise, the non-linear reconstruction polynomial $\mathcal{R}$ is biased towards the lower-order polynomials whose stencils contain smooth data, which provides the essentially non-oscillatory property. \\
Let us consider the central stencil $\mathcal{N}(c)$ defined in \eqref{eq:neighborsStencil}, which, for interior cells, is generally composed in practice of $|\mathcal{N}(c)\setminus\{\omega_c\}|\geq5$ neighbours. If this is not the case, the stencil is enlarged with a second layer of neighbours; the same is done for cells located on the boundary of the computational domain.
We call $P_{\text{opt}} \in \mathbb{P}_2$ the `optimal' polynomial of degree $2$ which best fits, in the least-squares sense of \eqref{eq:lsq}, the cell averages $\left\{ \U_d \right\}_{\omega_d\in\mathcal{N}(c)}$. Next, we also compute $\Xi=|\mathcal{P}(c)|$ polynomials $P_{\xi} \in \mathbb{P}_1$, $\xi=1,\ldots, \Xi$, of degree $1$, one for each vertex stencil $\mathcal{N}(p)$, $p\in\mathcal{P}(c)$, and we introduce the polynomial $P_0$ defined as
\begin{equation}
  P_0(\x) = \Frac{1}{d_0} \left( P_{\text{opt}}(\x) - \Sum_{\xi=1}^{\Xi} d_\xi P_\xi(\x) \right),
\end{equation}
where the $d_\xi$ are chosen parameters, the so-called `linear weights', such that $0<d_\xi<1$ for $0\leq\xi\leq\Xi$ and $\sum_{\xi=0}^{\Xi} d_\xi = 1$. Here we set $d_0=3/4$ and $d_\xi=(1-d_0)/\Xi$, for $\xi\geq1$. By construction, $P_0 \in \mathbb{P}_2$. In order to combine these polynomials, we compute the smoothness indicators
\begin{equation}\label{eq:indicatorsPk}
  I_0 = I[P_{\text{opt}}], \quad I_\xi = I[P_\xi], \quad 1\leq\xi\leq\Xi,
\end{equation}
following the classical definition of Jiang and Shu \cite{Jiang1996}. These indicators are designed so that $I[P]\rightarrow 0$ under grid refinement if $P$ is computed from smooth data, and $I[P] \asymp 1$ (\ie the indicator tends to a non-zero constant) in the presence of a discontinuity within the corresponding stencil.
Following \cite{CravSemplVisc19:cwenoz}, the indicator of a polynomial $P$ of degree $k$ defined on the cell $\omega_c$ reads
\begin{equation}\label{eq:JSindicator}
  I[P] = \Sum_{1\leq|\beta|\leq k} h^{2|\beta|-2} \Int_{\omega_c} \left( \partial^\beta P(\x) \right)^2 \mathrm{d}\x,
\end{equation}
where $\beta=(\beta_1,\beta_2)\in\mathbb{N}^2$ is a multi-index, $|\beta|=\beta_1+\beta_2$, $\partial^\beta = \partial^{|\beta|}/\partial x^{\beta_1}\partial y^{\beta_2}$, and $h$ is the characteristic length of the cell. 
On general cells we set $h=\sqrt{|\omega_c|}$, so that $h^{2|\beta|-2}=|\omega_c|^{|\beta|-1}$.
From~\eqref{eq:indicatorsPk}, we compute the non-linear weights  $\left\{ \sigma^Z_\xi \right\}_{\xi=0}^\Xi$ as
  \begin{equation}\label{eq:CWENOZomega}
    \alpha_\xi^{Z} = d_\xi\left(1+\left(\frac{\tau}{I_\xi + \epsilon}\right)^s\right), \quad \sigma_\xi^{Z} = \frac{\alpha_\xi^Z}{\sum_{i=0}^\Xi \alpha_i^Z}
    \qquad
    \text{for } \xi=0,\ldots,\Xi,
  \end{equation}
where $\epsilon=h^2$, $s=2$, and $\tau$ is a global smoothness indicator, defined below as a linear combination of the smoothness indicators $I_{\xi}$.
Finally, the reconstructed CWENOZ polynomial, of nominal order $3$, is defined at any point $\x$ of cell $\omega_c$ by
\begin{eqnarray}
  \mathcal{R}^{\CWENOZ}(\x)  =  \Sum_{\xi=0}^{\Xi} \sigma_\xi^{Z} P_\xi(\x).
\end{eqnarray}
For a sufficiently smooth solution, the approximation order of $P_{\text{opt}}$ is $3$, while that of $P_\xi$ is $2$ for any $1\leq\xi\leq\Xi$.
Therefore, on smooth data the non-linear weights must be designed so that $\sigma^Z_\xi \to d_\xi$ for all $0\le\xi\le\Xi$, in which case $\mathcal{R}^{\CWENOZ}\approx P_{\text{opt}}$.
This is guaranteed by the definition of the smoothness indicators
borrowed from Jiang and Shu \cite{Jiang1996}, which are of size $\mathcal{O}(h^2)$ (with a leading constant given by a norm of the gradient of the reconstructed function) for smooth data, but of size $\mathcal{O}(1)$ for discontinuous data.
This behavior is further reinforced by the parameter $\tau$, a global smoothness indicator which, for smooth data, is much smaller than the individual indicators, thus driving the non-linear weights towards the linear ones. Here, we set $\tau=\lvert \Xi I_0 - \sum_{\xi=1}^\Xi I_\xi \rvert$; owing to the aforementioned properties of the smoothness indicators, the leading terms of size $h^2$ in the Taylor expansions of the indicators cancel out in $\tau$ for smooth data, so that $\tau=o(I_0)$ and $\tau=o(I_\xi)$, see \cite{CravSemplVisc19:cwenoz}.

Physical admissibility limiting is performed as in the second-order case, see section~\ref{sssec:physAdmissLimit}.

\subsection{Quasi-fourth-order CWENO multi-point finite volume schemes} \label{ssec:4thCWENO}

The proposed CWENO multi-point FV method can be naturally extended to fourth order of accuracy in space. The Simpson quadrature rule is already sufficient for this purpose, but a fourth-order CWENO reconstruction must be employed. Such an operator is built following the procedure described in Section~\ref{ssec:CWENOZ}, except that an optimal polynomial of degree $3$ is employed. The central stencil used to compute this polynomial must then include at least $9$ neighbour cells, and is thus chosen as $\mathcal{N}(c)$ enlarged with second neighbours. 
The lower-degree polynomials are still of degree $1$ with the same vertex stencils.
On the other hand, concerning the order of accuracy in time, we retain in this work the third-order SSPRK method for time stepping.
Although this approach cannot be regarded as a genuinely fourth-order method, it provides a straightforward high-order spatial extension of the proposed scheme. This simplified formulation is included to investigate the practical benefits of an increased spatial accuracy in the numerical experiments, in particular for resolving small-scale flow features, which are typically sensitive to numerical dissipation (see Section~\ref{ssec:FFS}).
\section{Numerical experiments} \label{sec:numerics}
The CWENO MP FV schemes of first, second, third and quasi-fourth orders are implemented in the same C++ MPI-parallel code, based on the PETSc 3.21.4 library \cite{petsc-web-page}. The simulations have been performed on the Galileo100 cluster\footnote{\url{https://www.hpc.cineca.it/systems/hardware/galileo100/}} at CINECA. Each node is equipped with two Intel CascadeLake 8260 CPUs, with 24 cores each at 2.4 GHz, 384 GB of RAM and 3 TB of Intel Optane memory; the nodes are interconnected by an InfiniBand network.
The $\text{CFL}$ number is set to $0.5$ in all cases, unless otherwise stated.
Most of the post-processing has been done with the ParaView \cite{Paraview} and Gnuplot \cite{Gnuplot} visualization tools. \\
Moreover, following the conclusions of \cite{CravSemplVisc19:cwenoz}, we adopt the CWENOZ reconstruction operator \eqref{eq:CWENOZomega}, even though we simply refer to it as CWENO in the rest of the paper. \\
In this section, a set of representative test cases is presented to assess the performance of the numerical methods. Comparisons are conducted between:
\begin{itemize}
    \item the CWENO multi-point finite volume (CWENO MP FV) schemes of third and quasi-fourth order of accuracy proposed in this article;
    \item classical purely face-based FV schemes, also denoted two-point (2P) schemes: the first-order scheme and the CWENO third-order scheme with the Rusanov, HLL, HLLC or Degenerate MP face fluxes;
    \item the first- and second-order multi-point (MP) schemes presented in \cite{Gallice2022,Delmas2024};
    \item reference/exact solutions or experimental results when available.
\end{itemize}
Even though all the FV schemes considered here can handle general polygonal meshes, in this paper we restrict ourselves to 2D structured quadrangular and 2D unstructured triangular grids.
The structured meshes are built so as to fit the computational domain or the objects as naturally as possible.
The unstructured meshes are (constrained) Delaunay triangulations generated by the GMSH meshing software \cite{GMSH}. \\
The test suite of this paper is composed of the following test cases:
\begin{description}
    \item[Isentropic vortex.] Smooth solution of the Euler equations used to measure the errors and compute the experimental orders of accuracy.
    \item[Odd-even decoupling.] Sensitivity to the interaction between a shock wave and a slight mesh perturbation, and to the subsequent possible development of a spurious carbuncle instability.
    \item[Sedov blast wave.] Cylindrically symmetric point explosion, which may lead to a loss of symmetry of the numerical solution. With this test we show numerically that the results of the third-order CWENO MP FV scheme preserve the cylindrical symmetry.
    \item[Backward-facing step.] Diffraction of a shock wave by a step, which may lead to positivity issues.
    \item[Forward-facing step.] Impact of a shock on a step, leading to multiple and complex wave interaction patterns and to Kelvin--Helmholtz instabilities, which may be excessively damped or lead to oscillatory solutions and spurious instabilities. The second-, third- and quasi-fourth-order MP schemes are compared.
    \item[Mach 20 flow past a cylinder.] Extreme hypersonic steady flow, which requires an accurate and, at the same time, sufficiently dissipative numerical method to maintain the symmetry and the accuracy of the solution.
    \item[Diffraction of a shock wave around a sharp wedge.] Validation test case consisting of a visual comparison between the results of the third-order CWENO MP scheme and experimental results, showing its qualitative agreement.
\end{description}

\paragraph{Error computation}
Each cell $\omega_c$ is split into $N_t\geq1$ triangles $\omega_c^k$, $1\leq k \leq N_t$ ($N_t=1$ if $\omega_c$ is already a triangle).
The average value of a continuous function $f$ over cell $\omega_c$ is given by
\begin{equation} \label{eq:integral}
    f_c^{\text{ex}} = \Frac{1}{|\omega_c|} \Int_{\omega_c} f(\x)\, \mathrm{d}v = \Frac{1}{|\omega_c|} \Sum_{k=1}^{N_t} \Int_{\omega_c^k} f(\x)\, \mathrm{d}v,
\end{equation}
and a highly accurate approximation is obtained with a Gauss quadrature rule:
\begin{equation} \label{eq:quad_rule2}
    f_c^{\text{ex},HO} = \Frac{1}{|\omega_c|}\Sum_{k=1}^{N_t} |\omega_c^k| \Sum_{g=1}^G w_g f(\x_g^k) = f_c^{\text{ex}} + \mathcal{O}(h^Q),
\end{equation}
where $\left\{ w_g, \x_g^k \right\}_{g=1,\ldots, G}$ is a set of quadrature weights (normalized so that $\sum_g w_g=1$) and points of order $Q=3$ to exactly integrate polynomials of degree $3$ on the triangle $\omega_c^k$ \cite{sommariva}. $h$ is a characteristic length of the triangles $\omega_c^k$.
We compute the discrete $L^1$ and $L^\infty$ errors between the numerical solution at $t^n$ and the exact piecewise constant data, for any scalar variable $f$, as
\begin{equation} \label{eq:errors}
\mathrm{err}_1 = \Sum_c |\omega_c| \, | f_c^{n} - f_c^{\text{ex},HO} |,
\qquad
\mathrm{err}_\infty = \max_c | f_c^{n} - f_c^{\text{ex},HO}|.
\end{equation}
\begin{table}[ht!]
	\centering
	\small
	\setlength{\tabcolsep}{4pt}
\input{TABLES/sv_quad_density_table}
	\caption{Isentropic vortex --- $L^1$ and $L^\infty$ errors on the density and convergence rates on uniform Cartesian meshes --- (a) second-order MP scheme; (b) third-order CWENO 2P and CWENO MP schemes, for each face-midpoint flux.}
	\label{tab:Shuvortex_quad_error}
\end{table}
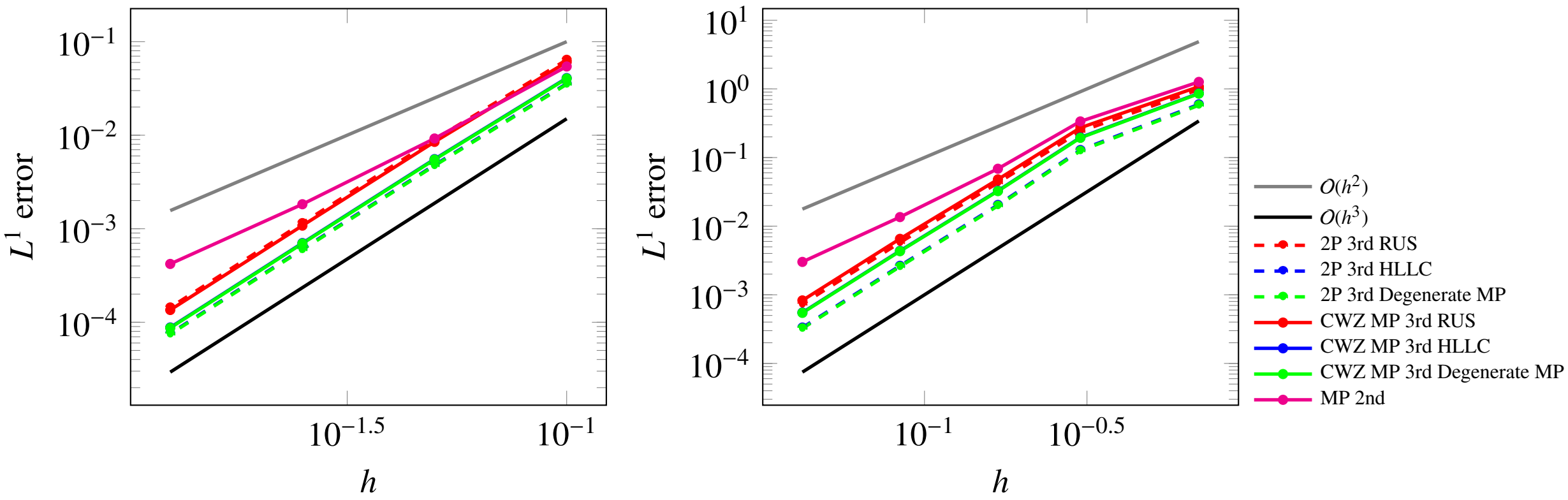
\begin{figure}[h!]
	\centering
    \input{GRAPHS/sv_errors_quad_L1}
    \input{GRAPHS/sv_errors_unstr_L1}
	\caption{Isentropic vortex --- $L^1$ error on the density versus characteristics cell length $h$ on uniform Cartesian meshes (left) and unstructured ones (right) --- Comparison of the different schemes with the expected orders of accuracy.}
    \label{fig:Shuvortex_quad_tri_error}
\end{figure}
\begin{table}[ht!]
	\centering
	\small
	\setlength{\tabcolsep}{4pt}
\input{TABLES/sv_unstr_density_table}
	\caption{Isentropic vortex --- $L^1$ and $L^\infty$ errors on the density and convergence rates on unstructured triangular meshes --- (a) second-order MP scheme; (b) third-order CWENO 2P and CWENO MP schemes, for each face-midpoint flux.}
	\label{tab:Shuvortex_unstr_error}
\end{table}
\subsection{Isentropic vortex in motion} \label{ssec:vortex}
The isentropic vortex is a smooth, analytical and non-trivial solution of the Euler equations \cite{shu1}
with a perfect gas EOS ($\gamma=7/5$).
It is therefore well suited to assess the accuracy of numerical methods.
The ambient flow, characterized by $\rho_\infty=1$, $u_\infty=1$, $v_\infty=1$, $p_\infty=1$
and by the normalized temperature $T_\infty =p_\infty/\rho_\infty=1$, is perturbed at the initial time $t=0$ by a vortex centered at
$\mathbf{x}_{\text{vortex}}(t=0) = (x_{\text{vortex}}, y_{\text{vortex}})=(0,0)$, characterized by
$u = u_\infty + \delta u$, $ v = v_\infty + \delta v$,
$ T = T_\infty + \delta T$, where
\begin{equation}
	\begin{array}{c}
		\delta u   = -y' {\Frac {5} {2 \pi}} \exp \left( {\Frac {1-r^2} {2}} \right),  \quad
		\delta v   = x' {\Frac {5} {2 \pi}} \exp \left( {\Frac {1-r^2} {2}} \right), \quad
		\delta T = - { \Frac {(\gamma - 1 ) 5^2} {8 \gamma \pi^2}} \exp \left( {1-r^2} \right),
	\end{array}
\end{equation}
with $r = \sqrt{{x'}^2 + {y'}^2}$, $x' = x - x_{\text{vortex}}$ and $y' = y - y_{\text{vortex}}$.
The initial density is given by
$\rho =   \rho_\infty \left( {{T}/{T_\infty} } \right)^{\frac{1}{\gamma-1} }$
and the pressure by $p = \rho^\gamma$.
At any time $t>0$, the exact solution is the initial vortex advected to the position $\mathbf{x}_{\text{vortex}}(t) = (x_{\text{vortex}}+u_\infty t,y_{\text{vortex}}+v_\infty t)$. \\
The computational domain is $\Omega=[-5,5]^2$, the final time is $t_{\text{final}}=10$
and periodic boundary conditions are prescribed (so that the vortex comes back to its initial position).
The high-order 2P and MP CWENO methods are tested on successively refined structured and unstructured meshes.
For structured meshes made of $N_c=N_x\times N_y$ squares, with $N_x=N_y$, the characteristic length is 
computed as $h=10/\sqrt{N_c}$.
For unstructured triangular meshes made of $N_c$ triangles, $h$ is the maximal face length.
The $L^1$ and $L^\infty$ errors on the density $\rho_c^{n}$ are computed using \eqref{eq:errors}.
The experimental order of convergence is computed between two successive refinements;
the results are gathered in tables~\ref{tab:Shuvortex_quad_error} and~\ref{tab:Shuvortex_unstr_error}, respectively for the structured and unstructured meshes, %
considering the second-order MP scheme, the third-order CWENOZ 2P scheme and the novel third-order CWENOZ MP scheme. The $L^1$ errors are depicted respectively on the left and right panels of Figure~\ref{fig:Shuvortex_quad_tri_error} for the structured and unstructured meshes.
The expected orders of convergence are attained.
Therefore, the 2P and MP schemes coupled with the CWENOZ reconstruction achieve their optimal order of convergence on smooth solutions, whatever the type of mesh (here quadrangles and triangles) and the face-midpoint flux employed.
Note also that, on a given mesh, the errors of the CWENO MP scheme are slightly larger than those of the CWENO 2P scheme with the same face flux (by about $17\%$ on the finest Cartesian mesh and $68\%$ on the finest unstructured mesh with the Degenerate MP flux), which is consistent with the slightly larger dissipation of the MP solver.
The HLLC and Degenerate MP fluxes also give more accurate results than HLL and Rusanov fluxes.
Notice that if we consider $h=\sqrt{|\Omega|/N_c}$ for the unstructured mesh then smoother rates could be obtained without changing the general conclusion.

\subsection{Odd-even decoupling test case} \label{ssec:odd_even}
\begin{figure}
	\centering
       \includegraphics[width=0.49\textwidth]{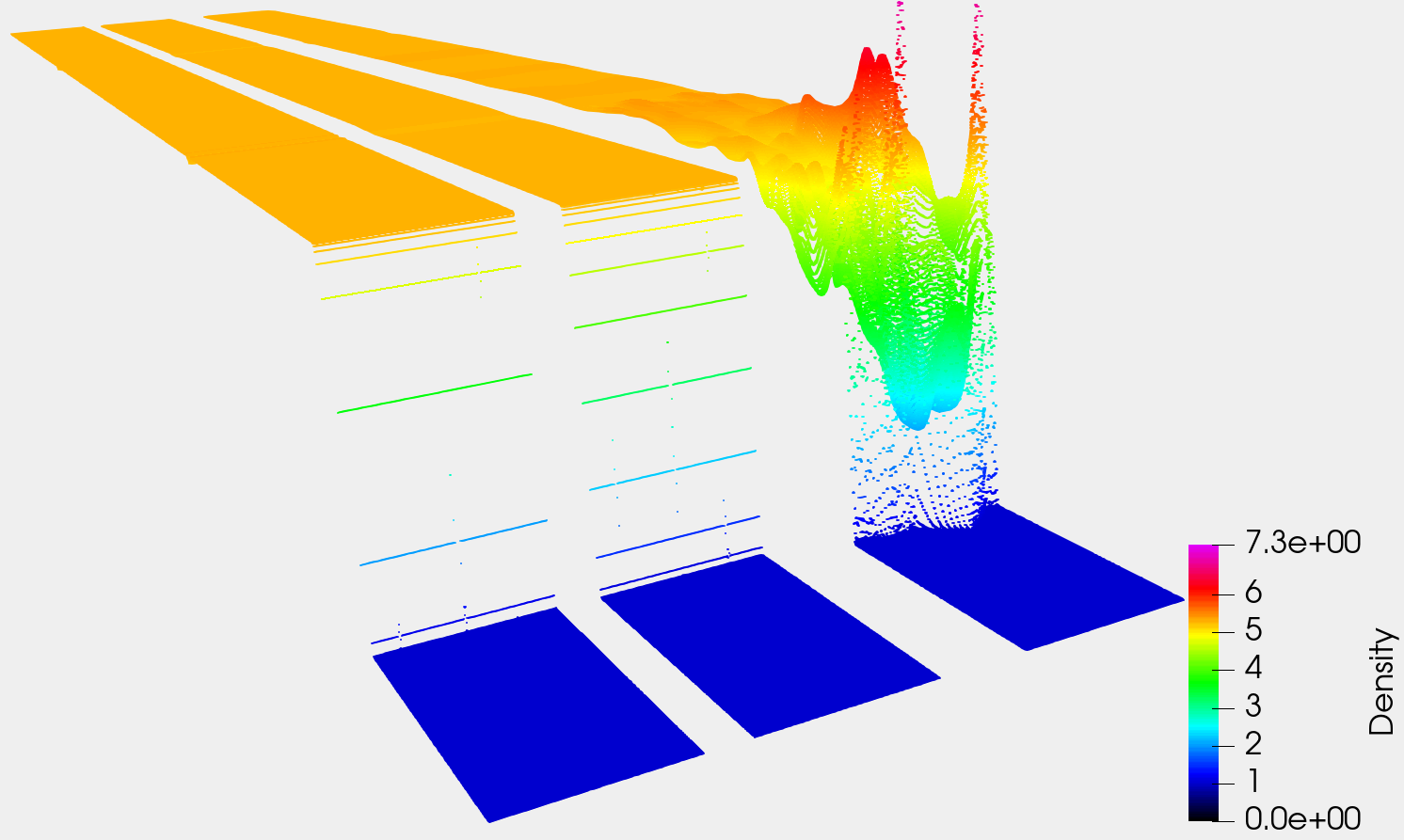}
       \includegraphics[width=0.49\textwidth]{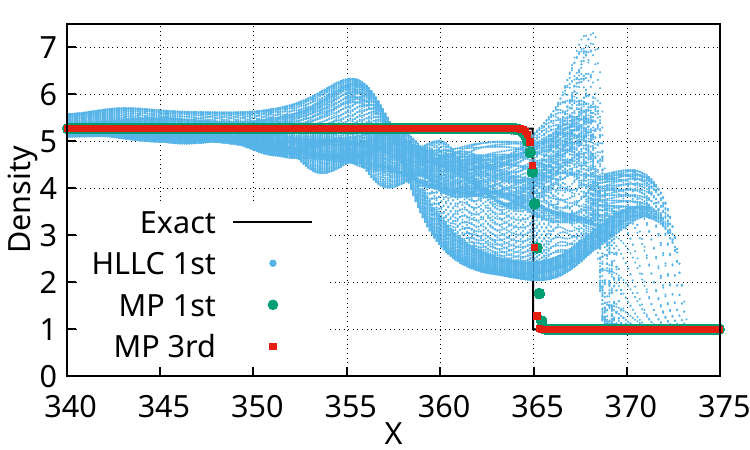}
	\caption{Odd-even decoupling test case --- Density at $t_\text{final}=50$.
    Left: 3D bird's-eye view of the results of the third-order CWENO MP, first-order MP and first-order face-based HLLC schemes (from left to right) ---
    Right: zoom of the scatter plot close to the exact shock position (blue: first-order HLLC, green: first-order MP, red symbols: third-order CWENO MP). }
	\label{fig:Odd_Even}
\end{figure}

The odd-even decoupling problem has been proposed in \cite{Quirk} to observe the mesh imprint and the associated numerical instability generated when a numerical scheme is not dissipative enough.
This test consists of a planar shock propagating in the $x$-direction in a tube, discretized with a (quasi-)uniform 2D quadrangular mesh.
Only the mesh points on the center line $y=0$ are slightly perturbed; this perturbation should neither grow nor impact the quality of the numerical solution.
The computational domain is $\Omega = [0,400] \times [-10,10]$, discretized with a structured mesh characterized by $\Delta x = \Delta y = 1/8$, \ie $3200\times 160$ cells. Although this number of cells may appear large, such a fine resolution is required to reveal the instability: the numerical dissipation of a scheme decreases with the mesh size, so that on a coarse mesh the instability triggered by the tiny ($10^{-6}$) perturbation may be damped by the numerical dissipation and remain hidden, whereas on a fine mesh a scheme prone to odd-even decoupling does develop it. The long domain gives the instability enough time to grow as the shock travels along the tube.
A generic mesh point is identified by its indices $i,j$ in the $x$- and $y$-directions, $\mathbf{x}_{i,j}=(x_{i,j}, y_{i,j})^t$.
Starting from a uniform grid, the points of the centerline $y=0$, of index $j_0$, are perturbed in a saw-tooth fashion:
$\widetilde{x}_{i,j_0} = x_{i,j_0}$,
$\widetilde{y}_{i,j_0} = y_{i,j_0} + (-1)^i\, 10^{-6}$.
The shock wave travels from left to right with Mach number $\Ma=6$; the domain is initially filled with a gas at rest, $\textbf{W}^0 = (\rho^0, u^0, v^0, p^0)= (1, 0, 0, 1)$, with $\gamma=7/5$, while the inflow values are given by the Rankine--Hugoniot relations:
\begin{eqnarray}
	\label{eq:RHconditons}
	u_{s}  = \Ma\, a^0 = \Ma\sqrt{\gamma} ,  \quad
	\rho^{\text{IN}} = \frac{(\gamma + 1)\Ma^2}{(\gamma-1)\Ma^2 + 2}, \quad
	u^{\text{IN}}    = u_{s}\frac{2(\Ma^2-1)}{(\gamma+1)\Ma^2}, \quad
	p^{\text{IN}}    = \frac{2\gamma \Ma^2 - (\gamma-1)}{\gamma+1}.
\end{eqnarray}
This inflow state is therefore $\textbf{W}^\text{IN} = (5.26829, 5.75174, 0, 41.8333)$; it is imposed in the cells $i,j$ such that $x_i\leq x_0=10$.
The final time is $t_\text{final}=50$. The exact solution is a planar $\Ma= 6$ shock wave travelling at speed $u_{s}=\Ma\, a^0 \simeq 7.0993$, located at $x_s=x_0 + u_s t_\text{final}\simeq 364.965$ at the final time.
Periodic boundary conditions are prescribed on the upper and lower boundaries, an inflow condition on the left boundary and an outflow condition on the right one. \\
The instability manifests itself through perturbations of the planar shock wave as it travels along the tube.
If the instability triggered by the mesh perturbation is not damped by the numerical scheme, it pollutes the whole numerical solution \cite{Rodionov_2017,Gallice2022,Delmas2024}.
The classical first-order face-based FV scheme with the HLLC Riemann solver suffers from this flaw, whereas more dissipative Riemann solvers, such as the Rusanov or HLL solvers, appear to be insensitive to it.
Likewise, the first- and second-order MP FV schemes are dissipative enough to avoid this drawback, as already shown in \cite{Gallice2022}.
In figure~\ref{fig:Odd_Even} we present the density obtained with the face-based HLLC FV scheme, the first-order MP scheme and the present third-order CWENO MP scheme.
The left panel presents a 3D view in which both the $z$-coordinate and the colors represent the density. As already known, the first-order HLLC scheme develops an instability resulting in large oscillations, whereas the first-order MP scheme does not \cite{Delmas2024}.
More interestingly, the third-order CWENO MP scheme is also insensitive to this instability, and its numerical shock profile is slightly sharper.
Moreover the third-order CWENO 2P scheme with HLLC numerical flux fails to produce a solution.
It is worth emphasizing that a first-order FV scheme is the fallback of many limiting strategies, including the admissibility limiting used here. As such, it must be particularly robust and resilient to mesh imprinting, instability development, and any spurious effect that could compromise its reliability.
\subsection{Sedov blast wave problem} \label{ssec:sedov}
\begin{figure}
	\centering
	   \includegraphics[width=1.0\textwidth]{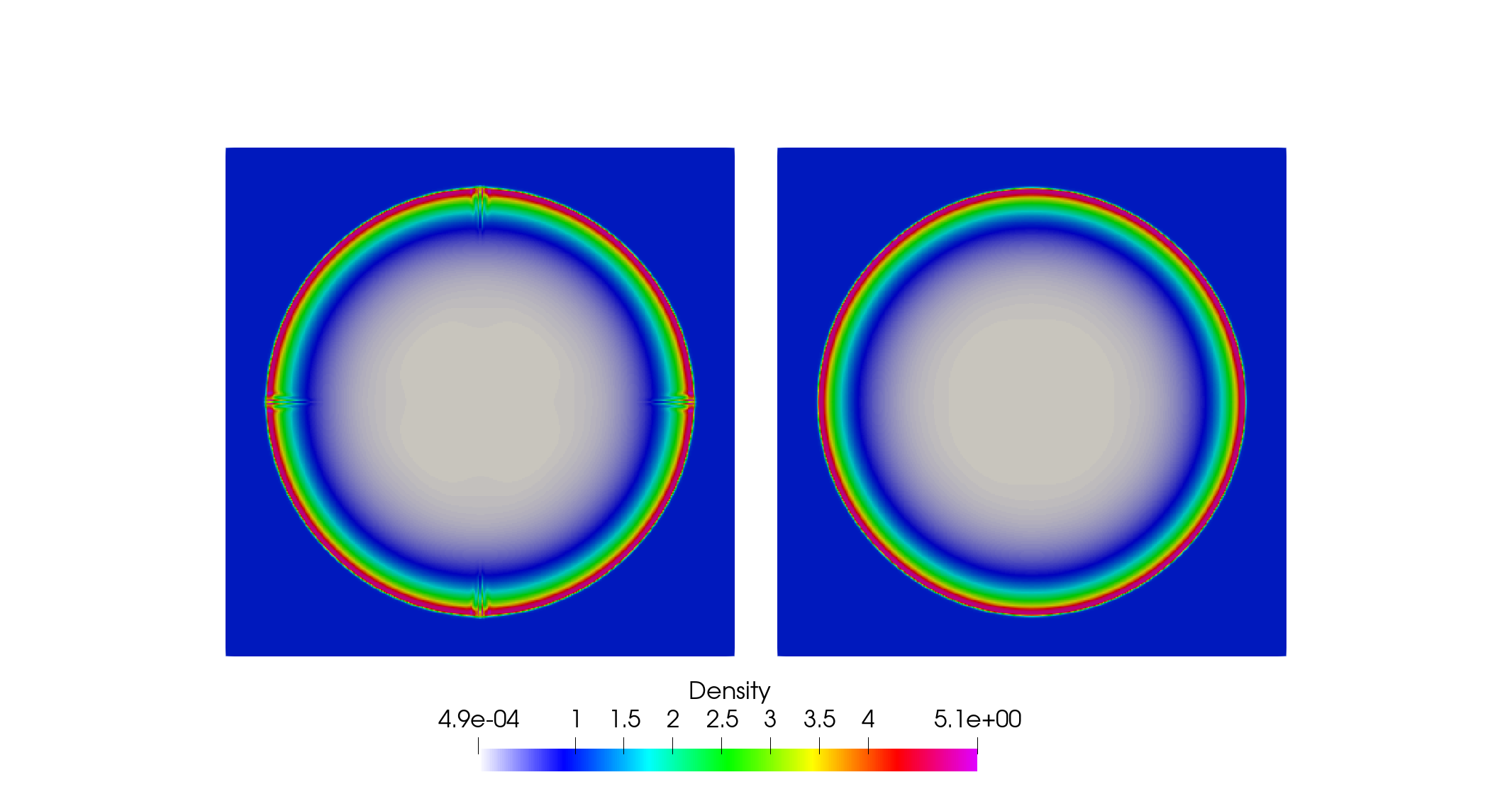}
	   \includegraphics[width=0.45\textwidth]{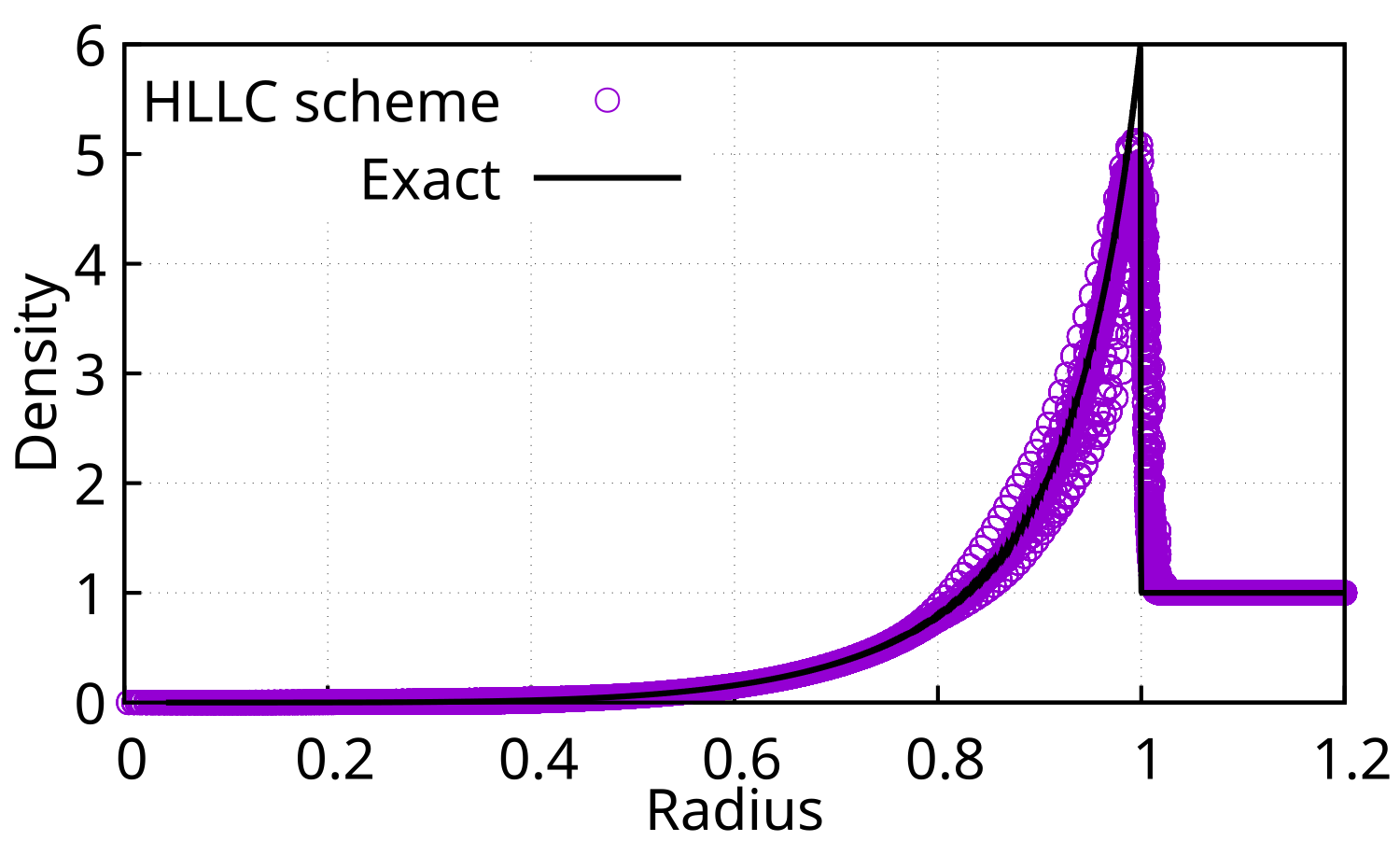}
	   \includegraphics[width=0.45\textwidth]{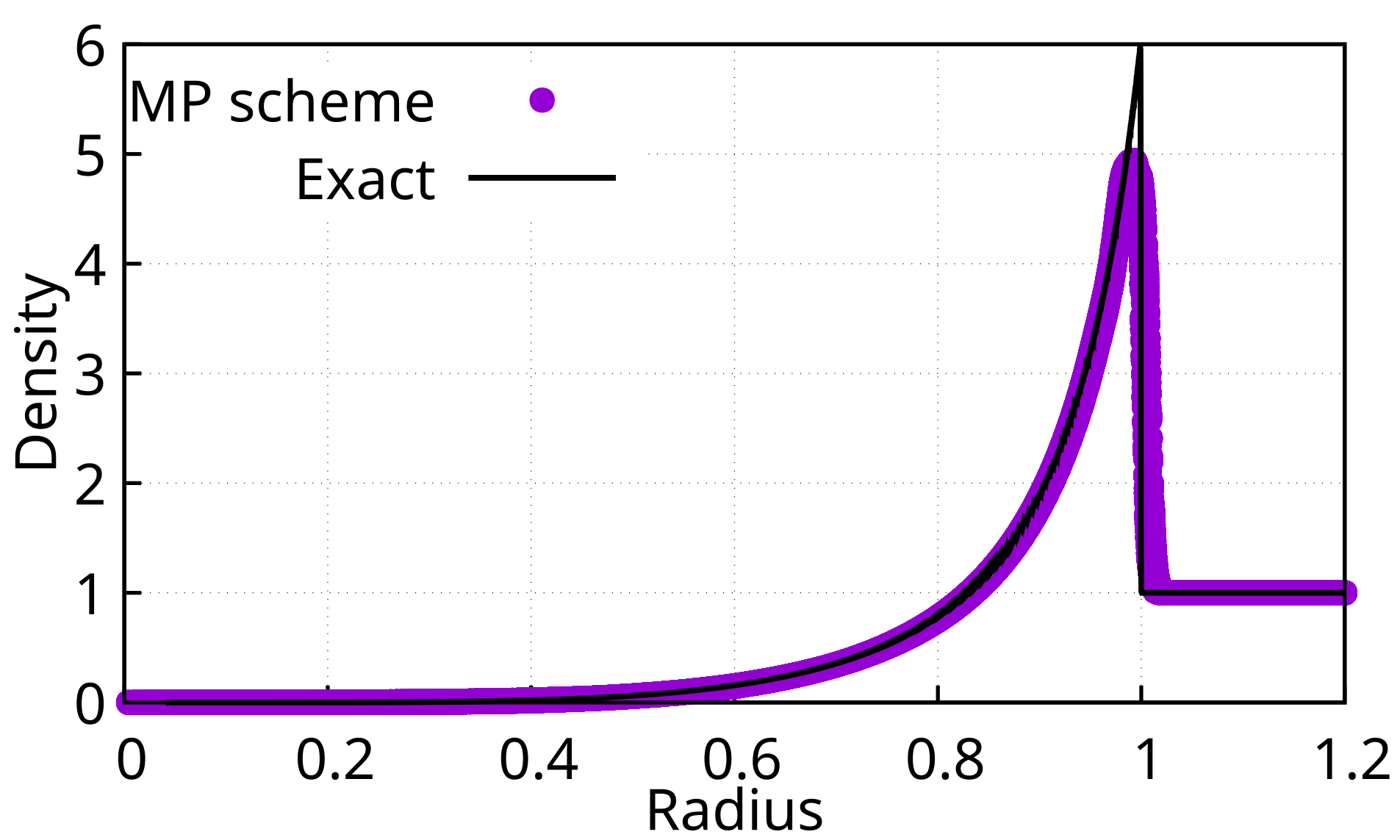}
	\caption{Sedov blast wave problem --- Solution at $t_\text{final} = 1$ ---
    Comparison between the third-order CWENO 2P FV scheme with HLLC flux (left panels) and the third-order CWENO MP FV scheme (right panels) on a $400\times400$ uniform quadrangular grid ---
    Top: density colormaps ---
    Bottom: scatter plots of the density as a function of the cell radius.
	}
	\label{fig:sedov_density}
\end{figure}

\begin{figure}
	\centering
	   \includegraphics[width=0.8\textwidth]{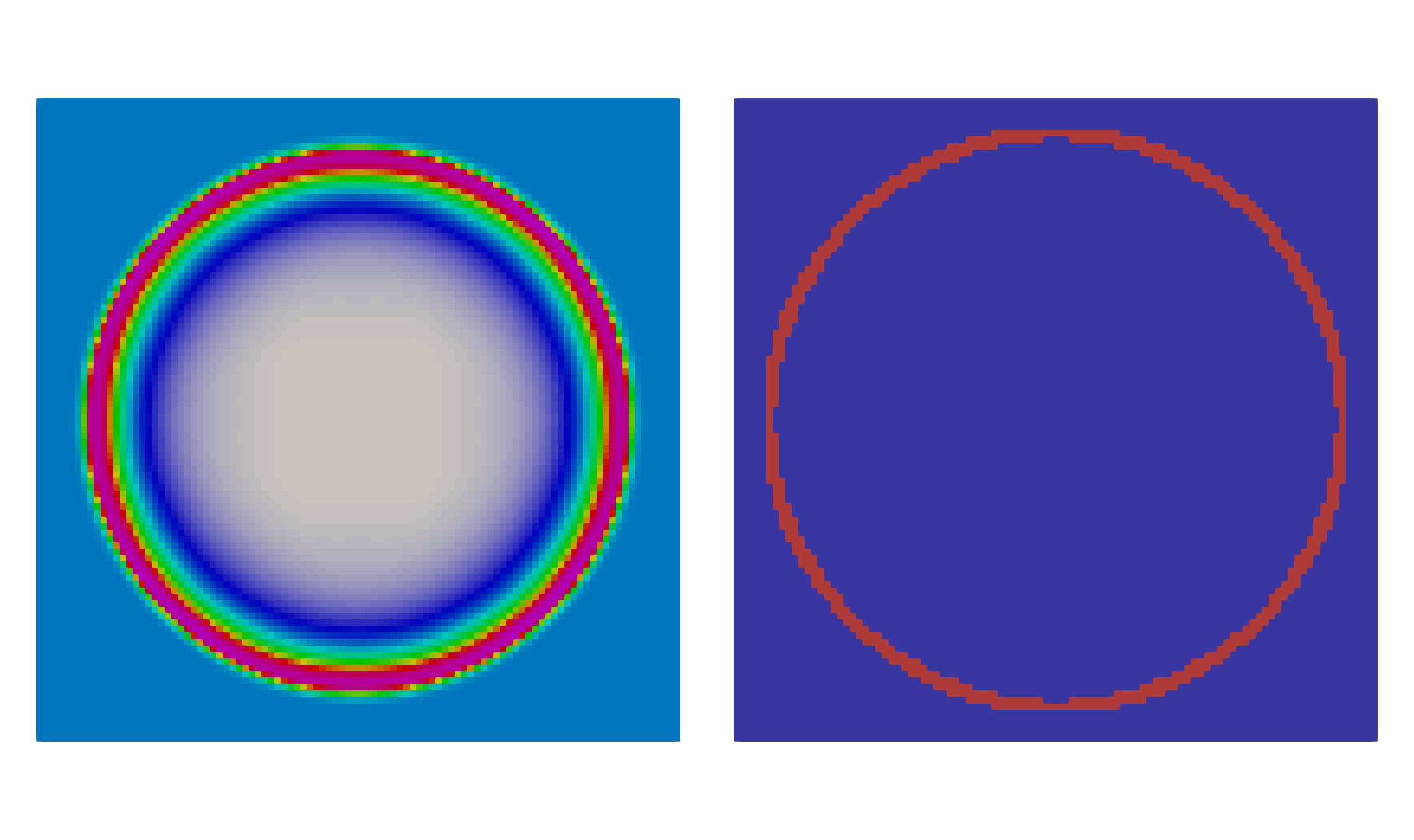}
	\caption{Sedov blast wave problem --- Solution at $t_\text{final} = 1$ on a $100\times100$ uniform quadrangular grid for the third-order CWENO MP FV scheme --- 
    Left: density --- Right: troubled cells (red) in the CWENOZ reconstruction.
	}
	\label{fig:sedov_fail}
\end{figure}

The Sedov test case in 2D Cartesian coordinates is a blast wave problem, as described in \cite{Sedov_book,Kamm_2007,Gallice2022}, for which an exact solution can be derived analytically \cite{Sedov_book} or computed numerically \cite{Kamm_2007}.
This problem models an intense explosion in a perfect gas and is a classical example of a diverging shock wave.\\
The computational domain $\Omega$ is the square $[-1.2,1.2]^2$.
The initial conditions are $(\rho_0,\v_0,p_0)=(1,\bm{0},10^{-6})$,
for a perfect gas with $\gamma=7/5$.
An initial delta-function energy source is located at the origin. Numerically, the pressure in each of the four cells adjacent to the origin is set to
$p_{\text{origin}}=(\gamma-1)\frac{\mathcal{E}_0}{V_{\text{origin}}}$,
where $V_{\text{origin}}$ is the area of one of the four cells in contact with the origin, and $\mathcal{E}_0=0.244816$ is the energy deposited in each of these four cells, \ie the energy released in each quadrant of the domain (the total released energy being $4\mathcal{E}_0$).
With this value, the solution is a diverging cylindrical shock located at radius $R=1$ at the final time $t_\text{final}=1$ \cite{Kamm_2007}, with a peak density equal to $6$. Outflow boundary conditions are prescribed.
The numerical solution at the final time on a $400\times400$ uniform quadrangular grid is shown in figure~\ref{fig:sedov_density}; hence $\Delta x=\Delta y = 2.4/400 = 6\times 10^{-3}$, so that
$V_{\text{origin}}=(6\times10^{-3})^2$.
We compare (i) the results of the third-order CWENO 2P face-based scheme with the HLLC numerical flux (left panels) and (ii) those of the third-order CWENO MP scheme (right panels).
The top panels display density colormaps with the same color scale, while the bottom panels show scatter plots of the density as a function of the cell radius, for all the cells of the domain.
The CWENO 2P scheme with HLLC exhibits spurious artifacts along the $x$ and $y$ axes, whereas the CWENO MP scheme produces results free of such defects. These observations are in line with the findings for the first- and second-order versions \cite{Gallice2022,Delmas2024}.
Increasing the order of the scheme does not cure the inherent flaws of the HLLC solver when it is coupled with a purely face-based finite volume scheme. On the contrary, the MP version appears insensitive to the development of these parasitic effects.
The bottom panels of Figure~\ref{fig:sedov_density} confirm that these artifacts lead to a significant loss of cylindrical symmetry. \\
In Figure~\ref{fig:sedov_fail} we illustrate the effect of the fallback procedure described in section~\ref{sssec:physAdmissLimit} when a high-order CWENOZ reconstruction is employed. 
A coarser $100\times 100$ Cartesian mesh, \ie $\Delta x = \Delta y = 2.4\times 10^{-2}$, is employed with the 3rd-order CWENOZ MP FV scheme.
On the left panel the density at final time is displayed. On the right one the red cells correspond to those where the CWENOZ reconstruction produces a non-physical state. As expected due to the initial internal energy close to zero the troubled cells are located ahead of the shock front, where oscillations are most likely to occur leading to loss of specific internal energy or density positivity. \\
These results highlight the importance of employing a sufficiently dissipative numerical flux within a high-order FV scheme to prevent the emergence of spurious phenomena. This requirement is particularly stringent for high-order schemes, which are by design weakly dissipative. However using a too dissipative scheme, such as Rusanov/HLL, may drastically reduce the accuracy on smooth regions as seen on the isentropic vortex.
This also shows that any high-order reconstruction procedure should be coupled with a fallback procedure procedure to ensure physical admissibility.
\subsection{Shock diffraction on a backward-facing step} \label{ssec:rarefaction}
\begin{figure}
	\centering
    \includegraphics[width=0.4\textwidth]{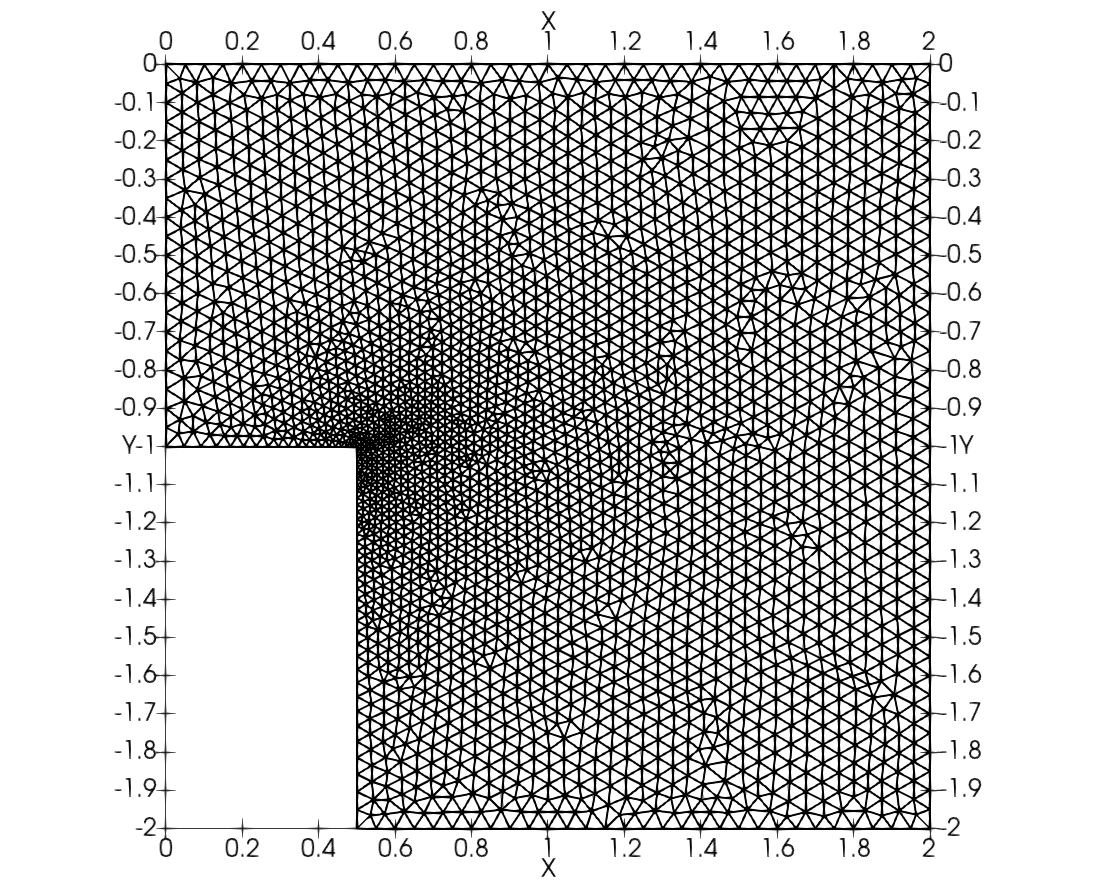} \\
    \includegraphics[width=0.48\textwidth]{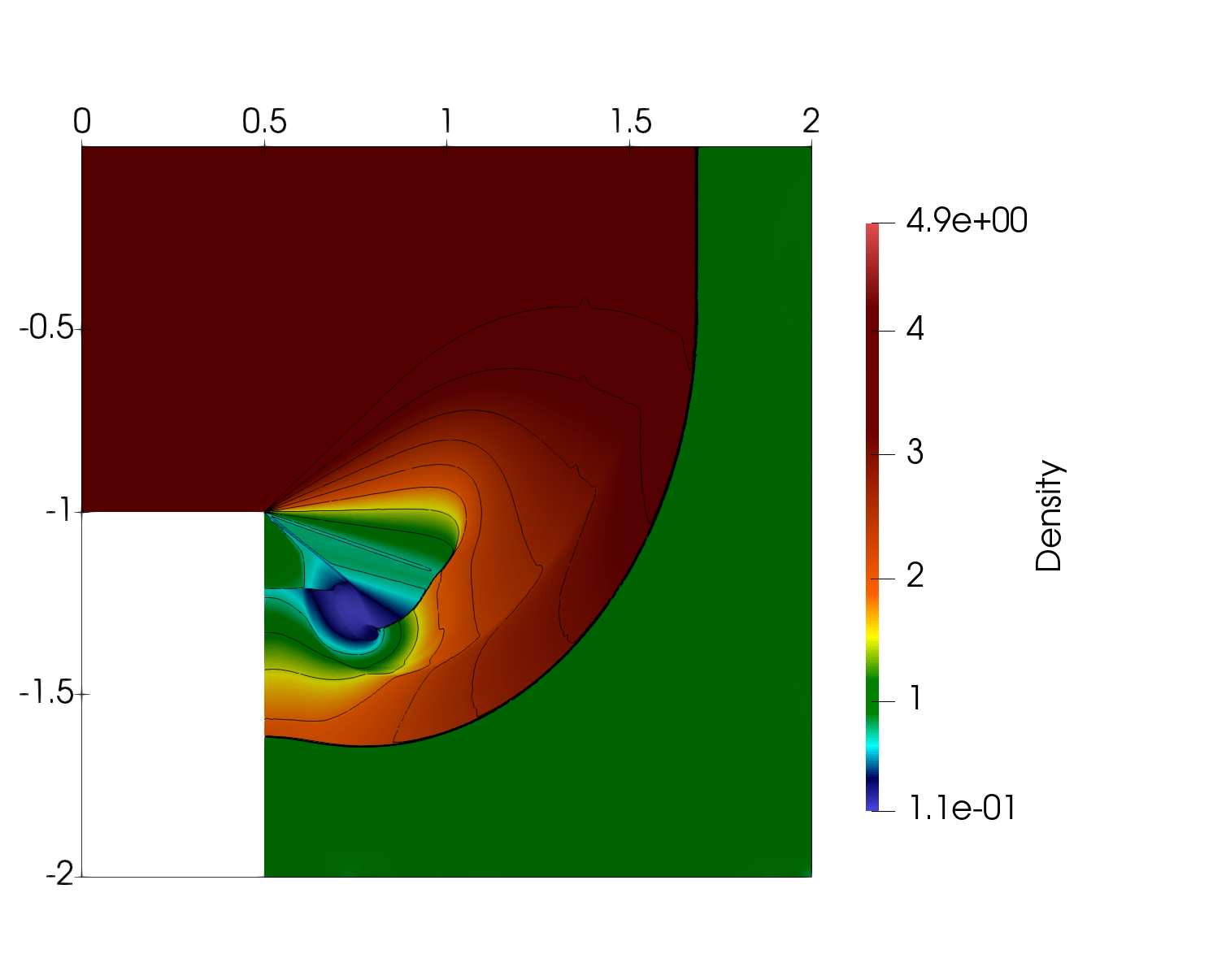}
    \includegraphics[width=0.48\textwidth]{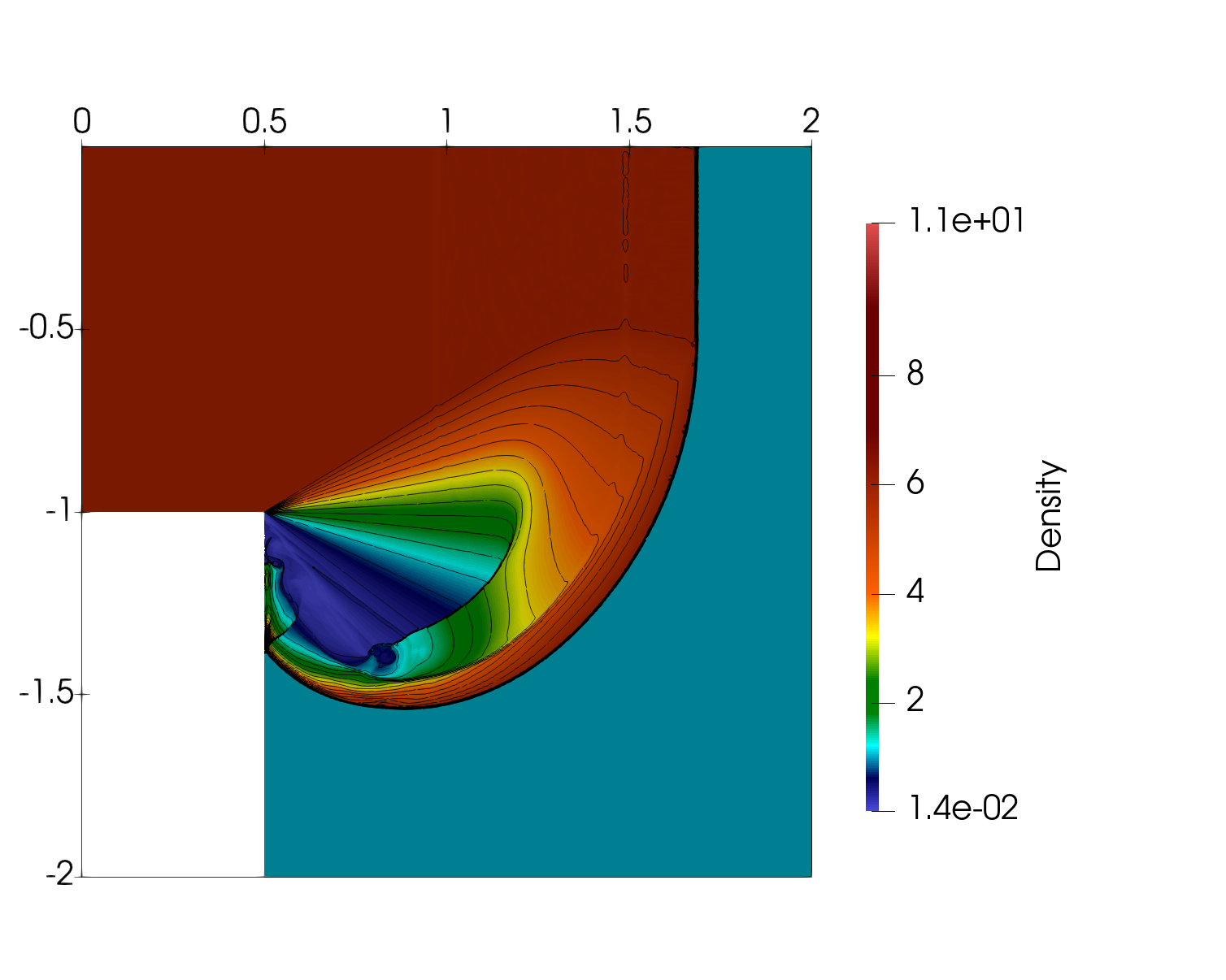}
    \caption{Shock diffraction on a backward-facing step ---
    Density computed by the third-order CWENO MP FV scheme at $t_\text{final}=1/\Ma$ ---
    Top: illustration of the mesh refined around the corner (the actual mesh is made of $N_c\simeq1.4$ million triangles) ---
    Bottom left: $\Ma=3$; bottom right: $\Ma=100$.}
	\label{fig:Diffrac_2Dcurves}
\end{figure}

This test case is generally used as a benchmark to compare shock-capturing schemes \cite{Takayama1991,HENNEMANN2021}, in particular their ability to handle near-vacuum states.
The setup is taken from \cite{HENNEMANN2021} and consists of the diffraction of a shock on a backward-facing step.
There is no exact solution for this problem, but comparisons can be made with the solutions of \cite{HENNEMANN2021} for instance, and experimental results can be found in the literature, see \cite{Takayama2019} for a review. This type of 90-degree shock-corner interaction was analyzed in \cite{Hillier1991,AhmedMBagabir2016}, where the complex structure of the resulting interacting waves can be appreciated. \\
The Mach number of the incident shock is set to either $\Ma=3$ or $\Ma=100$, and the shock wave propagates into a uniform gas at rest.
The computational domain is $\Omega=[0,2]\times[-2,0] \setminus [0,0.5]\times[-2,-1]$, the corner being located at the point $(0.5,-1)$. The pre-shock state is $\textbf{W}^0 = (\rho^0, \v^0, p^0)= (1, \bm{0}, 1)$ and $\gamma=7/5$. The post-shock state, $\textbf{W}^\text{IN}$, is computed with the Rankine--Hugoniot relations \eqref{eq:RHconditons} as a function of the Mach number.
As in \cite{HENNEMANN2021}, the shock is initially located at $x=0.5$, so that it reaches the step at its corner at $t=0$: the post-shock state is imposed for $x\leq0.5$ and the pre-shock state for $x>0.5$.
The final time is $t_\text{final}=1/\Ma$.
The boundary conditions are a supersonic inflow on the left boundary, a supersonic outflow on the right boundary and walls elsewhere. \\
The diffracted shock wave expands around the corner and the subsequent wave interactions lead to a rarefied zone, which may cause trouble to high-order schemes.
The mesh is made of $N_c\simeq 1.4$ million %
triangular cells, with a characteristic length $h=3.125\times 10^{-3}$, reduced by a factor $4$ around the corner, see figure~\ref{fig:Diffrac_2Dcurves}-top panel.
In figure~\ref{fig:Diffrac_2Dcurves} we present the density computed by the third-order CWENO MP FV scheme for $\Ma=3$ (left panel) and $\Ma=100$ (right panel).
The scheme runs without any positivity issue, although the density drops to $7.68\times 10^{-2}$
and $1.69\times 10^{-2}$ respectively.
Moreover, there is no sign of spurious instability along the shock wave, as sometimes observed with purely face-based schemes of Roe or HLLC type, see \cite{Quirk1997,FLEISCHMANN2020}.
\subsection{Forward-facing step} \label{ssec:FFS}
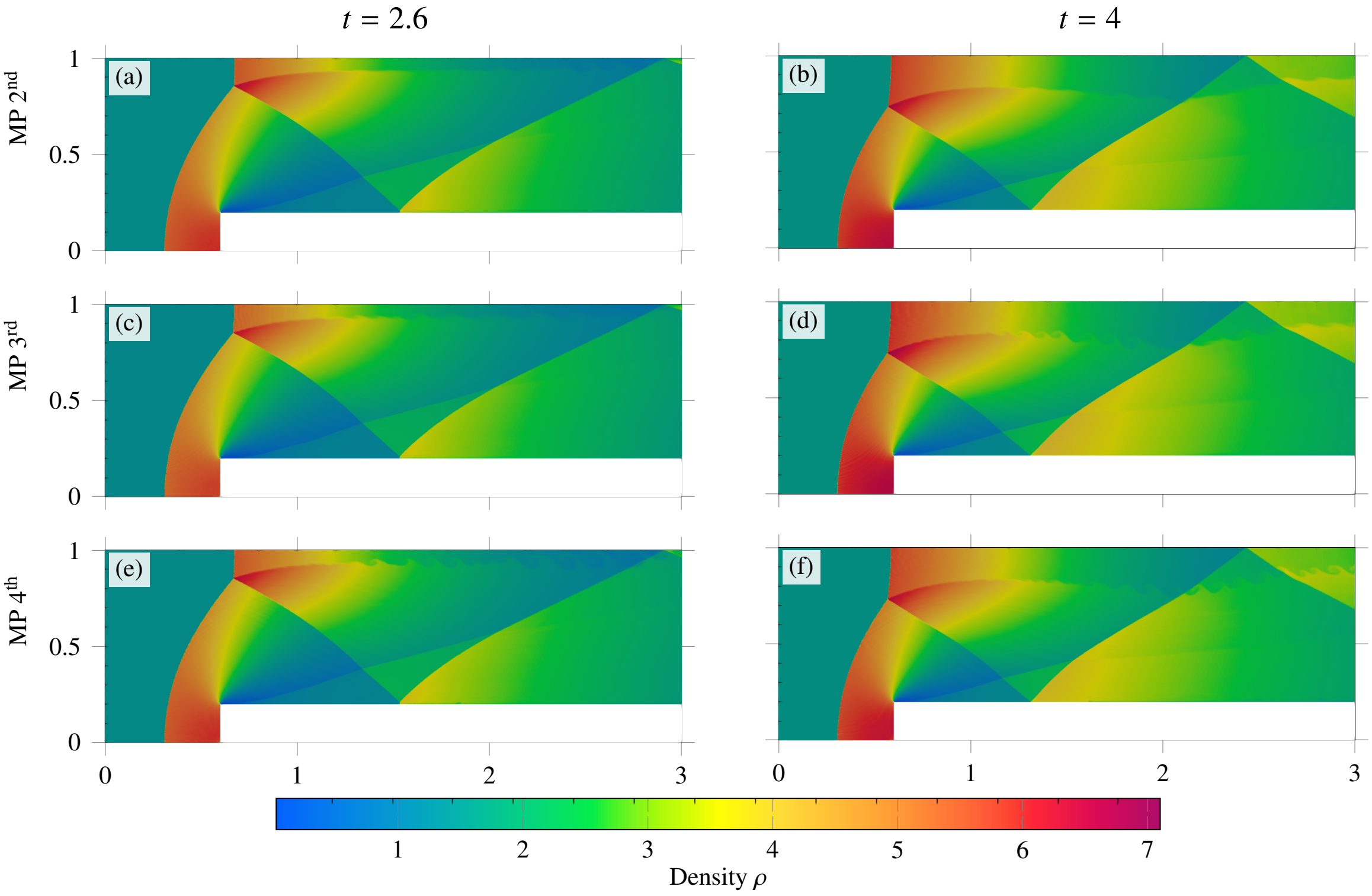
\begin{figure}
\begin{center}\begin{minipage}{\linewidth}\centering
  \centering
  \newcommand{\cell}[3]{%
    \begin{tikzpicture}
    \begin{axis}[ffs, xtick={0,1,2,3}, ytick={0,0.5,1}, #3]
      \addplot graphics[xmin=0,xmax=3,ymin=0,ymax=1]{#1};
      \paneltag{#2}
    \end{axis}
    \end{tikzpicture}}
  \begin{tabular}{@{}c@{\hspace{4pt}}c@{\hspace{4pt}}c@{}}
    & $t=2.6$ & $t=4$ \\
    \rotatebox{90}{\footnotesize\quad MP $2^{\text{nd}}$} &
    \begin{minipage}{0.47\linewidth}\cell{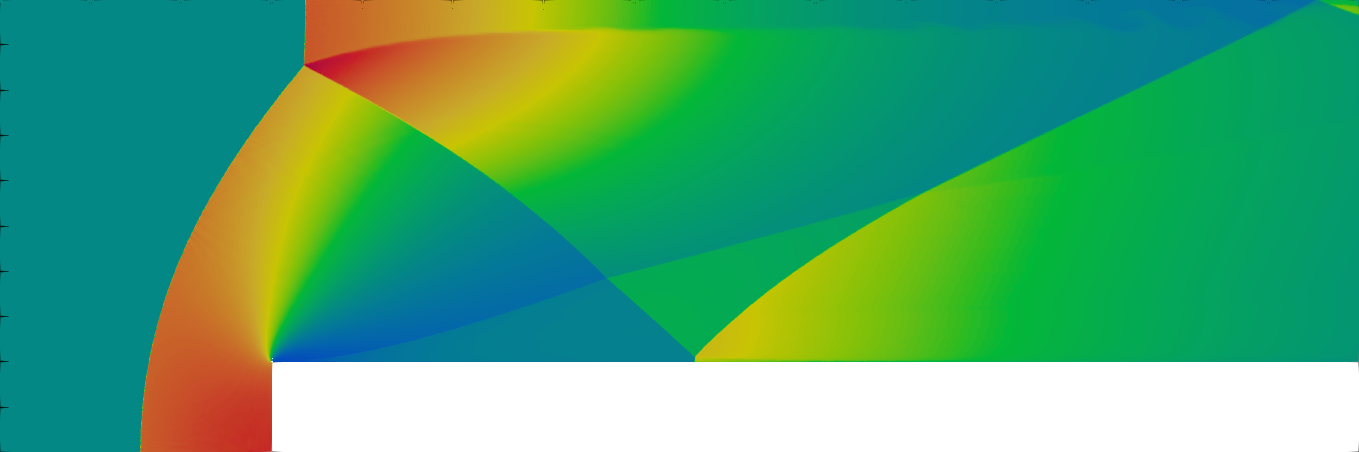}{(a)}{xticklabels=\empty}\end{minipage} &
    \begin{minipage}{0.47\linewidth}\cell{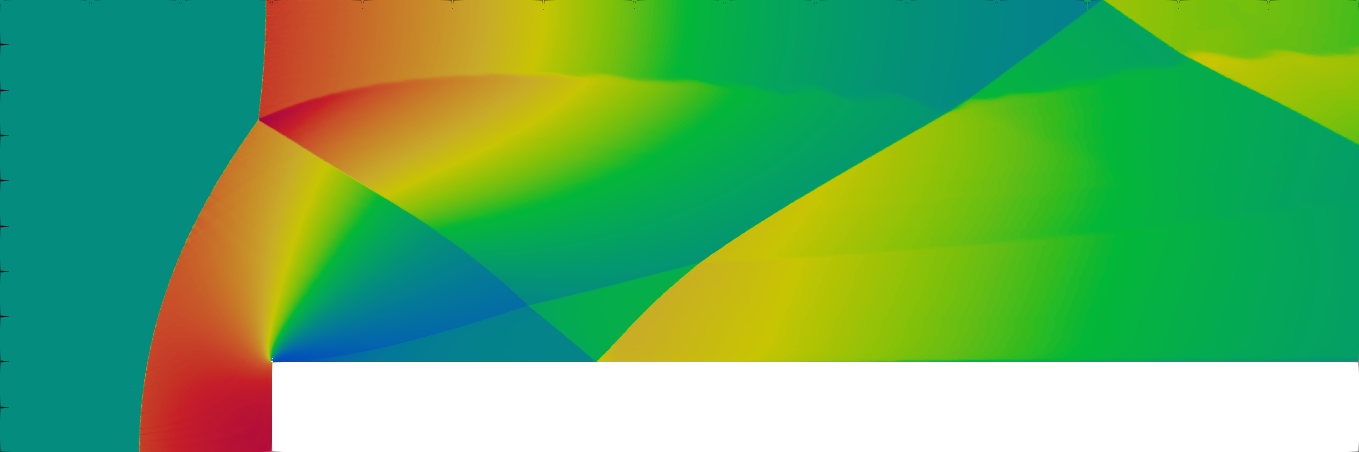}{(b)}{xticklabels=\empty, yticklabels=\empty}\end{minipage}\\
    \rotatebox{90}{\footnotesize\quad MP $3^{\text{rd}}$} &
    \begin{minipage}{0.47\linewidth}\cell{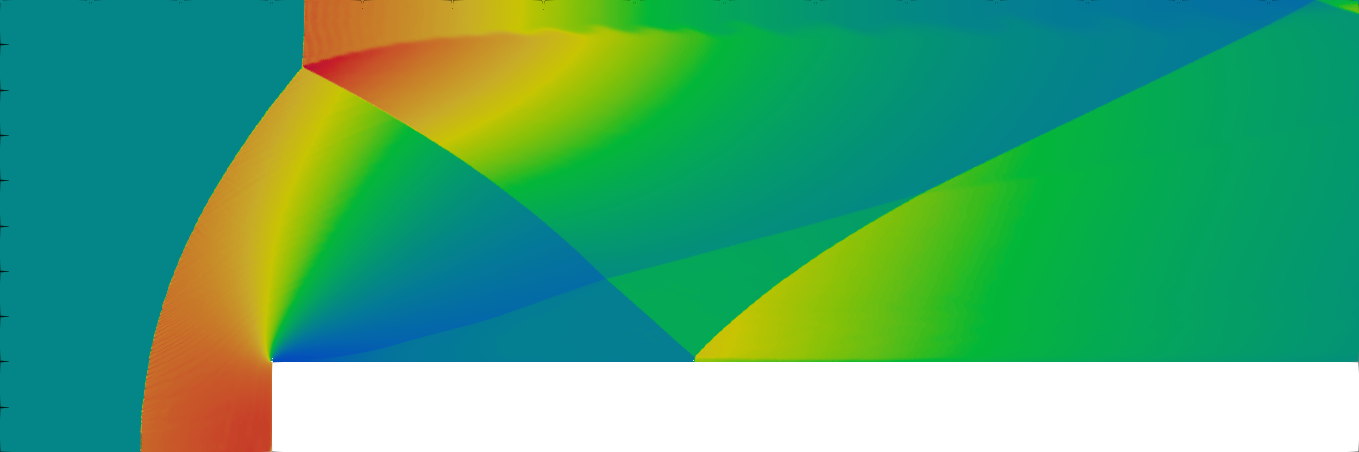}{(c)}{xticklabels=\empty}\end{minipage} &
    \begin{minipage}{0.47\linewidth}\cell{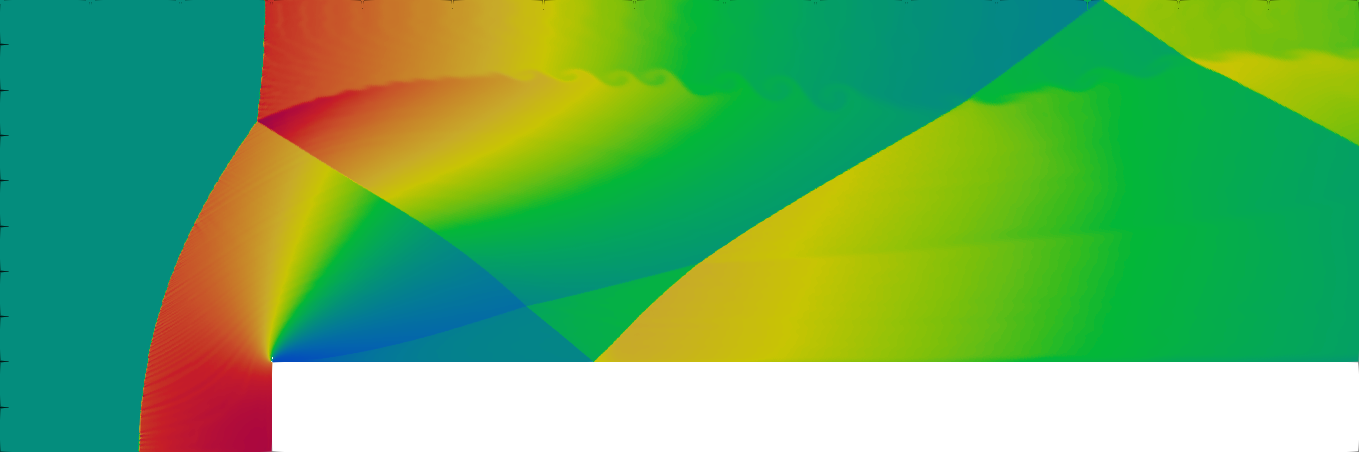}{(d)}{xticklabels=\empty, yticklabels=\empty}\end{minipage}\\
    \rotatebox{90}{\footnotesize\quad MP $4^{\text{th}}$} &
    \begin{minipage}{0.47\linewidth}\cell{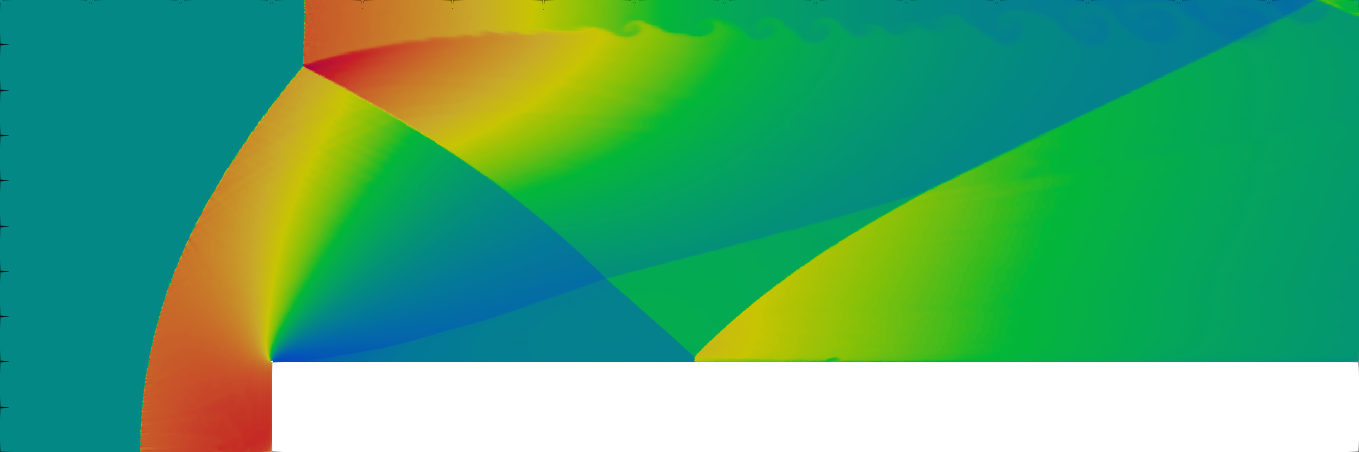}{(e)}{}\end{minipage} &
    \begin{minipage}{0.47\linewidth}\cell{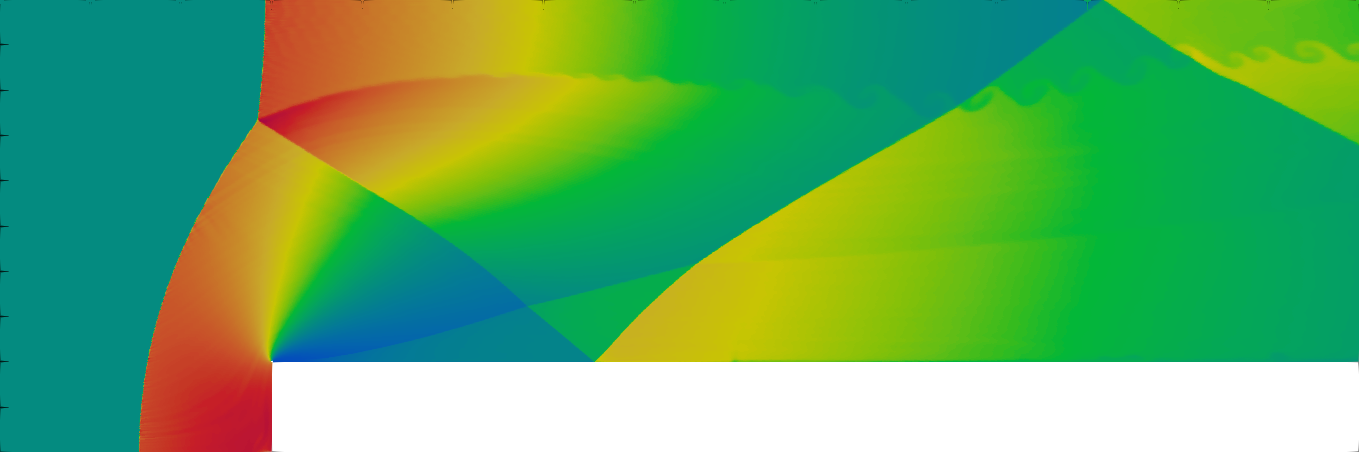}{(f)}{yticklabels=\empty}\end{minipage}
  \end{tabular}
  \colbar\end{minipage}
  \end{center}  
  \caption{Forward-facing step --- 
    Density on unstructured triangular meshes at time $t=2.6$ (left) and $t=4.0$ (right) ---
    From top to bottom: second-order MP, third-order CWENO MP and quasi-fourth-order CWENO MP FV schemes, on the meshes of table~\ref{tab:ffs_mesh_CPU}.
  }
	\label{fig:ffs_compareOrders}
\end{figure}

Let us simulate the forward-facing step (FFS) problem \cite{Woodward_1984},
which consists of a Mach 3 flow in a wind tunnel with a forward-facing step.
The initial condition is a uniform gas with density $\rho=\gamma$,
pressure $p=1$ and velocity $(u,v)=(3,0)$, with $\gamma=1.4$.
The computational domain is $\Omega = [0,3] \times [0,1] \setminus [0.6,3] \times [0,0.2]$.
Reflective wall boundary conditions are applied on the upper and lower boundaries of the domain, whereas inflow and outflow boundary conditions are applied at the left entrance and at the right exit, respectively.
The solution of this problem involves shock waves interacting with the boundaries; the solution is classically observed at the final time $t_{\text{final}}=4$. Many small-scale features develop, which may be difficult to capture for dissipative schemes.
In \cite{DG_MOOD_14,Takis2026}, several smooth zones separated by shock waves are observed, along with Kelvin--Helmholtz instabilities developing along the upper slip line, which persist when they cross the shock waves.
We consider unstructured triangular meshes with characteristic length $h$, reduced by a factor $4$ around the corner. In order to assess the ability of our scheme to resolve instabilities and small-scale features, we compare the same scheme with different orders of accuracy.
Namely, we compare the second-order MP FV scheme of \cite{Delmas2024}, the third-order CWENO MP FV scheme presented in Section~\ref{ssec:3rd}, and the quasi-fourth-order one described in Section~\ref{ssec:4thCWENO}.
Since no exact solution is available, the comparison is designed so that all the simulations require a comparable computational time, the meshes becoming coarser as the order increases. \\
In  the left panel of figure~\ref{fig:ffs_compareOrders} we show the density field obtained with the three MP schemes at the intermediate time $t=2.6$, when the contact discontinuity emanating from the triple point has just formed. For the same computational resources, increasing the order of accuracy clearly improves the resolution of the Kelvin--Helmholtz instability:
it is completely smeared out by the second-order scheme, better captured by the third-order one, and even better by the quasi-fourth-order version.
Similar but less pronounced effects can be observed in the right panel of figure~\ref{fig:ffs_compareOrders}, at $t_{\text{final}}=4$.
The smaller gain brought by the quasi-fourth-order version is possibly due to the fact that only the space discretization is fourth-order accurate, while the third-order SSPRK scheme is still used for the time discretization, which makes this scheme a hybrid between third- and fourth-order accuracy.\\
For completeness, table~\ref{tab:ffs_mesh_CPU} gives the number of cells $N_c$ used for each simulation together with the corresponding total CPU time (summed over all cores and for the whole simulation).
For about the same CPU time, the second-order scheme can afford more than twice as many cells as the third- and quasi-fourth-order schemes. However, 
figure~\ref{fig:ffs_compareOrders}
shows that the high-order CWENO MP schemes resolve more small-scale structures at comparable total cost. The difference between the third- and quasi-fourth-order schemes is less pronounced. Indeed, our quasi-fourth-order scheme has a cost per cell comparable to that of the third-order one, because it shares the same quadrature rule and the same SSPRK3 time discretization.
(Note that these conclusions are confirmed by other mesh resolutions not reported here.)
\begin{table}[h!]
	\centering
	  \numerikEight
      \input{TABLES/ffs_comparison_mesh_CPU}
    \caption{Forward-facing step problem at $t_{\text{final}}=4$ --- Number of cells and total CPU times (seconds) for the MP FV schemes of different orders of accuracy.}
    \label{tab:ffs_mesh_CPU}
\end{table}
If the same mesh were used for the three MP schemes, regardless of the CPU time, the differences in favour of the high-order versions would presumably be even more pronounced.
This test shows that high-order MP schemes are able to capture complex flow structures more accurately and more efficiently, without creating spurious effects.

\subsection{Mach 20 flow past a cylinder} \label{ssec:M20}
\begin{figure}
	\centering
    \includegraphics[width=0.34\textwidth,trim = 350 0 450 0, clip]{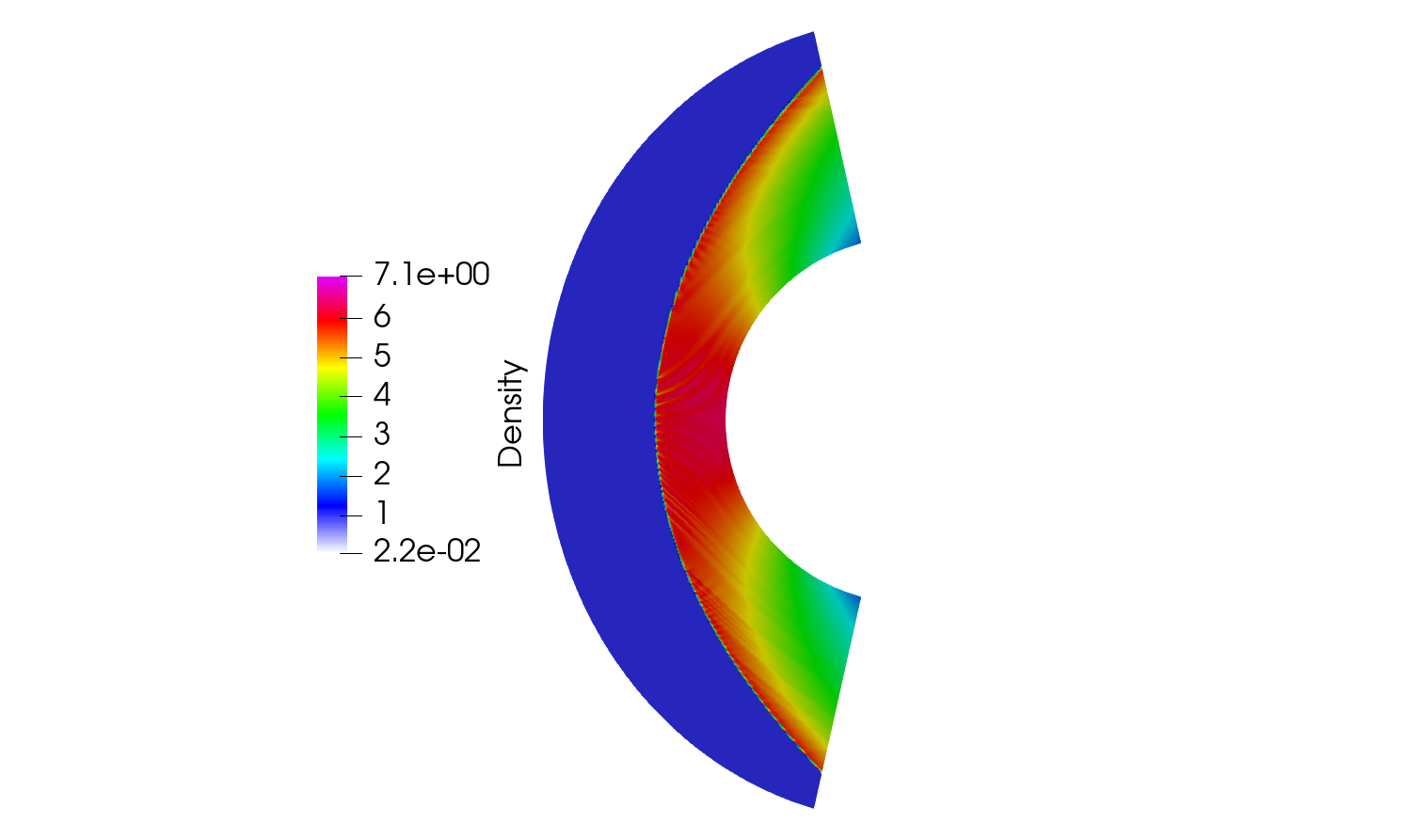}
    \hspace*{-1cm}\includegraphics[width=0.40\textwidth,trim = 250 0 450 0, clip]{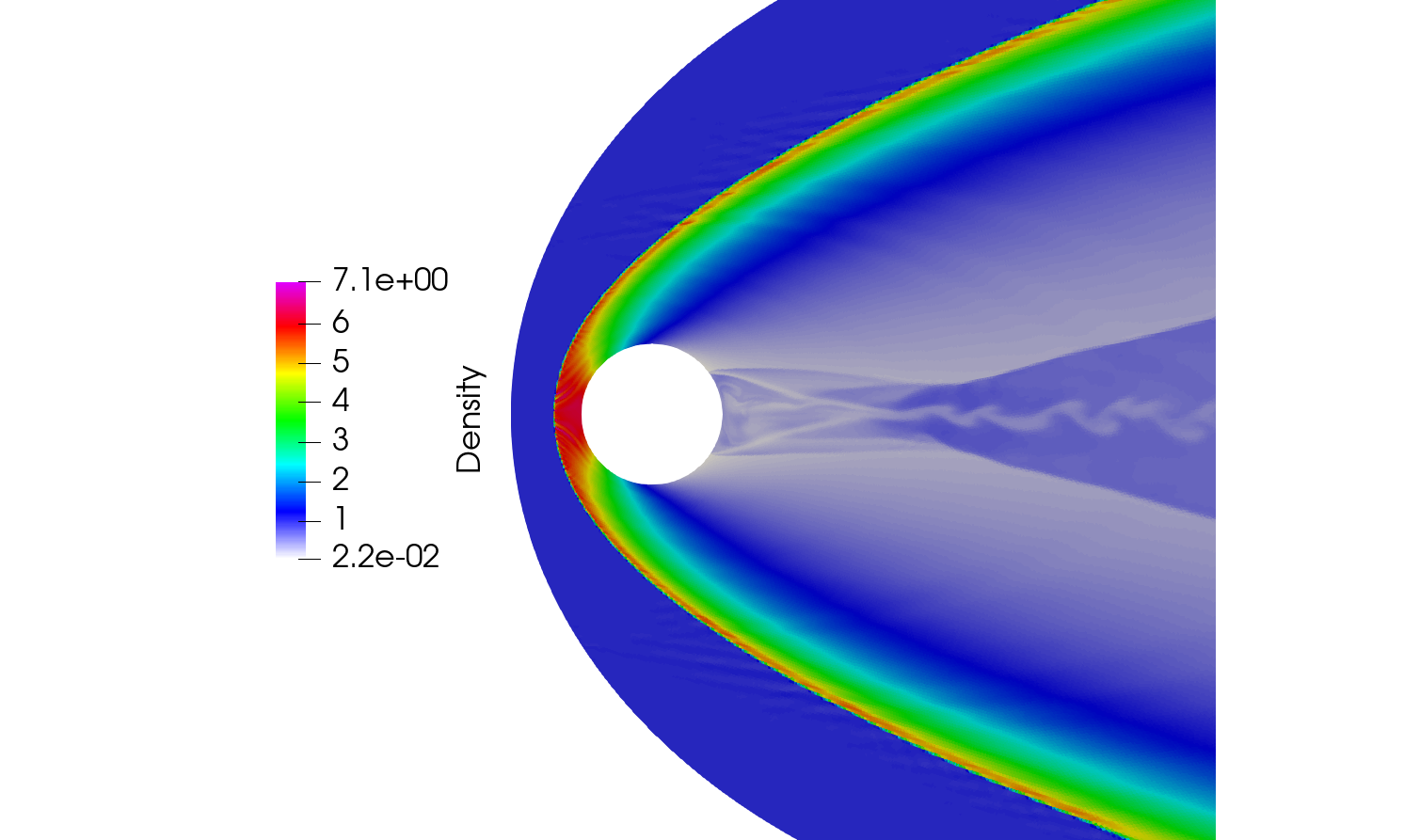}
    \includegraphics[width=0.3\textwidth,trim = 250 0 450 00, clip]{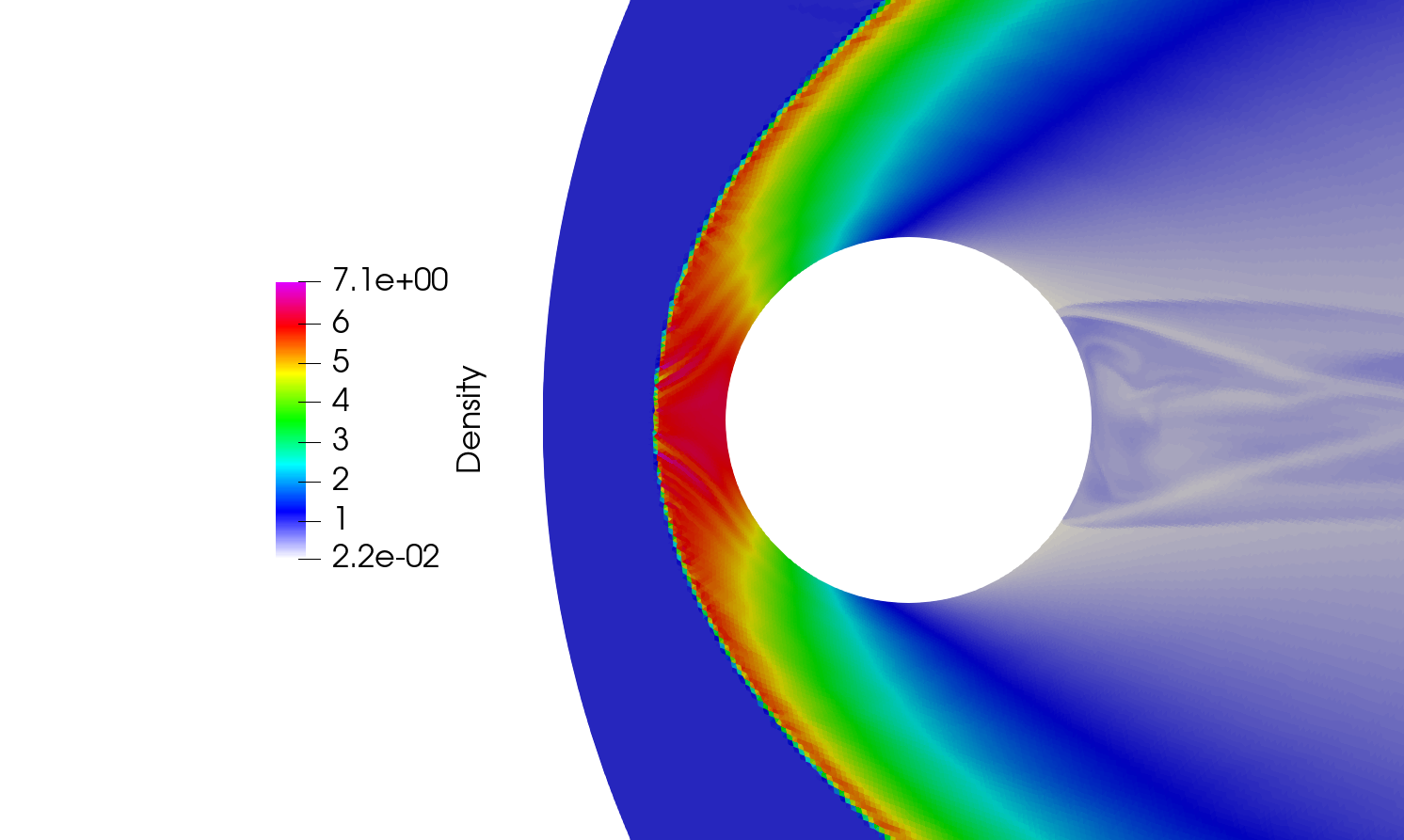}
    \caption{Hypersonic flow past a (half-)cylinder --- third-order CWENO MP scheme ---
    Left: density for the half-cylinder on a triangular grid  ---
    Middle: density for the full cylinder on a triangular grid ---
    Right: zoom on the middle panel.
  	}
	\label{fig:fpcM20}
\end{figure}

The hypersonic flow past a (half-)cylinder is a well-known challenging test case for numerical methods, since some schemes may develop spurious instabilities such as the carbuncle phenomenon \cite{Peery_1988,Gaitonde_1992,Pandolfi_2001,Rodionov_2017}, or be too dissipative, which spoils the capture of boundary layers when the Navier--Stokes equations are solved \cite{Delmas_Diffusion2026,Delmas2026}.
An interesting property of the first- and second-order MP FV schemes is their insensitivity to the carbuncle instability in 2D and 3D \cite{Gallice2022, Delmas2024}, while maintaining a good accuracy without large spurious oscillations.
The goal of this test is to check that the third-order version retains this property.
\begin{figure}
	\centering
    \begin{minipage}[b]{0.49\textwidth}
        \centering
        \includegraphics[width=\linewidth]{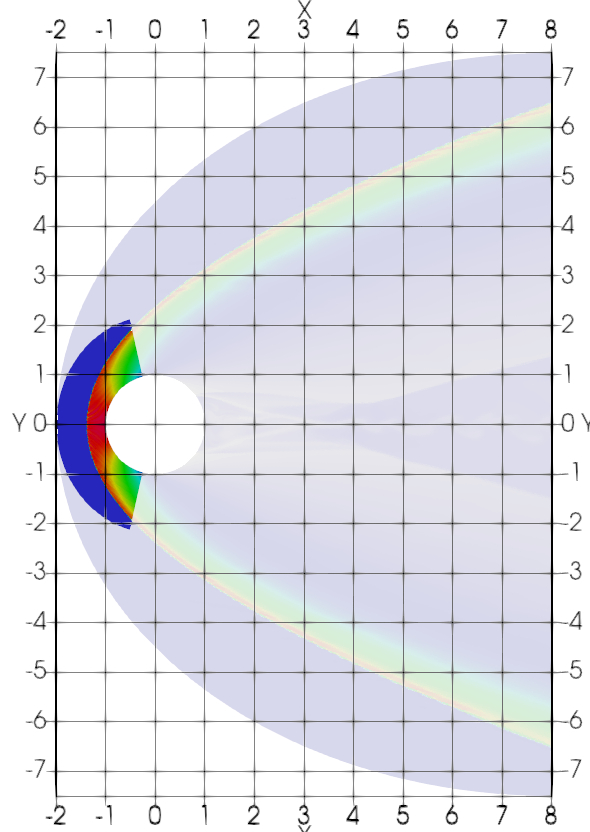}
    \end{minipage}
    \begin{minipage}[b]{0.49\textwidth}
        \centering
        \includegraphics[width=\linewidth]{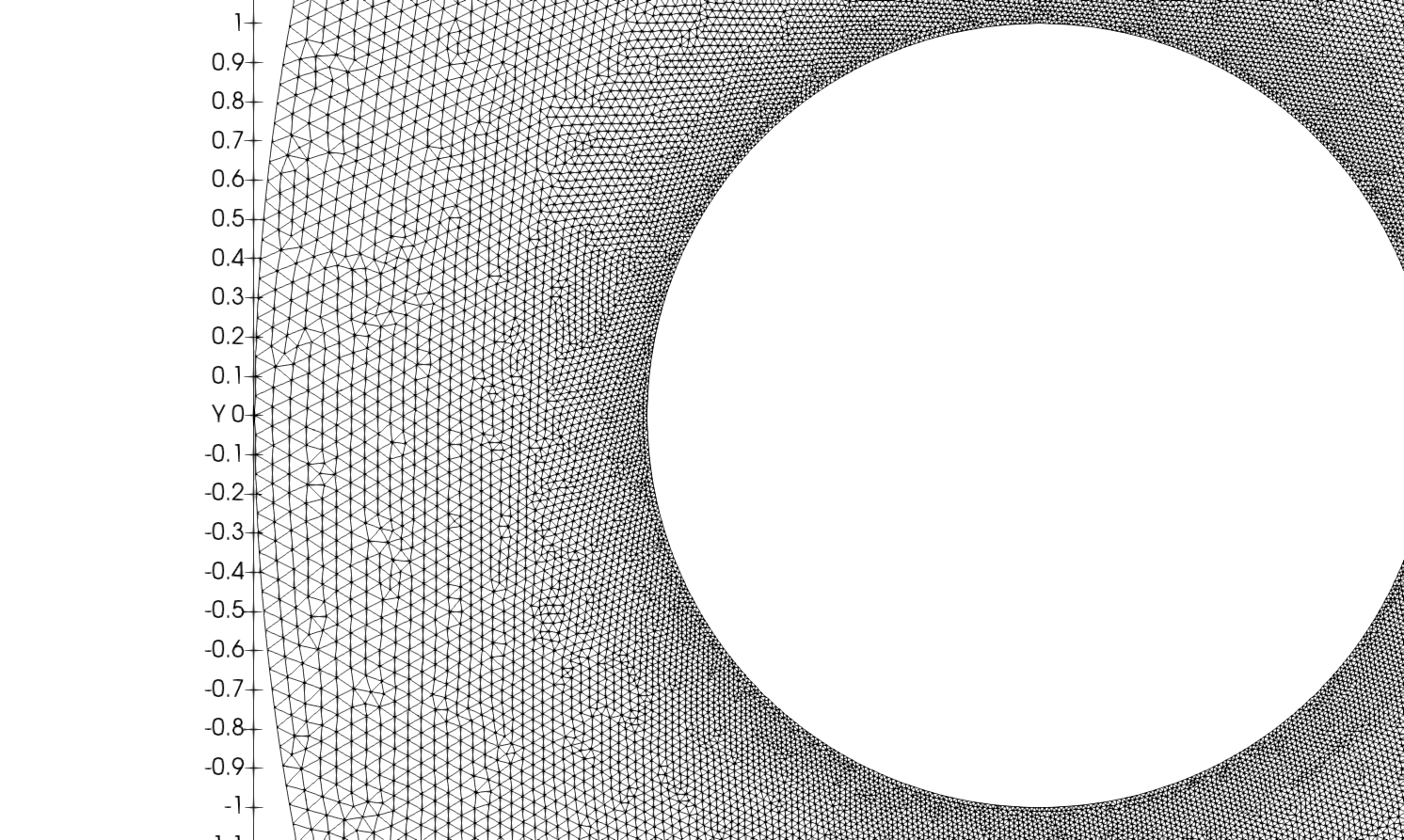}
        \vspace{0.5cm}
        \includegraphics[width=\linewidth]{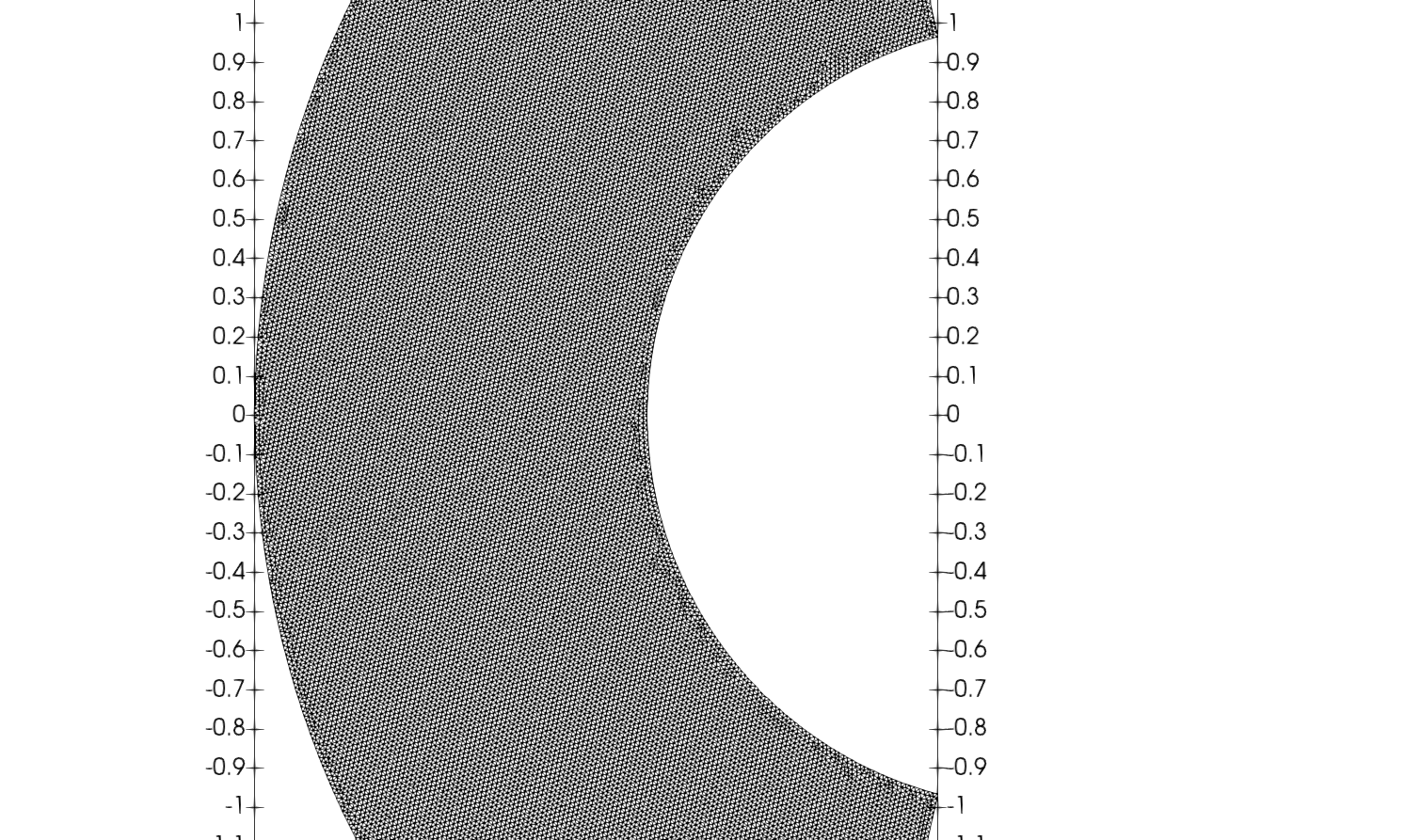}
    \end{minipage}
    \caption{Computational domain for the $\Ma = 20$ cylinder problem ---
    Left: the cylinder of radius $1$ centered at the origin is either embedded in the full domain $\Omega=[-2,8]\times [-8,8]$ (light-shaded region), or only its front half is considered in a truncated domain (dark-shaded region) ---
    Top right: zoom on the triangular grid for the full cylinder test case ---
    Bottom right: zoom on the triangular grid for the half-cylinder test case.
    }
	\label{fig:sketch_cylinder}
\end{figure}
Following \cite{Rodionov_2017}, we simulate an inviscid flow at Mach number $\Ma=20$ around a cylinder (or half-cylinder) blunt body, the incoming hypersonic flow being characterized by $(\rho_0, \v_0, p_0) = (1, (\Ma\sqrt{\gamma}, 0), 1)$ and $\gamma=7/5$. The flow enters through the left boundary, where an inflow condition is prescribed. A wall boundary condition is prescribed on the cylinder surface, while free outflow conditions are prescribed on the upper and lower boundaries. \\
The computational domain is large enough and contains the half- or full cylinder of radius $R=1$ centered at the origin, see figure~\ref{fig:sketch_cylinder}-left panel.
The triangular mesh of the full domain is made of $N_c=197\,496$ triangles, refined close to the cylinder, while for the half-cylinder $N_c=65\,859$ quasi-uniform Delaunay triangles are used, see figure~\ref{fig:sketch_cylinder}-right panels. \\
The resulting quasi-steady flow is computed with an explicit time-marching procedure, \ie the simulation is stopped 
at time $T=4$ when the residual has dropped by several orders of magnitude.
Notice that, for the full cylinder test, the Mach number is initially set to $\Ma =1$ and then increased linearly over the fictitious time interval $0.05 \leq t \leq 0.8$ up to $\Ma = 20$.
This ramping is required to handle the severe rarefaction waves occurring behind the cylinder, which could otherwise lead to unphysical states.
In figure~\ref{fig:fpcM20} we present the density computed by the third-order CWENO MP FV scheme on triangular grids for the half- and full cylinder.
The third-order CWENO MP FV scheme produces accurate results, without any visible spurious oscillation or carbuncle, contrary to the first-order HLLC or Roe schemes. Some information and comparisons about this test are provided in \cite{Delmas2026}.
As already observed in \cite{Delmas2024}, the first- and second-order MP schemes are insensitive to this instability, and so is the third-order version presented in this work.
\subsection{Diffraction of a shock wave around a sharp wedge} \label{ssec:Needle}
\begin{figure}
	\centering
    \scalebox{0.49}{\input{FIG/needle/drawingM159.tex}}
    \includegraphics[width=0.49\linewidth]{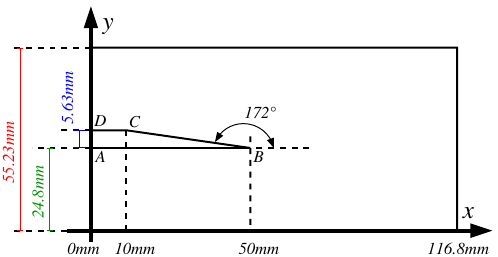}
  	\caption{
    Left: sketch of the flow features for the diffraction of a shock wave around a sharp wedge, for Mach numbers greater than $\Ma = 1.35$ ---
    Right: computational domain.
  	}
	\label{fig:sketch_needle}
\end{figure}

\begin{figure}
	\centering
    \includegraphics[width=0.495\linewidth]{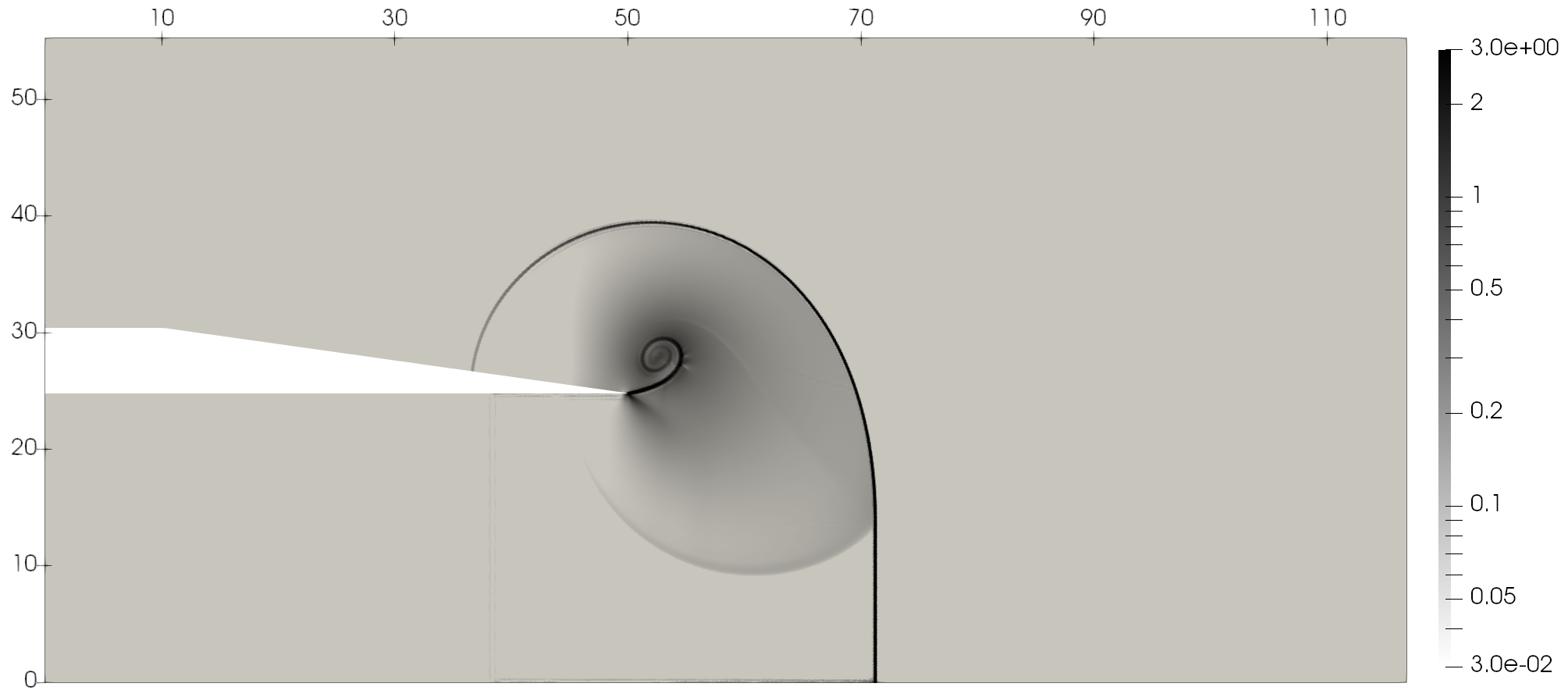}
    \includegraphics[width=0.495\linewidth]{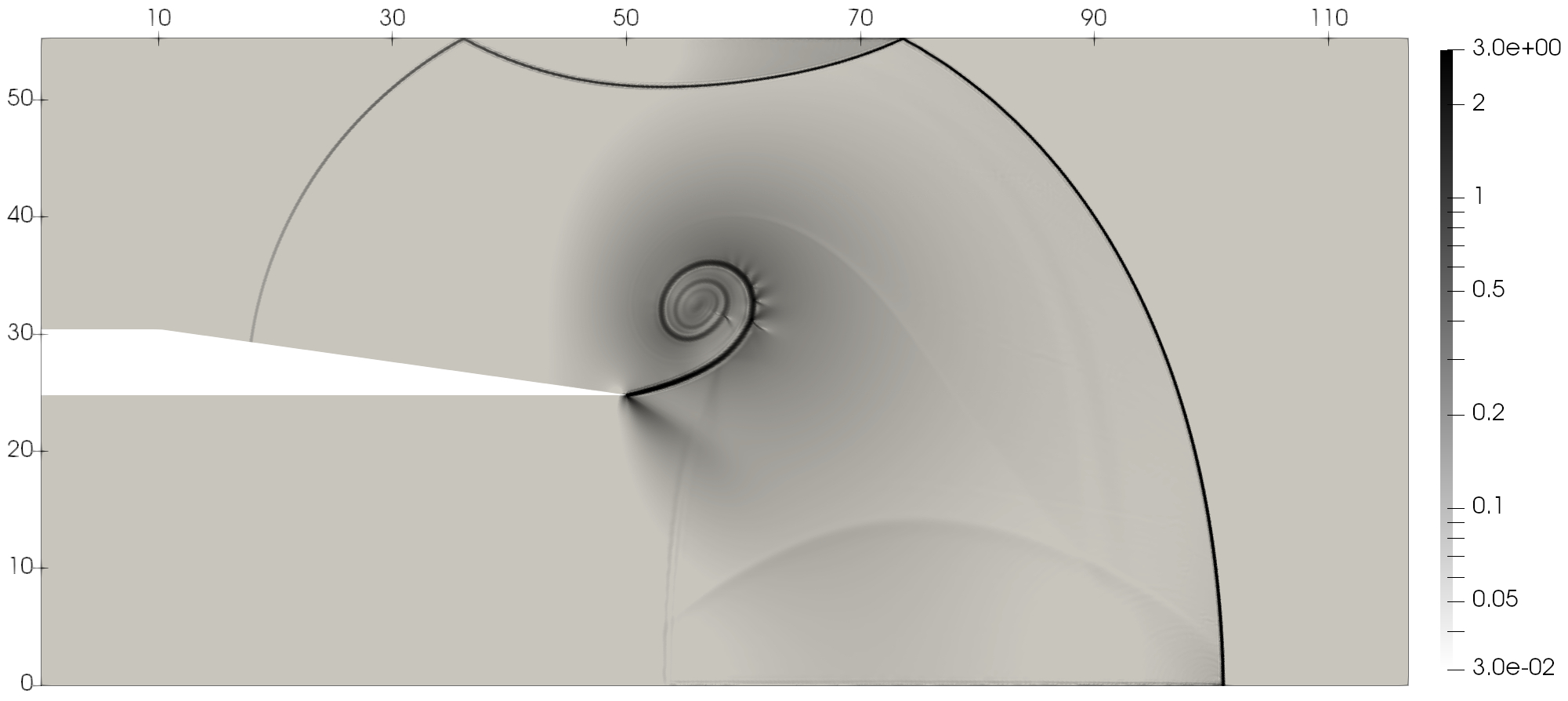}
    \includegraphics[width=0.495\linewidth]{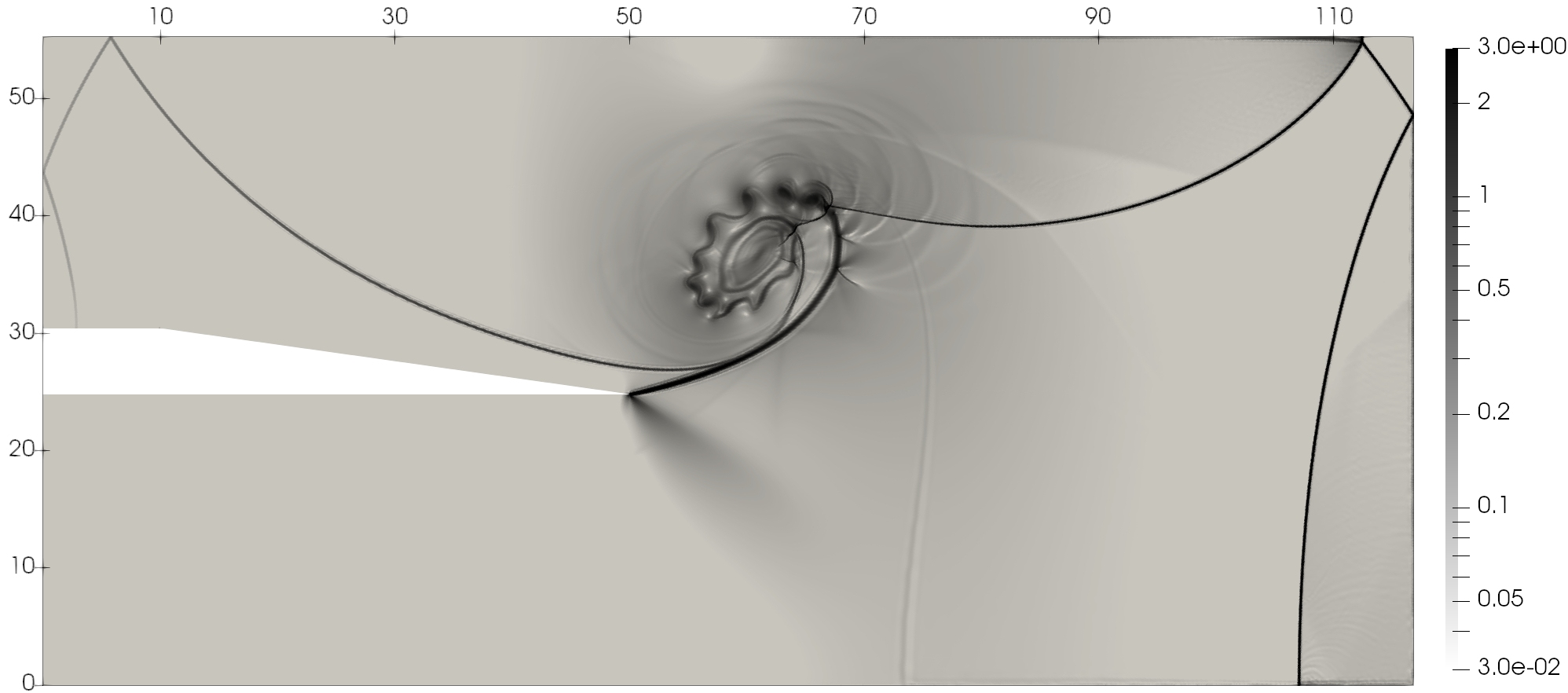}
    \includegraphics[width=0.495\linewidth]{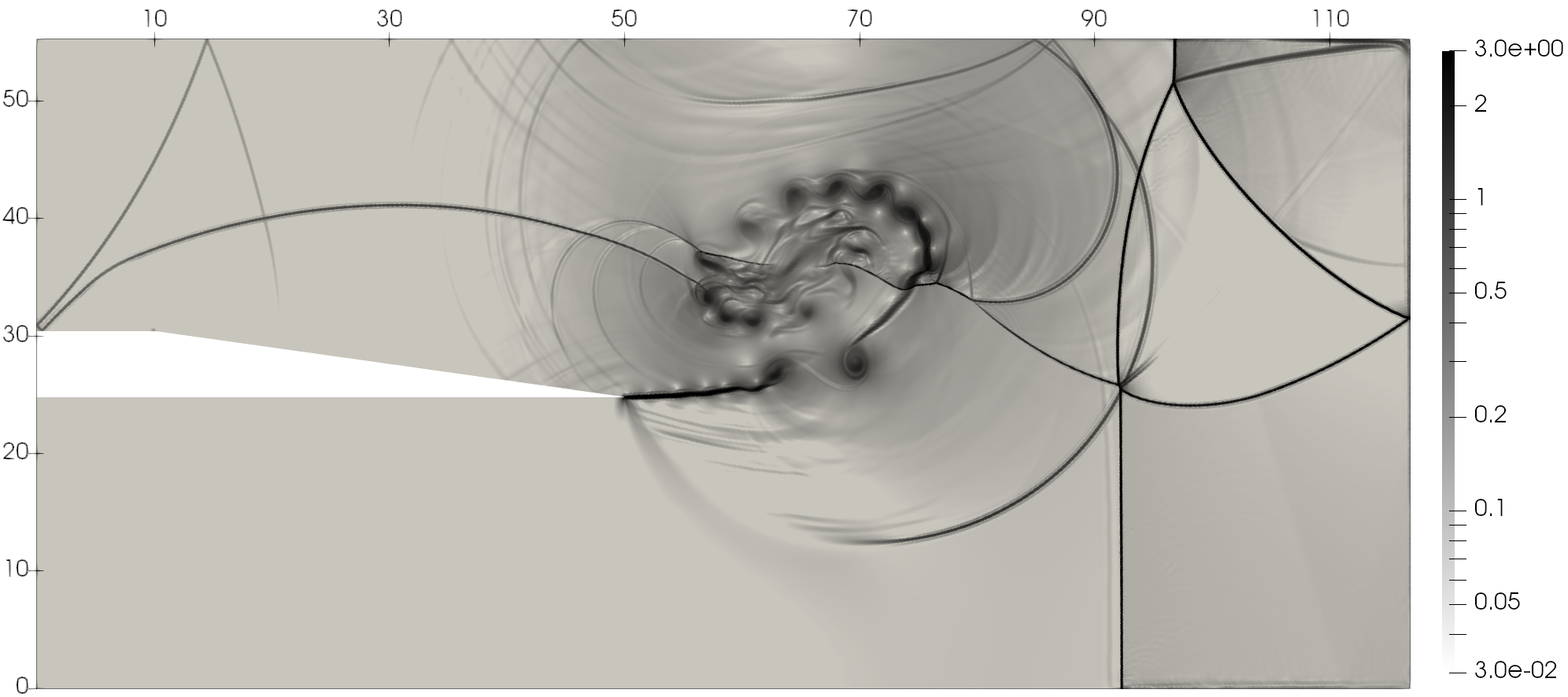}
  	\caption{Diffraction of a shock wave around a sharp wedge --- Numerical Schlieren (momentum gradient) ---
    Results of the third-order CWENO MP FV scheme on a mesh of $N_c\simeq 3.7 \times 10^6$ triangles at four different times.
  	}
	\label{fig:needle_results0}
\end{figure}

\begin{figure}
	\centering
    \includegraphics[width=0.245\linewidth]{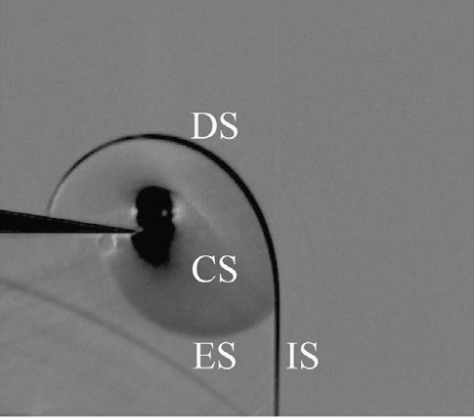}
    \includegraphics[width=0.245\linewidth]{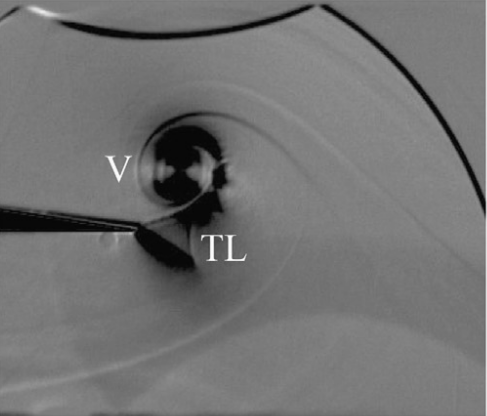}
    \includegraphics[width=0.245\linewidth]{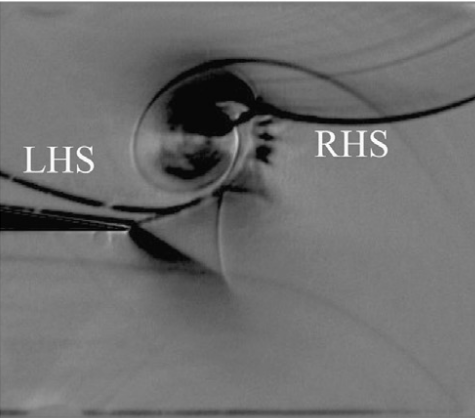}
    \includegraphics[width=0.245\linewidth]{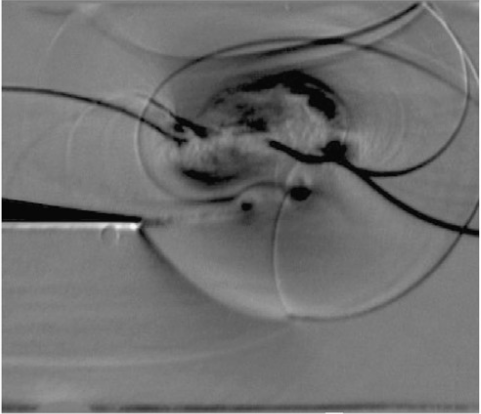}\\
    \includegraphics[width=0.245\linewidth]{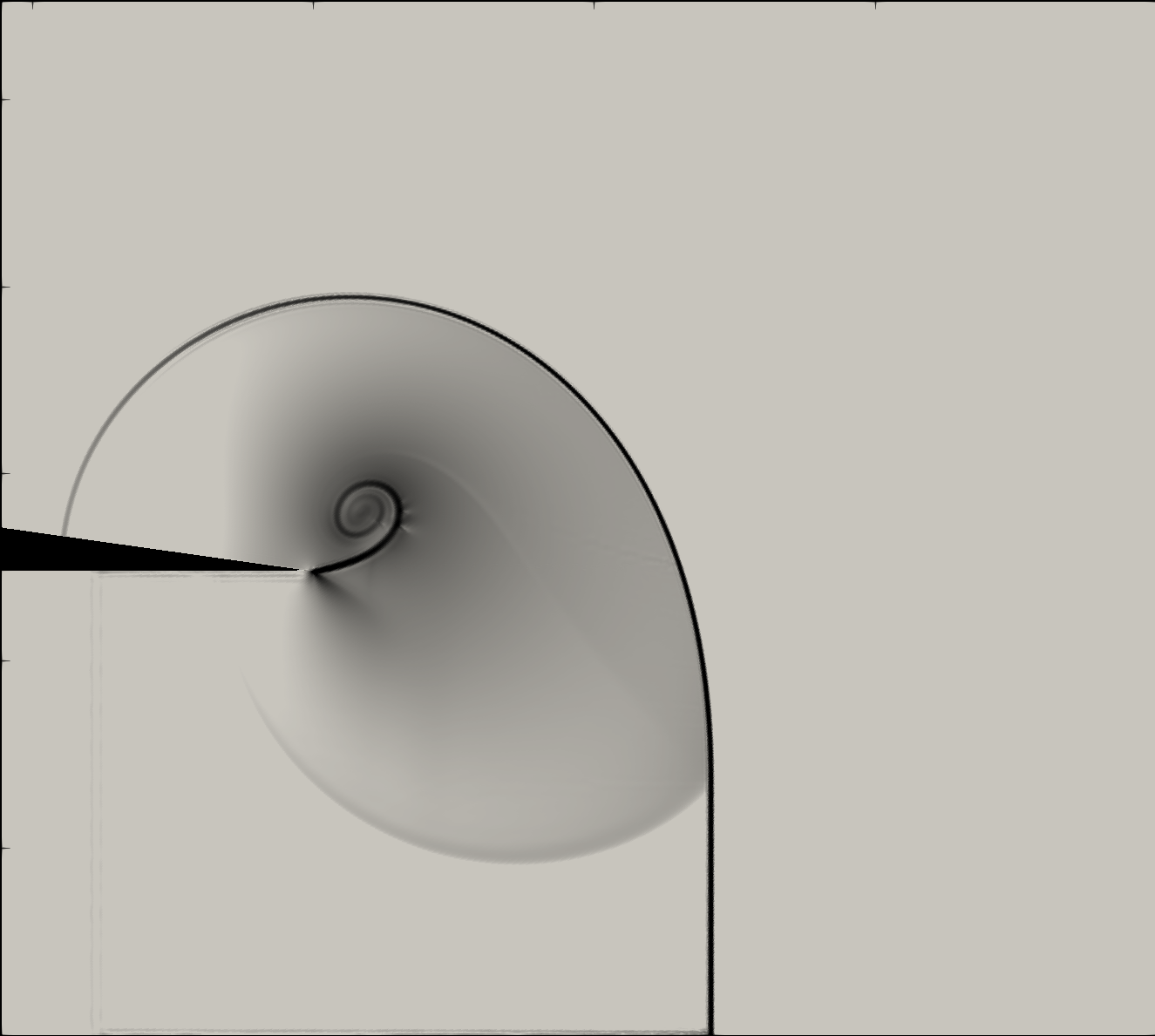}
    \includegraphics[width=0.245\linewidth]{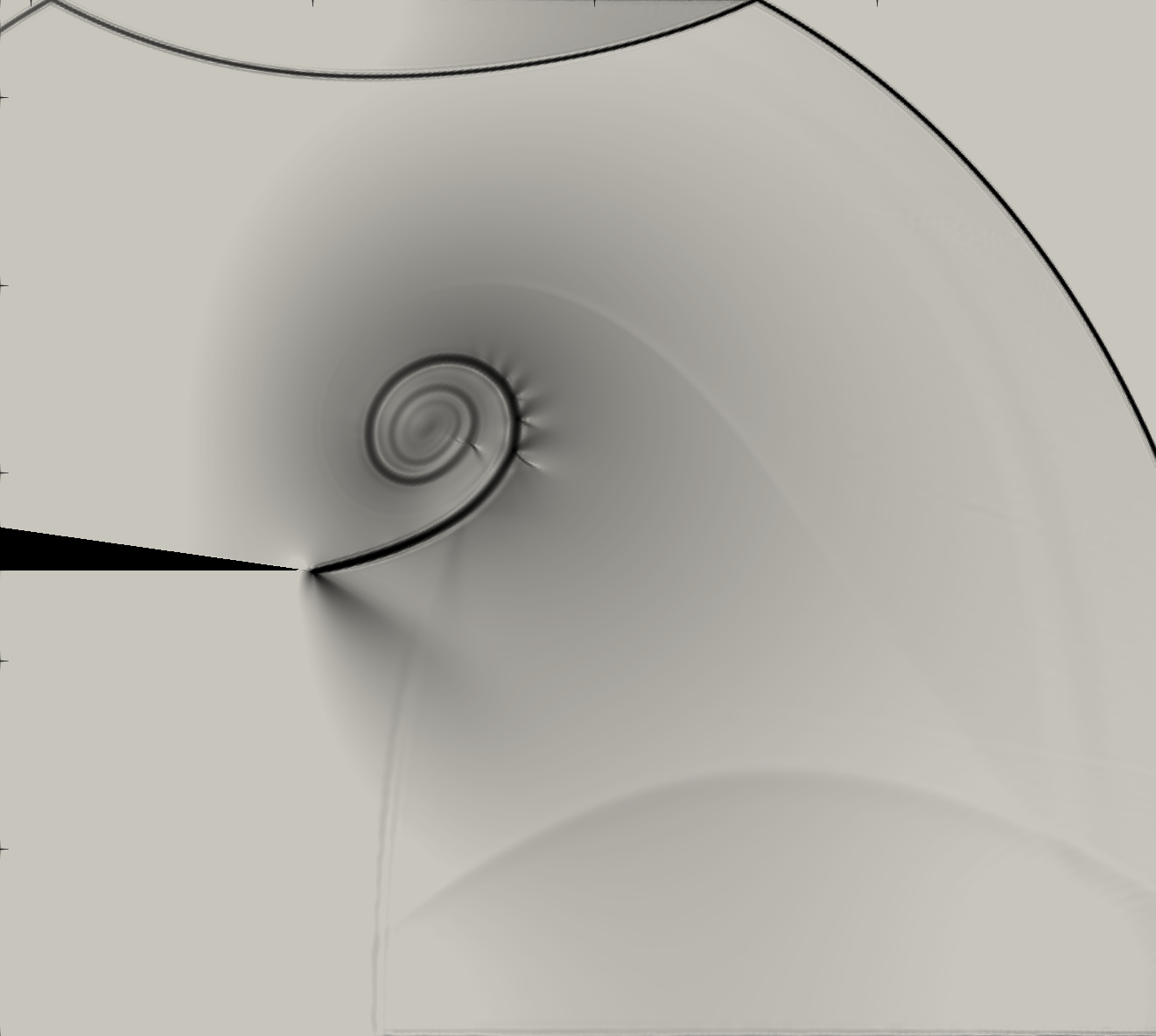}
    \includegraphics[width=0.245\linewidth]{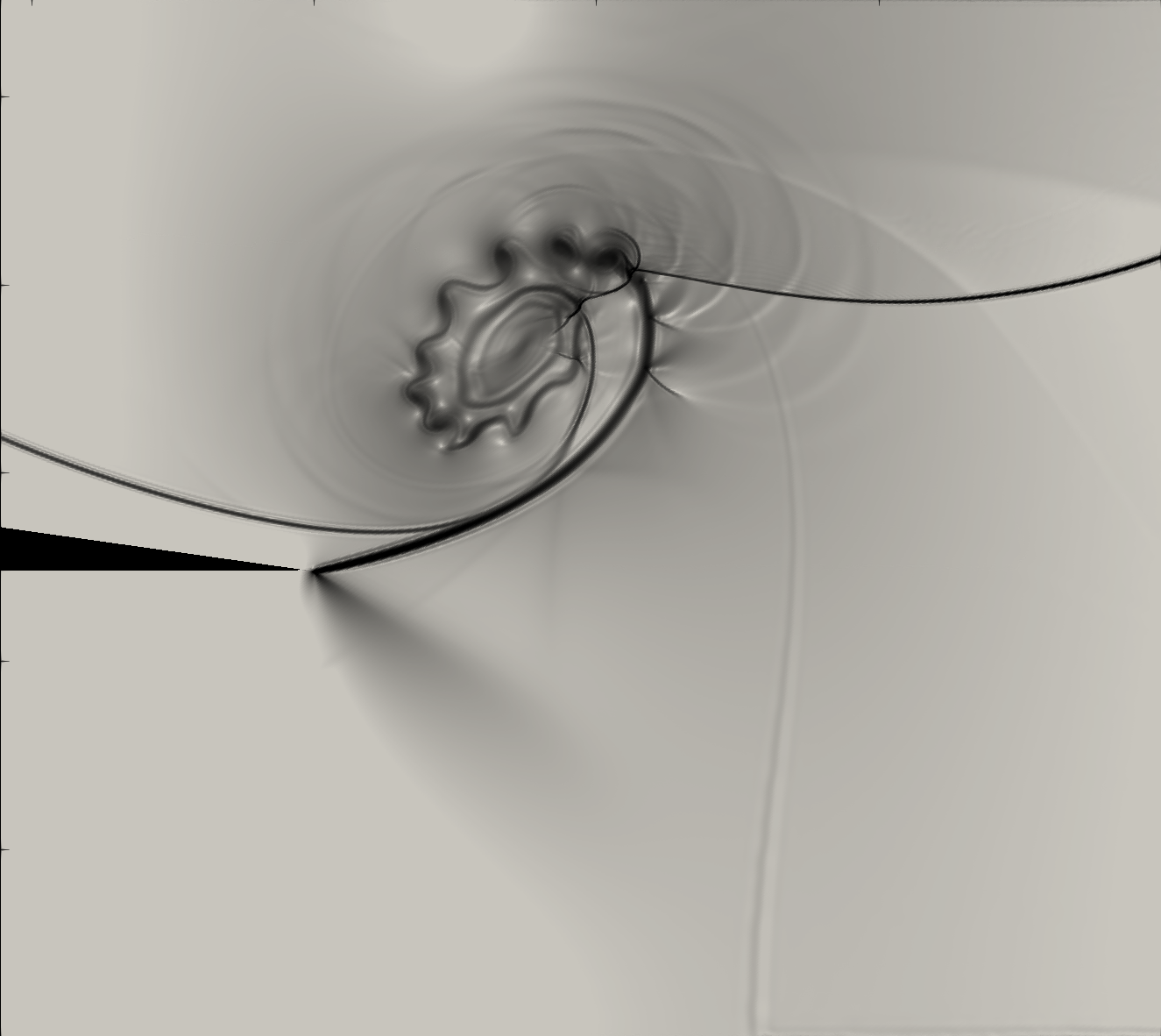}
    \includegraphics[width=0.245\linewidth]{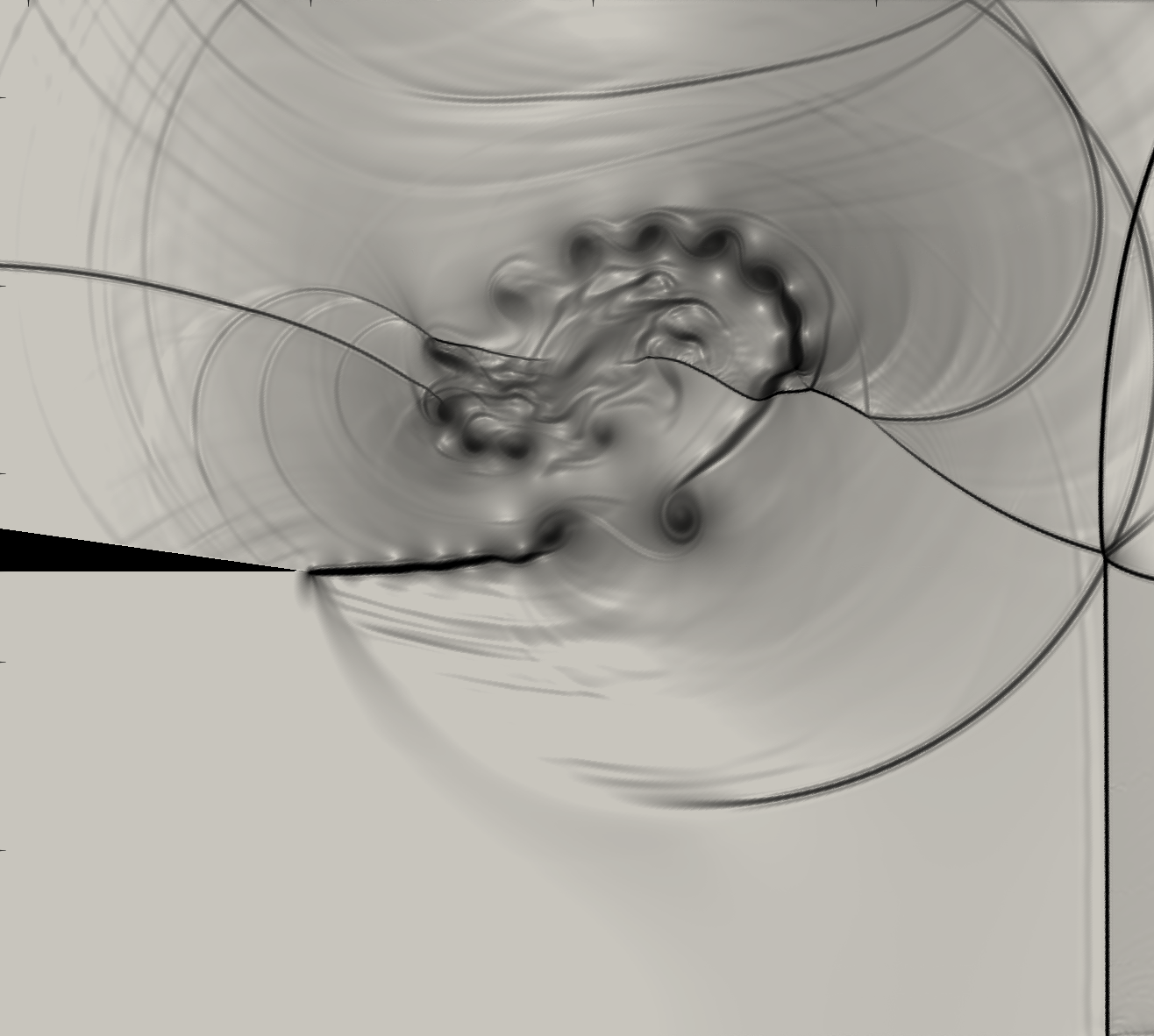}
  	\caption{Diffraction of a shock wave around a sharp wedge --- Zooms and comparison with experimental data ---
    Top panels: experimental results from \cite{Gnani} ---
    Bottom panels: results of the third-order CWENO MP FV scheme on a mesh of
    $N_c\simeq 3.7 \times 10^6$ triangles.
  	}
	\label{fig:needle_results}
\end{figure}

For this last test, we consider the diffraction of a shock wave around a sharp wedge, hereafter called the ``needle''.
The basic physical mechanisms of shock wave diffraction have been studied for a wide range of corner angles and flow speeds, with a focus on sharp geometries \cite{Skews2005}.
We adopt the setup proposed in \cite{Gnani} for the Mach number $\Ma=1.59$; experimental results are reported in the same reference.
A sketch of the flow features is given in figure~\ref{fig:sketch_needle}-left, and a complete analysis can be found in \cite{Gnani}. In summary, behind the planar incident shock wave, the flow consists of a curved diffracted shock wave (upper part) and a reflected expansion wave (lower part). The flow structure features a vortex, a contact surface, a shear layer subject to the Kelvin--Helmholtz instability, and complex wave interaction patterns. \\
For Mach numbers greater than $\Ma=1.35$, the incoming flow becomes locally supersonic while expanding in the neighbourhood of the needle, which leads to the development of a lambda-shock structure on the shear layer.
This phenomenon, detected in \cite{Skews2005}, becomes stronger as the shock strength increases \cite{Reeves2012}. \\
The computational domain (in mm) is $\Omega=[0,116.8]\times[0,55.23]$, from which a wedge defined by the points $A=(0,24.8)$, $B=(50,24.8)$, $C=(10,30.43)$ and $D=(0,30.43)$ is removed, see figure~\ref{fig:sketch_needle}-right panel.
An unstructured mesh made of $N_c\simeq 3.7 \times 10^6$ Delaunay triangles is used for this simulation. The pre-shock state is $\textbf{W}^0 = (\rho^0, \v^0, p^0)= (1, \bm{0}, 1)$ and $\gamma=7/5$. The post-shock state, $\textbf{W}^\text{IN}$, is computed with the Rankine--Hugoniot relations \eqref{eq:RHconditons} as a function of the Mach number. The shock position is at $x=5$ on the bottom part of the domain. The boundary conditions are inflow on the left-hand side, and wall-type everywhere else.\\
In figure~\ref{fig:needle_results0} we present the results obtained with the third-order CWENO MP FV scheme as numerical Schlieren images (magnitude of the momentum gradient, in log scale) at the four physical times $t\simeq 60$, $120$, $180$ and $240\,\mu$s. The range of the momentum gradient is $[3\times 10^{-2}, 3]$ (log scale).
In figure~\ref{fig:needle_results} we present zooms of these results, compared with the experimental images of \cite{Gnani}.
Note that the experimental and numerical times only approximately match, due to a lack of information in the experimental paper.
The first row presents the experimental results at times $t\simeq 60$, $120$, $180$ and $240\,\mu$s.
The second row displays the zooms of the numerical results of figure~\ref{fig:needle_results0} on the experimental window.
Overall, we observe a good agreement between the experimental and numerical flow features.
At an early stage (first column), we observe the Diffracted Shock (DS), the Incident Shock (IS), the reflected expansion wave (denoted ES, as in \cite{Gnani}) and a Contact Surface (CS), as described in \cite{Gnani}. These features are captured by the simulation.
The second column corresponds to an intermediate time, at which a Vortex (V) as well as a $\lambda$-Shock (TL) are visible in both the experimental and numerical results.
In the third column, the Left Hand Shock (LHS) and the Right Hand Shock (RHS) emerge from the reflection on the upper surface.
The numerical results capture the intricate structure near the vortex, revealing additional acoustic waves and vortices that are not visible in the experimental data.
In the fourth column, the overall agreement remains excellent; however, the secondary vortices appear damped in the experimental results, while they are well preserved in the numerical simulation.
It is worth noting that the numerical results are obtained by solving the Euler equations, \ie without any physical dissipation, the only dissipation being the numerical one. Given the low dissipation of the third-order MP FV scheme, this discrepancy suggests that physical damping effects present in the experiments (viscosity, three-dimensional effects) are not represented in the simulations.\\
This test case demonstrates that the third-order CWENO MP FV scheme proposed in this paper is capable of producing low-dissipation, oscillation-free results. Such results allow complex and subtle flow patterns to be distinguished, which makes meaningful comparisons with experimental data possible. However, a more advanced analysis would be required to fully exploit the numerical results in detailed comparisons with experimental observations.

\section{Conclusions and perspectives} \label{sec:conclusions}
In this work, we have extended the subface-based multi-point finite volume scheme of \cite{Gallice2022,Delmas2024} for the Euler equations of gas dynamics to third order of accuracy on unstructured meshes. The key ingredient is a Gauss--Lobatto quadrature of the face fluxes: the multi-point nodal solver provides the fluxes at the face end-points, while a two-point flux is used at the face midpoints, so that 
global conservation follows from node-conservative vertex contributions
and face-conservative midpoint contributions.
Combined with a CWENOZ reconstruction and an SSPRK3 time integration, this yields a third-order scheme, together with a quasi-fourth-order variant in space.

The numerical experiments lead to the following conclusions.
First, the expected third order of accuracy is recovered on both quadrangular and triangular meshes. On smooth solutions, the multi-point scheme is slightly more dissipative than its two-point counterpart with the same reconstruction: on the isentropic vortex, its $L^1$ errors are $17\%$ to $68\%$ larger, depending on the mesh.
Second, the robustness of the first- and second-order multi-point schemes is preserved at high-order: no carbuncle or odd-even decoupling has been observed, the cylindrical symmetry of the Sedov problem is maintained where the third-order face-based HLLC scheme fails, and the near-vacuum states of the backward-facing step problem are handled without any positivity failure.
Third, for a given CPU time, the third-order scheme resolves small-scale structures, such as the Kelvin--Helmholtz instabilities of the forward-facing step problem, markedly better than the second-order one, although it uses about $2.4$ times fewer cells, its cost per cell being about $2.5$ times higher.
Finally, the numerical Schlieren images compare well with the experimental visualizations of a shock wave diffracting around a sharp wedge.

Several questions remain open. Positivity and entropy stability are guaranteed for the first-order scheme only; for the high-order scheme, the admissibility check only ensures admissible inputs to the Riemann solvers, and a convex decomposition of the cell averages \cite{ZhangShu2010}, for which the Gauss--Lobatto points are well suited, or an \aposteriori MOOD-type correction \cite{CDL1,ADER_MOOD_14} would be needed to guarantee positivity. Achieving a genuine fourth order of accuracy requires a higher-order time integration. The extension to 3D requires face quadrature rules including the face vertices: they are readily available on quadrangular faces, as tensor products of Gauss--Lobatto rules, but not for all orders on triangular faces. 
Finally, the constraints on the wave speeds which ensure positivity must be for general equations of state.

Future work will address the three-dimensional extension of the scheme, its Arbitrary-Lagrangian-Eulerian version, and its coupling with viscous terms for the simulation of the Navier--Stokes equations, for which the absence of carbuncle and the low numerical dissipation are both crucial \cite{Delmas_Diffusion2026,Delmas2026}. Using this scheme as a subcell finite volume limiter within a discontinuous Galerkin scheme is another possible extension \cite{DG_MOOD_14,VILAR2025}.

\section*{Acknowledgments}
We acknowledge the financial support of the ANR ASTRID project ``HYPERSONICS'' (ANR-25-ASTR-0014),
``HYPERsonic flows Simulations with innOvative NumerICS'',
as well as of the CEA-Cesta and of the LRC Anabase.
MS received financial support from the Italian Ministry of University and Research (MUR) through the PRIN Project 2022 No. 2022JH87B4.
SP and MS acknowledge the CINECA award under the ISCRA initiative, for the availability of high performance computing resources on Galileo~100 and for the support.
SP and MS are members of the GNCS-INdAM (\textit{Istituto Nazionale di Alta Matematica}) group.
Some of the ideas in this article were conceived during the SHARK-FV workshops (\url{shark-fv.eu/home-shark/}).
The simulations have been performed on the Galileo100 cluster at CINECA.

\bibliographystyle{plain}
\bibliography{./biblio}
\appendix

\section{Positivity of the Multi-Point Finite Volume first-order scheme} \label{app:positivity}

In this appendix we prove that the first-order multi-point scheme \eqref{eq:gfvs} writes the updated state $\U_c^{n+1}$ as a convex combination of $\U_c^n$, of the intermediate states of the subface Riemann solvers and, possibly, of the neighbouring states; positivity follows under an explicit CFL condition. \\
Consider the first-order subface-based scheme \eqref{eq:gfvs} with the multi-point fluxes $\overline{\F}_{pcf}\equiv \mathbf{F}^-_{pcf}$ of Section~\ref{ssec:finalMPflux}, cell $c$ being the left state of each subface Riemann problem (the normal $\n_{pcf}$ points outward from $c$), and denote by $d$ the neighboring cell across subface $f$. \\
First of all the admissible set $\mathcal{A}$ defined in \eqref{eq:admissible} is convex. Consequently, any convex combination of admissible states is admissible.
Recall that the first order MP FV scheme \eqref{eq:gfvs} can be expressed as 
\begin{equation*}
    \U_c^{n+1} = \U_c^n - \frac{\Delta t}{|\omega_c|}\sum_{\x_p\in\mathcal{P}(c)}\sum_{f\in\mathcal{SF}(pc)} l_{pcf} \overline{\F}_{pcf}.
\end{equation*}
which can be reduced to
\begin{equation} \label{eq:pos_demo}
    \U_c^{n+1} = \U_c^n+\frac{\Delta t}{|\omega_c|}\sum_{\x_p\in\mathcal{P}(c)}\sum_{f\in\mathcal{SF}(pc)} l_{pcf}\int_{-\infty}^{0}\big(\mathbf{W}_{pcf}(\xi)-\U_c^n\big)\,\mathrm{d}\xi.
\end{equation}
Indeed because $\overline{\F}_{pcf}=\mathbb{F}(\U_c^n)\n_{pcf}-\Int_{-\infty}^0(\mathbf{W}_{pcf}-\U_c^n)\,\mathrm{d}\xi$ and since the boundary of $\omega_c$ is closed and $l_{pcf}=l_f/2$, then
\begin{equation*}
    \sum_{\x_p\in\mathcal{P}(c)}\sum_{f\in\mathcal{SF}(pc)} l_{pcf}\,\n_{pcf}=\sum_{f\in\mathcal{F}(c)} l_f\,\n_{cf}=\mathbf{0},
    \quad \Longrightarrow \quad
    \sum_{\x_p\in\mathcal{P}(c)}\sum_{f\in\mathcal{SF}(pc)} l_{pcf}\,\mathbb{F}(\U_c^n)\n_{pcf}=\mathbf{0}.
\end{equation*}
Because $\mathbf{W}_{pcf}(\xi)$, $\xi=x_\n/t$, is the self-similar solution of the simple three-wave Riemann solver of Section~\ref{ssec:RS}, between the left state $\U_c^n$ and the right state $\U_d^n$, and, denoting $\Lambda^{(-)}=\max(0,-\Lambda)$ we have
\begin{eqnarray}
    \int_{-\infty}^{0}\big(\mathbf{W}_{pcf}(\xi)-\U_c^n\big)\mathrm{d}\xi =
    (\Lambda_{pcf,l}^{(-)}-\Lambda_{pcf,0}^{(-)})(\U_{pcf,l}^\star-\U_c^n)
    +(\Lambda_{pcf,0}^{(-)}-\Lambda_{pcf,r}^{(-)})(\U_{pcf,r}^\star-\U_c^n)
    +\Lambda_{pcf,r}^{(-)}(\U_d^n-\U_c^n).
    \label{eq:app_leftfan} 
\end{eqnarray}
Since $\Lambda_l<\Lambda_0<\Lambda_r$, all the coefficients in the previous equation are non-negative and their sum is $\Lambda_l^{(-)}$.
Notice that \eqref{eq:app_leftfan} only involves the part of the Riemann fan located on the left of the interface: its coefficients are the lengths, in the variable $\xi$, of the regions occupied by each state in $(-\infty,0)$. \\ 
Gathering by the (intermediate) states and explicitly expressing their coefficient in \eqref{eq:pos_demo} yields
\begin{eqnarray}
    \U_c^{n+1} &=& \Big(1-\frac{\Delta t}{|\omega_c|}\sum_{\x_p\in\mathcal{P}(c)}\sum_{f\in\mathcal{SF}(pc)} l_{pcf}\,\Lambda_{pcf,l}^{(-)}\Big)\,\U_c^n \nonumber\\
    &+& \frac{\Delta t}{|\omega_c|}\sum_{\x_p\in\mathcal{P}(c)}\sum_{f\in\mathcal{SF}(pc)} l_{pcf}\Big[(\Lambda_{pcf,l}^{(-)}-\Lambda_{pcf,0}^{(-)})\,\U_{pcf,l}^\star+(\Lambda_{pcf,0}^{(-)}-\Lambda_{pcf,r}^{(-)})\,\U_{pcf,r}^\star+\Lambda_{pcf,r}^{(-)}\,\U_d^n\Big]. \label{eq:app_convex1}
\end{eqnarray}
All the coefficients of \eqref{eq:app_convex1} are non-negative and sum to one under the time step condition deduced from the first coefficient
\begin{equation} \label{eq:app_cfl1}
\Frac{\Delta t}{|\omega_c|} \Sum_{\x_p\in\mathcal{P}(c)}\Sum_{f\in\mathcal{SF}(pc)} l_{pcf}\,\Lambda_{pcf,l}^{(-)} \;\leq\; 1 \; \Longleftrightarrow \; 
\Delta t \leq \Frac{|\omega_c|}{\Sum_{\x_p\in\mathcal{P}(c)}\Sum_{f\in\mathcal{SF}(pc)} l_{pcf}\,\Lambda_{pcf,l}^{(-)}} .
\end{equation}
Consequently, if $\U_c^n$, $\U_d^n$ and all the intermediate states $\U_{pcf,l}^\star$, $\U_{pcf,r}^\star$ belong to $\mathcal{A}$ --- which is guaranteed by the bounds \eqref{eq:posall} on the Lagrangian wave speeds --- then $\U_c^{n+1}\in\mathcal{A}$.

\begin{remark}
The proof only involves the left flux $\mathbf{F}^-_{pcf}$ seen from cell $c$; the flux jump $\mathbf{F}^+_{pcf}-\mathbf{F}^-_{pcf}$, which is non-zero for the multi-point solver, plays no role. Likewise, the result holds whatever the nodal velocity $\v_p$, which only enters through the wave speeds and the intermediate states; it is the role of the bounds \eqref{eq:posall}, computed with the actual $v^\star_{\n,pcf}=\v_p\cdot\n_{pcf}$, to ensure that these states are admissible. Positivity is thus a property of each subface Riemann solver, whereas conservation is ensured by the nodal solver. The state $\U_d^n$ only appears when $\Lambda_{pcf,r}<0$, \ie when the three waves move towards cell $c$.
\end{remark}

\begin{remark}
    The same decomposition, combined with Jensen's inequality for the convex entropy $\Sigma=-\rho\eta$ and with the entropy condition imposed on the simple Riemann solver (see \cite{Gallice2022,CGLM2021}), leads to a discrete entropy inequality for the first-order scheme.
\end{remark}

\begin{remark}
    The extension to high-order schemes is not trivial and some works for second order 2P FV schemes involving intermediate states and limiting can be found in \cite{berthon2005stability,badsi2023family}.
    In any case some flux limiter \cite{KUZMIN2021} or \aposteriori MOOD-like correction \cite{CDL2} would have to be added to ensure that the time-step employed for the first Runge-Kutta step will ensure the positivity of $\U_c^{n+1}$ states.
\end{remark}

\end{document}

%% file: TABLES/sv_quad_density_table.tex
\begin{tabular}{c cccc}
\toprule
\multicolumn{5}{c}{(a) Second-order MP scheme}\\
\midrule
$N_c$ & $L^1$ error & rate & $L^\infty$ error & rate \\
\midrule
$100^2$ & $5.43\times 10^{-2}$ & --- & $1.20\times 10^{-2}$ & --- \\
$200^2$ & $9.22\times 10^{-3}$ & 2.56 & $2.13\times 10^{-3}$ & 2.49 \\
$400^2$ & $1.83\times 10^{-3}$ & 2.34 & $3.95\times 10^{-4}$ & 2.44 \\
$800^2$ & $4.20\times 10^{-4}$ & 2.12 & $8.12\times 10^{-5}$ & 2.28 \\
\midrule
\multicolumn{2}{l}{\textit{Expected order}} & 2 & & 2 \\
\bottomrule
\end{tabular}

\vspace{0.6cm}

\begin{tabular}{l c cccc @{\hspace{1.2em}} cccc}
\toprule
\multicolumn{10}{c}{(b) Third-order CWENO schemes: two-point (2P) versus multi-point (MP)}\\
\midrule
Face flux & $N_c$ & \multicolumn{4}{c}{CWENO 2P $3^{\text{rd}}$ order} & \multicolumn{4}{c}{CWENO MP $3^{\text{rd}}$ order} \\
\cmidrule(lr){3-6} \cmidrule(lr){7-10}
 & & $L^1$ error & rate & $L^\infty$ error & rate & $L^1$ error & rate & $L^\infty$ error & rate \\
\midrule
\multirow{4}{*}{Rusanov} & $100^2$ & $6.40\times 10^{-2}$ & --- & $9.96\times 10^{-3}$ & --- & $6.05\times 10^{-2}$ & --- & $9.68\times 10^{-3}$ & --- \\
 & $200^2$ & $9.03\times 10^{-3}$ & 2.83 & $1.39\times 10^{-3}$ & 2.85 & $8.49\times 10^{-3}$ & 2.83 & $1.35\times 10^{-3}$ & 2.84 \\
 & $400^2$ & $1.15\times 10^{-3}$ & 2.97 & $1.79\times 10^{-4}$ & 2.95 & $1.08\times 10^{-3}$ & 2.97 & $1.74\times 10^{-4}$ & 2.96 \\
 & $800^2$ & $1.44\times 10^{-4}$ & 3.00 & $2.25\times 10^{-5}$ & 2.99 & $1.35\times 10^{-4}$ & 3.00 & $2.18\times 10^{-5}$ & 2.99 \\
\midrule
\multirow{4}{*}{HLL} & $100^2$ & $4.12\times 10^{-2}$ & --- & $6.99\times 10^{-3}$ & --- & $4.46\times 10^{-2}$ & --- & $7.63\times 10^{-3}$ & --- \\
 & $200^2$ & $5.62\times 10^{-3}$ & 2.87 & $9.55\times 10^{-4}$ & 2.87 & $6.11\times 10^{-3}$ & 2.87 & $1.05\times 10^{-3}$ & 2.86 \\
 & $400^2$ & $7.12\times 10^{-4}$ & 2.98 & $1.23\times 10^{-4}$ & 2.96 & $7.75\times 10^{-4}$ & 2.98 & $1.34\times 10^{-4}$ & 2.96 \\
 & $800^2$ & $8.92\times 10^{-5}$ & 3.00 & $1.54\times 10^{-5}$ & 3.00 & $9.71\times 10^{-5}$ & 3.00 & $1.69\times 10^{-5}$ & 2.99 \\
\midrule
\multirow{4}{*}{HLLC} & $100^2$ & $3.56\times 10^{-2}$ & --- & $6.37\times 10^{-3}$ & --- & $4.08\times 10^{-2}$ & --- & $7.21\times 10^{-3}$ & --- \\
 & $200^2$ & $4.80\times 10^{-3}$ & 2.89 & $8.58\times 10^{-4}$ & 2.89 & $5.55\times 10^{-3}$ & 2.88 & $9.82\times 10^{-4}$ & 2.88 \\
 & $400^2$ & $6.07\times 10^{-4}$ & 2.98 & $1.09\times 10^{-4}$ & 2.97 & $7.03\times 10^{-4}$ & 2.98 & $1.25\times 10^{-4}$ & 2.97 \\
 & $800^2$ & $7.59\times 10^{-5}$ & 3.00 & $1.37\times 10^{-5}$ & 3.00 & $8.80\times 10^{-5}$ & 3.00 & $1.57\times 10^{-5}$ & 2.99 \\
\midrule
\multirow{4}{*}{Degenerate MP} & $100^2$ & $3.51\times 10^{-2}$ & --- & $6.28\times 10^{-3}$ & --- & $4.04\times 10^{-2}$ & --- & $7.15\times 10^{-3}$ & --- \\
 & $200^2$ & $4.72\times 10^{-3}$ & 2.89 & $8.45\times 10^{-4}$ & 2.90 & $5.49\times 10^{-3}$ & 2.88 & $9.73\times 10^{-4}$ & 2.88 \\
 & $400^2$ & $5.97\times 10^{-4}$ & 2.98 & $1.07\times 10^{-4}$ & 2.98 & $6.95\times 10^{-4}$ & 2.98 & $1.24\times 10^{-4}$ & 2.97 \\
 & $800^2$ & $7.47\times 10^{-5}$ & 3.00 & $1.35\times 10^{-5}$ & 3.00 & $8.71\times 10^{-5}$ & 3.00 & $1.56\times 10^{-5}$ & 2.99 \\
\midrule
\multicolumn{2}{l}{\textit{Expected order}} & & 3 & & 3 & & 3 & & 3 \\
\bottomrule
\end{tabular}

%% file: GRAPHS/sv_errors_quad_L1.tex
\begin{tikzpicture}

\pgfplotstableread[col sep=comma]{GRAPHS/sv_quad_density_errors_L1.txt}{\errData}

\begin{axis}[
    width=0.30\textwidth, %
    height=0.25\textwidth, %
    scale only axis,
    xlabel={$h$},
    ylabel={$L^1$ error},
    xmode=log,
    ymode=log,
    legend columns=1,
    legend cell align=left,
    legend style={
        fill=none,
        draw=none,
        at={(0.97,0.45)},
        font=\fontsize{8}{5}\selectfont,
        inner sep=0pt,
        row sep=-2pt,
        /tikz/every even column/.append style={column sep=0pt},
    },
]

    \addplot[
        gray,line width=1pt,
    ]
    table[
        x=h,
        y=h2
    ]{\errData};
    \addplot[
        black,line width=1pt,
    ]
    table[
        x=h,
        y=h3
    ]{\errData};
    \addplot[
        red,line width=1pt,dashed,mark=*,mark size=1pt,
    ]
    table[
        x=h,
        y=Frus
    ]{\errData};
    \addplot[
        blue,line width=1pt,dashed,mark=*,mark size=1pt,
    ]
    table[
        x=h,
        y=Fhllc
    ]{\errData};
    \addplot[
        green,line width=1pt,dashed,mark=*,mark size=1pt,
    ]
    table[
        x=h,
        y=Ff2p
    ]{\errData};
    \addplot[
        red,line width=1pt,mark=*,mark size=1pt,
    ]
    table[
        x=h,
        y=hyrus
    ]{\errData};
    \addplot[
        blue,line width=1pt,mark=*,mark size=1pt,
    ]
    table[
        x=h,
        y=hyhllc
    ]{\errData};
    \addplot[
        green,line width=1pt,mark=*,mark size=1pt,
    ]
    table[
        x=h,
        y=hyf2p
    ]{\errData};
    \addplot[
        magenta,line width=1pt,mark=*,mark size=1pt,
    ]
    table[
        x=h,
        y=MP
    ]{\errData};

\end{axis}
\end{tikzpicture}

%% file: GRAPHS/sv_errors_unstr_L1.tex
\begin{tikzpicture}

\pgfplotstableread[col sep=comma]{GRAPHS/sv_unstr_density_errors_L1.txt}{\errData}

\begin{axis}[
    width=0.30\textwidth, %
    height=0.25\textwidth, %
    scale only axis,
    xlabel={$h$},
    ylabel={$L^1$ error},
    xmode=log,
    ymode=log,
    legend columns=1,
    legend cell align=left,
    legend style={
        fill=none,
        draw=none,
        at={(1.7,0.6)},
        font=\fontsize{6}{5}\selectfont,
        inner sep=0pt,
        row sep=-2pt,
        /tikz/every even column/.append style={column sep=0pt},
    },
]

    \addplot[
        gray,line width=1pt,
    ]
    table[
        x=h,
        y=h2
    ]{\errData};
    \addlegendentry{$\mathcal{O}(h^2)$}

    \addplot[
        black,line width=1pt,
    ]
    table[
        x=h,
        y=h3
    ]{\errData};
    \addlegendentry{$\mathcal{O}(h^3)$}

    \addplot[
        red,line width=1pt,dashed,mark=*,mark size=1pt,
    ]
    table[
        x=h,
        y=Frus
    ]{\errData};
    \addlegendentry{2P 3rd RUS}

    \addplot[
        blue,line width=1pt,dashed,mark=*,mark size=1pt,
    ]
    table[
        x=h,
        y=Fhllc
    ]{\errData};
    \addlegendentry{2P 3rd HLLC}

    \addplot[
        green,line width=1pt,dashed,mark=*,mark size=1pt,
    ]
    table[
        x=h,
        y=Ff2p
    ]{\errData};
    \addlegendentry{2P 3rd Degenerate MP}

    \addplot[
        red,line width=1pt,mark=*,mark size=1pt,
    ]
    table[
        x=h,
        y=hyrus
    ]{\errData};
    \addlegendentry{CWZ MP 3rd RUS}

    \addplot[
        blue,line width=1pt,mark=*,mark size=1pt,
    ]
    table[
        x=h,
        y=hyhllc
    ]{\errData};
    \addlegendentry{CWZ MP 3rd HLLC}

    \addplot[
        green,line width=1pt,mark=*,mark size=1pt,
    ]
    table[
        x=h,
        y=hyf2p
    ]{\errData};
    \addlegendentry{CWZ MP 3rd Degenerate MP}

    \addplot[
        magenta,line width=1pt,mark=*,mark size=1pt,
    ]
    table[
        x=h,
        y=MP
    ]{\errData};
    \addlegendentry{MP 2nd}

\end{axis}
\end{tikzpicture}

%% file: TABLES/sv_unstr_density_table.tex
\begin{tabular}{c cccc}
\toprule
\multicolumn{5}{c}{(a) Second-order MP scheme}\\
\midrule
$N_c$ & $L^1$ error & rate & $L^\infty$ error & rate \\
\midrule
$946$ & $1.26$ & --- & $2.56\times 10^{-1}$ & --- \\
$3\,710$ & $3.36\times 10^{-1}$ & 1.58 & $7.29\times 10^{-2}$ & 1.50 \\
$14\,784$ & $6.87\times 10^{-2}$ & 2.72 & $1.66\times 10^{-2}$ & 2.54 \\
$59\,312$ & $1.36\times 10^{-2}$ & 2.34 & $3.26\times 10^{-3}$ & 2.34 \\
$236\,980$ & $3.01\times 10^{-3}$ & 2.17 & $6.56\times 10^{-4}$ & 2.32 \\
\midrule
\multicolumn{2}{l}{\textit{Expected order}} & 2 & & 2 \\
\bottomrule
\end{tabular}

\vspace{0.6cm}

\begin{tabular}{l c cccc @{\hspace{1.2em}} cccc}
\toprule
\multicolumn{10}{c}{(b) Third-order CWENO schemes: two-point (2P) versus multi-point (MP)}\\
\midrule
Face flux & $N_c$ & \multicolumn{4}{c}{CWENO 2P $3^{\text{rd}}$ order} & \multicolumn{4}{c}{CWENO MP $3^{\text{rd}}$ order} \\
\cmidrule(lr){3-6} \cmidrule(lr){7-10}
 & & $L^1$ error & rate & $L^\infty$ error & rate & $L^1$ error & rate & $L^\infty$ error & rate \\
\midrule
\multirow{5}{*}{Rusanov} & $946$ & $9.83\times 10^{-1}$ & --- & $2.18\times 10^{-1}$ & --- & $1.08$ & --- & $2.34\times 10^{-1}$ & --- \\
 & $3\,710$ & $2.40\times 10^{-1}$ & 1.68 & $3.69\times 10^{-2}$ & 2.12 & $2.72\times 10^{-1}$ & 1.64 & $4.14\times 10^{-2}$ & 2.06 \\
 & $14\,784$ & $4.29\times 10^{-2}$ & 2.95 & $6.48\times 10^{-3}$ & 2.98 & $4.80\times 10^{-2}$ & 2.97 & $7.50\times 10^{-3}$ & 2.93 \\
 & $59\,312$ & $5.77\times 10^{-3}$ & 2.89 & $8.84\times 10^{-4}$ & 2.87 & $6.53\times 10^{-3}$ & 2.87 & $1.04\times 10^{-3}$ & 2.84 \\
 & $236\,980$ & $7.30\times 10^{-4}$ & 2.99 & $1.13\times 10^{-4}$ & 2.97 & $8.28\times 10^{-4}$ & 2.99 & $1.33\times 10^{-4}$ & 2.97 \\
\midrule
\multirow{5}{*}{HLL} & $946$ & $6.98\times 10^{-1}$ & --- & $1.46\times 10^{-1}$ & --- & $9.20\times 10^{-1}$ & --- & $1.91\times 10^{-1}$ & --- \\
 & $3\,710$ & $1.61\times 10^{-1}$ & 1.75 & $2.93\times 10^{-2}$ & 1.92 & $2.17\times 10^{-1}$ & 1.72 & $3.71\times 10^{-2}$ & 1.95 \\
 & $14\,784$ & $2.77\times 10^{-2}$ & 3.01 & $4.62\times 10^{-3}$ & 3.16 & $3.79\times 10^{-2}$ & 2.98 & $6.33\times 10^{-3}$ & 3.03 \\
 & $59\,312$ & $3.66\times 10^{-3}$ & 2.92 & $6.27\times 10^{-4}$ & 2.88 & $5.11\times 10^{-3}$ & 2.89 & $8.74\times 10^{-4}$ & 2.85 \\
 & $236\,980$ & $4.61\times 10^{-4}$ & 3.00 & $7.98\times 10^{-5}$ & 2.98 & $6.47\times 10^{-4}$ & 2.99 & $1.11\times 10^{-4}$ & 2.98 \\
\midrule
\multirow{5}{*}{HLLC} & $946$ & $5.96\times 10^{-1}$ & --- & $1.20\times 10^{-1}$ & --- & $8.63\times 10^{-1}$ & --- & $1.74\times 10^{-1}$ & --- \\
 & $3\,710$ & $1.29\times 10^{-1}$ & 1.83 & $2.38\times 10^{-2}$ & 1.93 & $1.96\times 10^{-1}$ & 1.77 & $3.36\times 10^{-2}$ & 1.96 \\
 & $14\,784$ & $2.04\times 10^{-2}$ & 3.15 & $3.46\times 10^{-3}$ & 3.30 & $3.28\times 10^{-2}$ & 3.06 & $5.49\times 10^{-3}$ & 3.10 \\
 & $59\,312$ & $2.64\times 10^{-3}$ & 2.94 & $4.57\times 10^{-4}$ & 2.92 & $4.37\times 10^{-3}$ & 2.91 & $7.51\times 10^{-4}$ & 2.87 \\
 & $236\,980$ & $3.33\times 10^{-4}$ & 3.00 & $5.75\times 10^{-5}$ & 3.00 & $5.51\times 10^{-4}$ & 2.99 & $9.50\times 10^{-5}$ & 2.99 \\
\midrule
\multirow{5}{*}{Degenerate MP} & $946$ & $5.78\times 10^{-1}$ & --- & $1.17\times 10^{-1}$ & --- & $8.54\times 10^{-1}$ & --- & $1.72\times 10^{-1}$ & --- \\
 & $3\,710$ & $1.25\times 10^{-1}$ & 1.82 & $2.32\times 10^{-2}$ & 1.93 & $1.94\times 10^{-1}$ & 1.77 & $3.33\times 10^{-2}$ & 1.96 \\
 & $14\,784$ & $1.98\times 10^{-2}$ & 3.16 & $3.36\times 10^{-3}$ & 3.31 & $3.24\times 10^{-2}$ & 3.06 & $5.42\times 10^{-3}$ & 3.10 \\
 & $59\,312$ & $2.57\times 10^{-3}$ & 2.94 & $4.42\times 10^{-4}$ & 2.92 & $4.32\times 10^{-3}$ & 2.91 & $7.42\times 10^{-4}$ & 2.87 \\
 & $236\,980$ & $3.24\times 10^{-4}$ & 3.00 & $5.57\times 10^{-5}$ & 3.00 & $5.45\times 10^{-4}$ & 2.99 & $9.38\times 10^{-5}$ & 2.99 \\
\midrule
\multicolumn{2}{l}{\textit{Expected order}} & & 3 & & 3 & & 3 & & 3 \\
\bottomrule
\end{tabular}

%% file: TABLES/ffs_comparison_mesh_CPU.tex
\setlength{\tabcolsep}{20pt}

\renewcommand{\arraystretch}{1.5}

\begin{tabular}{ccccc}
\hline
Scheme & $N_c$ & Ratio & CPU time (sec) & Ratio\\
\hline\hline
$2^{\text{nd}}$ order WENO MP  & 2592434 & ---  & 73400 & --- \\\hline
$3^{\text{rd}}$ order CWENO MP  & 1069226 & 2.42 & 75700 & 0.97 \\\hline
Quasi $4^{\text{th}}$ order CWENO MP  &  887024 & 1.21 & 66600 & 1.14 \\
\hline
\end{tabular}

%% file: FIG/needle/drawingM159.tex
\begin{tikzpicture}[>=Stealth, font=\sffamily]

    \fill[black] (-4.2,0.7) -- (0,0) -- (-4.2,0) -- cycle;

    \tikzmath{\aspiral=0.07; \bspiral=0.085; \cspiral=1.168;}
    \draw[domain=3:33.1, samples=400, smooth, variable=\t]
        plot ({\aspiral*exp(\bspiral*\t)*cos(-deg(\t))}, {\cspiral + \aspiral*exp(\bspiral*\t)*sin(-deg(\t))});

    \node[anchor=east] (vort) at (-1.3,1.0) {Vortex};
    \draw[-] (vort.east) -- (0.0,\cspiral);

    \draw[] (-2.8,0.0) to[out=85, in=180] (0.3,3.2) to[out=0, in=90] (3.5,0.);

    \node[align=center, anchor=south] (diff) at (-3.2,2.5) {Diffracted\\Shock Wave};
    \draw[-] (diff.south) -- (-2.4,2.0);

    \draw[] (3.5,0) -- (3.5,-4);

    \node[align=left, anchor=west] at (3.6,-3) {Incident\\Shock};

    \draw[] (-1.8,0) to[out=-80, in=180] (1.3,-2.5) to[out=0, in=-125] (3.5,-1.2);

    \node[align=center, anchor=north east] (reflected) at (-1.7,-1.5) {Reflected\\Sound Wave};
    \draw[-] (reflected.north) -- (-1.7,-0.9);

    \draw[] (3.5,-1.2) to[out=100, in=0] (0.5,2.7) to[out=180, in=90] (-1.,1.2) to[out=-90, in=180] (-0.1, 0.3) to[out=0, in=-100] (0.49, 0.77);

    \node[align=left, anchor=west] (contact) at (2.0,3.5) {Contact\\Surface};
    \draw[-] (contact.south) -- (2.3,1.9);

    \node[align=center, anchor=north] (shear) at (-0.4,-0.5) {Shear\\Layer};
    \draw[-] (shear.north) -- (0.3,0.025);

    \draw[] (-0.01,0.01) -- (0.8,-0.7) -- (0.68,0.3)
        -- (1.5,0.15) -- (0.95,0.7)
        -- (1.4,0.8) -- (1.02,1.0)
        -- (1.2,1.1) -- (1.02,1.15);

    \node[align=center, anchor=north] (shear) at (2.0,-0.3) {Lambda\\Shocks};
    \draw[-] (shear.north) -- (0.85,0.4);

\end{tikzpicture}

%% file: CWENO_MP.bbl
\begin{thebibliography}{10}

\bibitem{Paraview}
J.~Ahrens, B.~Geveci, and C.~Law.
\newblock {\em {ParaView}: An End-User Tool for Large-Data Visualization}, page 717–731.
\newblock Elsevier, 2005.

\bibitem{badsi2023family}
M.~Badsi, C.~Berthon, and L.~Martaud.
\newblock A family of second-order dissipative finite volume schemes for hyperbolic systems of conservation laws.
\newblock {\em The SMAI Journal of Computational Mathematics}, 9:31--60, 2023.

\bibitem{AhmedMBagabir2016}
A.M. Bagabir.
\newblock Comparison of compression and blast waves diffraction over 90° sharp corner.
\newblock {\em Aljouf Science and Engineering Journal}, 3(2):10–22, December 2016.

\bibitem{petsc-web-page}
S.~Balay, S.~Abhyankar, M.F. Adams, S.~Benson, J.~Brown, P.~Brune, K.~Buschelman, E.M. Constantinescu, L.~Dalcin, A.~Dener, V.~Eijkhout, J.~Faibussowitsch, W.D. Gropp, V.~Hapla, T.~Isaac, P.~Jolivet, D.~Karpeev, D.~Kaushik, M.G. Knepley, F.~Kong, S.~Kruger, D.A. May, L.C. McInnes, R.T. Mills, L.~Mitchell, T.~Munson, J.E. Roman, K.~Rupp, P.~Sanan, J.~Sarich, B.F. Smith, S.~Zampini, H.~Zhang, H.~Zhang, and J.~Zhang.
\newblock {PETSc} {Web} page.
\newblock \url{https://petsc.org/}, 2026.

\bibitem{Balsara_2015}
D.~Balsara and M.~Dumbser.
\newblock Self-similar internal structure-part 2-application to hyperbolic conservation laws on unstructured meshes.
\newblock {\em Journal of Computational Physics}, 287:269--292, 2015.

\bibitem{Balsara2010}
D.S. Balsara.
\newblock Multidimensional {HLLE} {Riemann} solver: Application to {Euler} and magnetohydrodynamic flows.
\newblock {\em J. Comput. Phys.}, 229(6):1970--1993, 2010.

\bibitem{berthon2005stability}
C.~Berthon.
\newblock Stability of the {MUSCL} schemes for the {Euler} equations.
\newblock {\em Communications in Mathematical Sciences}, 3(2):133--157, 2005.

\bibitem{boujoudar_cemracs_2024}
M.~Boujoudar, E.~Franck, P.~Hoch, C.~Lasuen, Y.~Le H{\'e}naff, and P.~Paragot.
\newblock {Cemracs} project: A composite finite volume scheme for the {Euler} equations with source term on unstructured meshes.
\newblock {\em ESAIM: Proceedings and Surveys}, 77:123--144, 2024.

\bibitem{CGLM2021}
A.~Chan, G.~Gallice, R.~Loub{\`e}re, and P.-H. Maire.
\newblock Positivity preserving and entropy consistent approximate {Riemann} solvers dedicated to the high-order {MOOD}-based finite volume discretization of {Lagrangian} and {Eulerian} gas dynamics.
\newblock {\em Computers \& Fluids}, 229:105067, 2021.

\bibitem{CDL1}
S.~Clain, S.~Diot, and R.~Loub{\`e}re.
\newblock A high-order finite volume method for systems of conservation laws -- multi-dimensional optimal order detection ({MOOD}).
\newblock {\em J. Comput. Phys.}, 230(10):4028 -- 4050, 2011.

\bibitem{CWENO_CaF2018}
I.~Cravero, G.~Puppo, M.~Semplice, and G.~Visconti.
\newblock Cool {WENO} schemes.
\newblock {\em Computers \& Fluids}, 169:71–86, June 2018.

\bibitem{CPSV:cweno}
I.~Cravero, G.~Puppo, M.~Semplice, and G.~Visconti.
\newblock {CWENO}: uniformly accurate reconstructions for balance laws.
\newblock {\em Math. Comp.}, 87(312):1689--1719, 2018.

\bibitem{CravSemplVisc19:cwenoz}
I.~Cravero, M.~Semplice, and G.~Visconti.
\newblock Optimal definition of the nonlinear weights in multidimensional {Central} {WENOZ} reconstructions.
\newblock {\em {SIAM} J. Numer. Anal.}, 57(5):2328--2358, 2019.

\bibitem{Delmas2024}
V.~Delmas, R.~Loub{\`e}re, and P.-H. Maire.
\newblock A node conservative cell-centered finite volume method for solving multidimensional {Euler} equations over general unstructured grids.
\newblock {\em Journal of Computational Physics}, 539:114246, 2025.

\bibitem{Delmas_Diffusion2026}
V.~Delmas, R.~Loub{\`e}re, and P.-H. Maire.
\newblock Development of numerical methods for the resolution of the navier-stokes equations in a hypersonic setting on 3d hybrid meshes.
\newblock {\em preprint}, 2026.

\bibitem{Delmas2026}
V.~Delmas, R.~Loub{\`e}re, and P.-H. Maire.
\newblock A subface-based cell-centered finite volume scheme for solving the three-dimensional compressible {Navier-Stokes} equations on unstructured grids using multipoint flux approximations.
\newblock {\em preprint}, 2026.

\bibitem{Despres2005}
B.~Despr{\'e}s and C.~Mazeran.
\newblock {Lagrangian} gas dynamics in two-dimensions and {Lagrangian} systems.
\newblock {\em Archive for Rational Mechanics and Analysis}, 178:327--372, 2005.

\bibitem{CDL2}
S.~Diot, S.~Clain, and R.~Loub{\`e}re.
\newblock Improved detection criteria for the multi-dimensional optimal order detection ({MOOD}) on unstructured meshes with very high-order polynomials.
\newblock {\em Computers and Fluids}, 64:43 -- 63, 2012.

\bibitem{CWENO_SIAM17}
M.~Dumbser, W.~Boscheri, M.~Semplice, and G.~Russo.
\newblock Central weighted {ENO} schemes for hyperbolic conservation laws on fixed and moving unstructured meshes.
\newblock {\em SIAM Journal on Scientific Computing}, 39(6):A2564--A2591, 2017.

\bibitem{DumbserKaser2007}
M.~Dumbser and M.~K{\"a}ser.
\newblock Arbitrary high order non-oscillatory finite volume schemes on unstructured meshes for linear hyperbolic systems.
\newblock {\em J. Comput. Phys.}, 221(2):693--723, 2007.

\bibitem{FLEISCHMANN2020}
N.~Fleischmann, S.~Adami, X.Y. Hu, and N.A. Adams.
\newblock A low dissipation method to cure the grid-aligned shock instability.
\newblock {\em Journal of Computational Physics}, 401:109004, 2020.

\bibitem{Gaitonde_1992}
D.~Gaitonde.
\newblock High-speed viscous flows past blunt bodies and compression corner with flux-split methods.
\newblock Technical report, Wright Laboratory, 1992.

\bibitem{Gallice2022}
G.~Gallice, A.~Chan, R.~Loub{\`e}re, and P.-H. Maire.
\newblock Entropy stable and positivity preserving {Godunov}-type schemes for multidimensional hyperbolic systems on unstructured grid.
\newblock {\em Journal of Computational Physics}, 468:111493, 2022.

\bibitem{GMSH}
C.~Geuzaine and J.-F. Remacle.
\newblock {Gmsh}: A {3-D} finite element mesh generator with built-in pre- and post-processing facilities.
\newblock {\em International Journal for Numerical Methods in Engineering}, 79(11):1309--1331, 2009.

\bibitem{Gnani}
F.~Gnani, K.H. Lo, H.~Zare-Behtash, and K.~Kontis.
\newblock Experimental investigation on shock wave diffraction over sharp and curved splitters.
\newblock {\em Acta Astronautica}, 99:143--152, 2014.

\bibitem{Raviart_book}
E.~Godlewski and P.-A. Raviart.
\newblock {\em Numerical Approximation of Hyperbolic Systems of Conservation Laws}.
\newblock Springer Verlag, 1996.

\bibitem{Godunov1959}
S.K. Godunov.
\newblock A finite difference method for the numerical computation of discontinuous solutions of the equations of fluid dynamics.
\newblock {\em Matematicheskii Sbornik}, 47:271--306, 1959.

\bibitem{Godunov2025}
S.K. Godunov.
\newblock Memoirs of finite difference schemes.
\newblock {\em Journal of Computational Physics}, 521:113522, January 2025.

\bibitem{GOTTLIEB2016549}
S.~Gottlieb and D.I. Ketcheson.
\newblock Chapter 21 - time discretization techniques.
\newblock In R.~Abgrall and C.-W. Shu, editors, {\em Handbook of Numerical Methods for Hyperbolic Problems}, volume~17 of {\em Handbook of Numerical Analysis}, pages 549--583. Elsevier, 2016.

\bibitem{HENNEMANN2021}
S.~Hennemann, A.M. Rueda-Ram{\'\i}rez, F.J. Hindenlang, and G.J. Gassner.
\newblock A provably entropy stable subcell shock capturing approach for high order split form {DG} for the compressible {Euler} equations.
\newblock {\em Journal of Computational Physics}, 426:109935, 2021.

\bibitem{Hillier1991}
R.~Hillier.
\newblock Computation of shock wave diffraction at a ninety degrees convex edge.
\newblock {\em Shock Waves}, 1(2):89–98, June 1991.

\bibitem{HuShu1999}
C.~Hu and C.-W. Shu.
\newblock Weighted essentially non-oscillatory schemes on triangular meshes.
\newblock {\em J. Comput. Phys.}, 150(1):97--127, 1999.

\bibitem{PositivityWENO3}
X.Y. Hu, N.A. Adams, and C.W. Shu.
\newblock Positivity--preserving method for high-order conservative schemes solving compressible {Euler} equations.
\newblock {\em J. Comput. Phys.}, 242:169--180, 2013.

\bibitem{Jiang1996}
G.-S. Jiang and C.-W. Shu.
\newblock Efficient implementation of weighted {ENO} schemes.
\newblock {\em Journal of Computational Physics}, 126(1):202–228, June 1996.

\bibitem{Kamm_2007}
J.R. Kamm and F.X. Timmes.
\newblock On efficient generation of numerically robust {Sedov} solutions.
\newblock Technical Report LA-UR-07-2849, Los Alamos National Laboratory, 2007.

\bibitem{KUZMIN2021}
D.~Kuzmin.
\newblock A new perspective on flux and slope limiting in discontinuous {Galerkin} methods for hyperbolic conservation laws.
\newblock {\em Computer Methods in Applied Mechanics and Engineering}, 373:113569, 2021.

\bibitem{CWENO_ESAIM1999}
D.~Levy, G.~Puppo, and G.~Russo.
\newblock Central {WENO} schemes for hyperbolic systems of conservation laws.
\newblock {\em ESAIM: Mathematical Modelling and Numerical Analysis}, 33(3):547–571, May 1999.

\bibitem{CWENO_ANM2000}
D.~Levy, G.~Puppo, and G.~Russo.
\newblock A third order central {WENO} scheme for {2D} conservation laws.
\newblock {\em Applied Numerical Mathematics}, 33(1):415--421, 2000.

\bibitem{liska2003comparison}
R.~Liska and B.~Wendroff.
\newblock Comparison of several difference schemes on {1D} and {2D} test problems for the {Euler} equations.
\newblock {\em SIAM J. Sci. Comput.}, 25(3):995--1017, 2003.

\bibitem{ADER_MOOD_14}
R.~Loub{\`e}re, M.~Dumbser, and S.~Diot.
\newblock A new family of high order unstructured {MOOD} and {ADER} finite volume schemes for multidimensional systems of hyperbolic conservation laws.
\newblock {\em Communication in Computational Physics}, 16:718--763, 2014.

\bibitem{Maire2007}
P.-H. Maire, R.~Abgrall, J.~Breil, and J.~Ovadia.
\newblock A cell-centered {Lagrangian} scheme for two-dimensional compressible flow problems.
\newblock {\em {SIAM} J. Sci. Comput.}, 29(4):1781--1824, 2007.

\bibitem{Nishikawa2008}
H.~Nishikawa and K.~Kitamura.
\newblock Very simple, carbuncle-free, boundary-layer-resolving, rotated-hybrid {Riemann} solvers.
\newblock {\em J. Comput. Phys.}, 227(4):2560--2581, 2008.

\bibitem{Pandolfi_2001}
M.~Pandolfi and D.~D'Ambrosio.
\newblock Numerical instabilities in upwind methods: Analysis and cures for the carbuncle phenomenon.
\newblock {\em J. Comput. Phys.}, 166(2):271--301, January 2001.

\bibitem{Peery_1988}
K.~Peery and S.~Imlay.
\newblock Blunt-body flow simulations.
\newblock In {\em 24th Joint Propulsion Conference}. American Institute of Aeronautics and Astronautics, July 1988.

\bibitem{Quirk}
J.J. Quirk.
\newblock A contribution to the great {Riemann} solver debate.
\newblock {\em International Journal for Numerical Methods in Fluids}, 18:555--574, 1994.

\bibitem{Quirk1997}
J.J. Quirk.
\newblock A contribution to the great {Riemann} solver debate.
\newblock In M.Y. Hussaini, B.~van Leer, and J.~Van Rosendale, editors, {\em Upwind and High-Resolution Schemes}, pages 550--569. Springer Berlin Heidelberg, Berlin, Heidelberg, 1997.

\bibitem{Reeves2012}
J.O. Reeves and B.W. Skews.
\newblock Unsteady three-dimensional compressible vortex flows generated during shock wave diffraction.
\newblock {\em Shock Waves}, 22(2):161–172, January 2012.

\bibitem{Rodionov_2017}
A.V. Rodionov.
\newblock Artificial viscosity {Godunov}-type schemes to cure the carbuncle phenomenon.
\newblock {\em J. Comput. Phys.}, 345:308--329, 2017.

\bibitem{Roe_1981}
P.L. Roe.
\newblock Approximate {Riemann} solvers, parameter vectors and difference scheme.
\newblock {\em J. Comput. Phys.}, 43:357--372, 1981.

\bibitem{Rusanov}
V.V. Rusanov.
\newblock The calculation of the interaction of non-stationary shock waves and obstacles.
\newblock {\em USSR Computational Mathematics and Mathematical Physics}, 1(2):304--320, 1962.

\bibitem{Sedov_book}
L.I. Sedov.
\newblock {\em Similarity and Dimensional Methods in Mechanics}.
\newblock Academic Press, New York, 1959.

\bibitem{shu1}
C.W. Shu.
\newblock Essentially non-oscillatory and weighted essentially non-oscillatory schemes for hyperbolic {Conservation} {Laws}.
\newblock {\em NASA/CR-97-206253 ICASE Report No.97-65}, November 1997.

\bibitem{Skews2005}
B.W. Skews.
\newblock Shock wave diffraction on multi-facetted and curved walls.
\newblock {\em Shock Waves}, 14(3):137–146, September 2005.

\bibitem{sommariva}
A.~Sommariva.
\newblock {Alvise} {Sommariva} {Web} page.
\newblock \url{https://sites.google.com/view/alvisesommarivaunipd/home-page}.

\bibitem{Takayama2019}
K.~Takayama.
\newblock {\em Visualization of Shock Wave Phenomena}.
\newblock Springer International Publishing, 2019.

\bibitem{Takayama1991}
K.~Takayama and O.~Inoue.
\newblock Shock wave diffraction over a 90 degree sharp corner — posters presented at 18th {ISSW}.
\newblock {\em Shock Waves}, 1(4):301--312, 12 1991.

\bibitem{Takis2026}
Y.~Tong and P.~Tsoutsanis.
\newblock A hybrid finite-volume reconstruction framework for efficient high-order shock-capturing on unstructured meshes.
\newblock {\em Computers \& Fluids}, 308:106988, 2026.

\bibitem{toro-book}
E.F. Toro.
\newblock {\em {Riemann} Solvers and Numerical Methods for Fluid Dynamics}.
\newblock Springer, second edition, 1999.

\bibitem{toro2002anomalies}
E.F. Toro.
\newblock Anomalies of conservative methods: analysis, numerical evidence and possible cures.
\newblock {\em Computational Fluid Dynamics Journal}, 11(2):128--143, 2002.

\bibitem{Toro_1994}
E.F. Toro, M.~Spruce, and W.~Speares.
\newblock Restoration of the contact surface in the {HLL}-{Riemann} solver.
\newblock {\em Shock Waves}, 4(1):25--34, 1994.

\bibitem{CWENO_Dumbser_2021}
P.~Tsoutsanis and M.~Dumbser.
\newblock Arbitrary high order central non-oscillatory schemes on mixed-element unstructured meshes.
\newblock {\em Computers \& Fluids}, 225:104961, 2021.

\bibitem{VILAR2025}
F.~Vilar.
\newblock Local subcell monolithic {DG}/{FV} convex property preserving scheme on unstructured grids and entropy consideration.
\newblock {\em Journal of Computational Physics}, 521:113535, 2025.

\bibitem{Vilar2016_II}
F.~Vilar, C.-W. Shu, and P.-H. Maire.
\newblock Positivity-preserving cell-centered {Lagrangian} schemes for multi-material compressible flows: From first-order to high-orders. part {II}: The two-dimensional case.
\newblock {\em J. Comput. Phys.}, 312:416--442, 2016.

\bibitem{Gnuplot}
T.~Williams, C.~Kelley, et~al.
\newblock {Gnuplot}: An interactive plotting program.
\newblock \url{http://www.gnuplot.info}, 2023.
\newblock Version 5.4 or later.

\bibitem{Woodward_1984}
P.~Woodward and P.~Colella.
\newblock The numerical simulation of two-dimensional fluid flow with strong shocks.
\newblock {\em J. Comput. Phys.}, 54:115--173, 1984.

\bibitem{DG_MOOD_14}
O.~Zanotti, M.~Dumbser, R.~Loub{\`e}re, and S.~Diot.
\newblock A posteriori subcell limiting for {Discontinuous} {Galerkin} finite element method for hyperbolic system of conservation laws.
\newblock {\em J. Comput. Phys.}, 278:47--75, 2014.

\bibitem{Zha1993}
G.C. Zha and E.~Bilgen.
\newblock Numerical solutions of {Euler} equations by using a new flux vector splitting scheme.
\newblock {\em Int. J. Numer. Methods Fluids}, 17:115--144, 1993.

\bibitem{ZhangShu2010}
X.~Zhang and C.-W. Shu.
\newblock On positivity-preserving high order discontinuous {Galerkin} schemes for compressible {Euler} equations on rectangular meshes.
\newblock {\em J. Comput. Phys.}, 229(23):8918--8934, 2010.

\end{thebibliography}
